\documentclass{amsart}
\usepackage{amssymb}
\usepackage{amsmath}
\usepackage{amsfonts, latexsym}
\usepackage{color,graphics}
\usepackage{graphicx}
\usepackage{cite}
\usepackage{hyperref}
\usepackage{nicefrac}

\begin{document}

\author{Steven B. Damelin}
\address{zbMATH Open, Department of Mathematics, Leibniz Institute, European Mathematical Society and Fakultät Angewandte Natur- und Geisteswissenschaften, Technische Hochschule Würzburg-Schweinfurt, Hochschule Würzburg-Schweinfurt, Ignaz-Schön-Str.\ 11,
97421 Schweinfurt, Germany }
\email{steve.damelin@gmail.com}

\title{Which Weights on a Finite Interval Admit \(L_p\) Jackson Theorems? Hardy Inequalities, Compactness, and Endpoint Interpolation}
\date{\today}

\begin{abstract}
We characterize the continuous positive weights \(W\) on a finite interval \(I=(c,d)\) for which an \(L_p\) Jackson-type inequality
\[
\inf_{P\in\mathcal P_n}
\|(f-P)W\|_{L_p(I)}
\leq
\eta_{n,p}\|f'W\|_{L_p(I)},
\qquad \eta_{n,p}\to0,
\]

holds for every locally absolutely continuous function \(f\) with \(f'W\in L_p(I)\), where \(1\leq p\leq\infty\) and \(\mathcal P_n\) denotes the space of algebraic polynomials of degree at most \(n\). Motivated by Lubinsky's characterization on the real line, we establish necessary and sufficient conditions in terms of localized weighted Hardy quantities and compactness of weighted integration operators. For integrable weights, these conditions provide a unified characterization valid for the entire range \(1\leq p\leq\infty\), including a moving-base Hardy condition appropriate to the uniform norm.

For nonintegrable weights, we introduce endpoint singularity indices that measure the polynomial orders of vanishing required to compensate for endpoint singularities. Combining these indices with forward and reverse localized Hardy conditions, we obtain an unrestricted characterization of eventual Jackson admissibility. An equivalent formulation is established through compactness of an endpoint-corrected weighted integration operator involving Hermite interpolation. We also determine the exact minimum polynomial degree for which the optimal Jackson constants are finite.

Applications include generalized Jacobi weights with arbitrary real exponents, regularly varying weights, logarithmically modified weights and exponentially vanishing weights. Counterexamples demonstrate that continuity and boundedness alone do not guarantee Jackson admissibility. We investigate the dependence of admissibility on \(p\), establish interpolation properties of the admissible exponent classes, and construct weights realizing prescribed interval spectra in the integrable setting. Quantitative Jackson estimates and essential-norm bounds are derived. In particular, for integrable weights and \(p=1,\infty\), whenever the weighted integration operator is bounded, we establish an exact identity between the limiting optimal Jackson constants, its essential norm and the maximal localized Hardy defect.

The results provide a unified framework for weighted polynomial approximation on finite intervals, combining weighted Hardy inequalities, compactness, endpoint singularities and algebraic interpolation.


\end{abstract}
 
\maketitle 


\setcounter{equation}{0}
\section{Introduction}

\cite{Dam,Dam1, Dam2,Dam3, DD,Dam4, DLub, DevLor,F,J, Lub1, Lub3, Lub2, Lub4, T}. Jackson-type inequalities constitute a fundamental part of approximation theory, providing quantitative estimates for the approximation of functions by algebraic polynomials in terms of their smoothness. In the classical unweighted setting, if \(I=(c,d)\) is a finite interval, \(1\leq p\leq\infty\), and \(f\) is absolutely continuous with \(f'\in L_p(I)\), then
\[
\inf_{P\in\mathcal P_n}
\|f-P\|_{L_p(I)}
\leq
\frac{C_p(d-c)}{n}
\|f'\|_{L_p(I)},
\qquad n\geq1,
\tag{1.1}
\]

where \(\mathcal P_n\) denotes the space of algebraic polynomials of degree at most \(n\), and \(C_p\) is independent of \(f\) and \(n\).

The introduction of a weight into (1.1) leads to considerably more delicate questions. In particular, the existence of a weighted Jackson inequality may depend not only on the smoothness of the function being approximated but also on the local behavior, oscillation, integrability and singularities of the weight.

An important contribution to this subject is the work of D. S. Lubinsky, Which Weights on \(\mathbb R\) Admit \(L_p\) Jackson Theorems?, Rocky Mountain Journal of Mathematics 36 (2006), 165–192. See \cite{Lub4}. Lubinsky investigated the continuous positive weights \(W\) on the real line for which there exists a sequence of positive numbers \(\{\eta_{n,p}\}\), tending to zero, such that
\[
\inf_{P\in\mathcal P_n}
\|(f-P)W\|_{L_p(\mathbb R)}
\leq
\eta_{n,p}\|f'W\|_{L_p(\mathbb R)}
\tag{1.2}
\]

for all appropriate absolutely continuous functions \(f\).

A central feature of Lubinsky's characterization is the appearance of weighted Hardy conditions. Writing \(q\) for the conjugate exponent of \(p\), the condition at the positive end of the real line takes the form
\[
\lim_{x\to\infty}
\|W\|_{L_p(x,\infty)}
\|W^{-1}\|_{L_q(0,x)}
=0,
\tag{1.3}
\]

together with the corresponding condition at the negative end.

The purpose of the present article is to investigate the analogous problem on a finite interval:
\[
\boxed{
\text{Which weights on a finite interval }(c,d)
\text{ admit }L_p\text{ Jackson theorems?}
}
\]

Although the interval is bounded, the problem is not simply a restriction of the real-line theory. Finite endpoints introduce phenomena that require a different formulation of the Hardy conditions, particularly in the uniform norm. Furthermore, weights with nonintegrable endpoint singularities may admit weighted Jackson theorems, provided that the approximating polynomials satisfy suitable endpoint interpolation conditions.

Our objective is to develop a unified characterization that accommodates all these phenomena.

\subsection{Formulation of the problem}

Throughout this article, let
\[
I=(c,d),
\qquad
-\infty<c<d<\infty,
\tag{1.4}
\]

and suppose that
\[
W\in C(I),
\qquad
W(x)>0,\quad x\in I.
\tag{1.5}
\]

Unless explicitly stated otherwise, no integrability assumption is imposed on \(W\) at the endpoints.

For \(1\leq p\leq\infty\), define the weighted error of best polynomial approximation by
\[
E_n(f)_{W,p}
=
\inf_{P\in\mathcal P_n}
\|(f-P)W\|_{L_p(I)}.
\tag{1.6}
\]

The quantity in (1.6) is allowed to take the value \(+\infty\).

The natural class of functions under consideration is
\[
D_p(W)
=
\left\{
f\in AC_{\mathrm{loc}}(I):
f'W\in L_p(I)
\right\}.
\tag{1.7}
\]

In particular, we do not require that \(fW\in L_p(I)\). This distinction is essential when the weight is nonintegrable, since a function may possess a finite weighted approximation error even though the function itself does not belong to the weighted Lebesgue space.

{\bf Definition 1.1.} We say that \(W\) admits an eventual \(L_p\) Jackson theorem if there exist an integer \(n_0\geq0\) and a sequence of positive constants \(\{\eta_{n,p}\}_{n\geq n_0}\) satisfying
\[
\lim_{n\to\infty}\eta_{n,p}=0,
\tag{1.8}
\]

such that
\[
\boxed{
E_n(f)_{W,p}
\leq
\eta_{n,p}\|f'W\|_{L_p(I)},
\qquad f\in D_p(W),
}
\tag{1.9}
\]

for every \(n\geq n_0\).

If (1.9) holds for every \(n\geq1\), we say that \(W\) admits an \(L_p\) Jackson theorem.

The distinction between these two notions is unnecessary for integrable weights but becomes important when both endpoints are nonintegrable.

It is convenient to introduce the optimal Jackson constants
\[
\mathcal J_{n,p}(W)
=
\sup_{\substack{
f\in D_p(W)\\
\|f'W\|_{L_p(I)}\leq1
}}
E_n(f)_{W,p}.
\tag{1.10}
\]

Since the polynomial spaces are nested,
\[
\mathcal J_{n+1,p}(W)
\leq
\mathcal J_{n,p}(W).
\tag{1.11}
\]

Consequently, the unrestricted Jackson problem is equivalent to determining precisely when
\[
\boxed{
\lim_{n\to\infty}\mathcal J_{n,p}(W)=0.
}
\tag{1.12}
\]

\subsection{Integrable weights and localized Hardy conditions}
We first consider the case
\[
W\in L_p(I).
\tag{1.13}
\]

Under this assumption, every algebraic polynomial belongs to the corresponding weighted Lebesgue space.

For \(1\leq p<\infty\), the finite-interval analogue of Lubinsky's condition (1.3) is
\[
\lim_{x\to d^-}
\|W\|_{L_p(x,d)}
\|W^{-1}\|_{L_q(a,x)}
=0,
\tag{1.14}
\]

where \(a\in I\) is fixed, together with the left-endpoint condition
\[
\lim_{x\to c^+}
\|W\|_{L_p(c,x)}
\|W^{-1}\|_{L_q(x,a)}
=0.
\tag{1.15}
\]

However, these fixed-base conditions do not give the correct characterization when \(p=\infty\).

Indeed, consider the constant weight
\[
W(x)=1,
\qquad x\in I.
\]

The classical uniform Jackson theorem holds, whereas
\[
\|W\|_{L_\infty(x,d)}
\|W^{-1}\|_{L_1(a,x)}
=x-a
\longrightarrow d-a>0.
\tag{1.16}
\]

Thus a direct finite-interval analogue of (1.3) fails to characterize Jackson admissibility in the uniform norm.

To overcome this difficulty, we introduce the localized Hardy quantities
\[
\boxed{
\mathcal H_p^-(b)
=
\sup_{c<x<b}
\|W\|_{L_p(c,x)}
\|W^{-1}\|_{L_q(x,b)}
}
\tag{1.17}
\]

and
\[
\boxed{
\mathcal H_p^+(b)
=
\sup_{b<x<d}
\|W\|_{L_p(x,d)}
\|W^{-1}\|_{L_q(b,x)}.
}
\tag{1.18}
\]

Here and throughout,
\[
\frac1p+\frac1q=1,
\tag{1.19}
\]

with the usual conventions at \(p=1\) and \(p=\infty\).

The principal advantage of (1.17) and (1.18) is that they provide a unified characterization for the entire range \(1\leq p\leq\infty\).
\medskip

{\bf Theorem 1.2.} Let \(1\leq p\leq\infty\), and suppose that \(W\) is continuous and strictly positive on \(I\), with \(W\in L_p(I)\). Then the following assertions are equivalent:

(a) \(W\) admits an \(L_p\) Jackson theorem.

(b) The optimal Jackson constants satisfy
\[
\lim_{n\to\infty}\mathcal J_{n,p}(W)=0.
\tag{1.20}
\]

(c) The localized Hardy quantities satisfy
\[
\boxed{
\lim_{b\to c^+}\mathcal H_p^-(b)
=
\lim_{b\to d^-}\mathcal H_p^+(b)
=0.
}
\tag{1.21}
\]

(d) For some, and hence every, \(a\in I\), the weighted integration operator
\[
T_ag(x)
=
W(x)\int_a^x\frac{g(t)}{W(t)}\,dt
\tag{1.22}
\]

is compact on \(L_p(I)\).

(e) The normalized weighted Sobolev class
\[
\mathcal K_{p,a}
=
\left\{
fW:
f\in AC_{\mathrm{loc}}(I),\
f(a)=0,\
\|f'W\|_{L_p(I)}\leq1
\right\}
\tag{1.23}
\]

is relatively compact in \(L_p(I)\).

For \(1\leq p<\infty\), these assertions are also equivalent to the fixed-base conditions (1.14) and (1.15).

For \(p=\infty\), the localized Hardy conditions reduce to
\[
\boxed{
\lim_{b\to c^+}
\sup_{c<x<b}
W(x)\int_x^b\frac{dt}{W(t)}
=0
}
\tag{1.24}
\]

and
\[
\boxed{
\lim_{b\to d^-}
\sup_{b<x<d}
W(x)\int_b^x\frac{dt}{W(t)}
=0.
}
\tag{1.25}
\]

Theorem 1.2 identifies compactness, rather than merely boundedness of the weighted integration operator, as the fundamental analytic property underlying the existence of a Jackson theorem.

Boundedness guarantees a weighted Poincaré-type inequality. Compactness ensures that the normalized weighted Sobolev class can be approximated uniformly by finite-dimensional polynomial spaces with errors tending to zero.
\subsection{Nonintegrable weights and endpoint singularities}
One of the principal objectives of this article is to remove assumption (1.13).

At first sight, nonintegrability of the weight might appear to constitute an obstruction to weighted polynomial approximation. This is not the case.

For example, consider
\[
W(x)=\frac1x,
\qquad 0<x<1.
\tag{1.26}
\]

Although \(W\notin L_p(0,1)\) for every \(1\leq p\leq\infty\), this weight admits an \(L_p\) Jackson theorem.

The essential observation is that the approximating polynomial can interpolate the function at the singular endpoint. Polynomials of the form
\[
P(x)=f(0)+xQ(x)
\tag{1.27}
\]

compensate for the singularity through the factor \(x\).

More generally, sufficiently strong algebraic endpoint singularities require higher orders of polynomial vanishing.

This motivates the following definition.
\medskip

{\bf Definition 1.3.} For a fixed \(a\in I\), define the endpoint singularity indices
\[
\boxed{
k_c=k_c(p,W)
=
\min\left\{
k\in\mathbb N_0:
(x-c)^kW(x)\in L_p(c,a)
\right\}
}
\tag{1.28}
\]

and
\[
\boxed{
k_d=k_d(p,W)
=
\min\left\{
k\in\mathbb N_0:
(d-x)^kW(x)\in L_p(a,d)
\right\}.
}
\tag{1.29}
\]

The minimum of the empty set is interpreted as infinity.

These indices are independent of the choice of \(a\).

In particular,
\[
k_c=0
\quad\Longleftrightarrow\quad
W\in L_p(c,a),
\tag{1.30}
\]

and
\[
k_d=0
\quad\Longleftrightarrow\quad
W\in L_p(a,d).
\tag{1.31}
\]

If both indices are finite, the polynomial
\[
S(x)=(x-c)^{k_c}(d-x)^{k_d}
\tag{1.32}
\]

satisfies
\[
SW\in L_p(I).
\tag{1.33}
\]

Moreover, a polynomial \(P\) satisfies \(PW\in L_p(I)\) if and only if it is divisible by \(S\).

The finiteness of the singularity indices is therefore a necessary algebraic condition for eventual Jackson admissibility.

It is not, however, sufficient. Appropriate analytic conditions are also required.
\subsection{Forward and reverse Hardy conditions}

At an integrable endpoint, the natural Hardy operator integrates from an interior point toward the endpoint. At a nonintegrable endpoint, the natural operator integrates in the opposite direction, beginning at the endpoint itself.

We consequently distinguish between forward and reverse localized Hardy quantities.

The forward quantities are
\[
\mathcal F_{p,c}(b)
=
\sup_{c<x<b}
\|W\|_{L_p(c,x)}
\|W^{-1}\|_{L_q(x,b)}
\tag{1.34}
\]

and
\[
\mathcal F_{p,d}(b)
=
\sup_{b<x<d}
\|W\|_{L_p(x,d)}
\|W^{-1}\|_{L_q(b,x)}.
\tag{1.35}
\]

Thus
\[
\mathcal F_{p,c}=\mathcal H_p^-,
\qquad
\mathcal F_{p,d}=\mathcal H_p^+.
\tag{1.36}
\]

The reverse quantities are
\[
\boxed{
\mathcal R_{p,c}(b)
=
\sup_{c<x<b}
\|W\|_{L_p(x,b)}
\|W^{-1}\|_{L_q(c,x)}
}
\tag{1.37}
\]

and
\[
\boxed{
\mathcal R_{p,d}(b)
=
\sup_{b<x<d}
\|W\|_{L_p(b,x)}
\|W^{-1}\|_{L_q(x,d)}.
}
\tag{1.38}
\]

The reverse conditions have a natural interpretation in terms of endpoint traces.

For instance, if \(\mathcal R_{p,c}(b)<\infty\), then
\[
W^{-1}\in L_q(c,b),
\tag{1.39}
\]

and every \(f\in D_p(W)\) possesses a finite trace \(f(c)\).

The corresponding weighted Hardy inequality is
\[
\|(f-f(c))W\|_{L_p(c,b)}
\leq
K_p\mathcal R_{p,c}(b)
\|f'W\|_{L_p(c,b)},
\tag{1.40}
\]

where
\[
K_p=
\begin{cases}
p^{1/p}q^{1/q},&1<p<\infty,\\
1,&p=1,\infty.
\end{cases}
\tag{1.41}
\]

By contrast, at an integrable endpoint, the forward Hardy inequality takes the form
\[
\|(f-f(b))W\|_{L_p(c,b)}
\leq
K_p\mathcal F_{p,c}(b)
\|f'W\|_{L_p(c,b)}.
\tag{1.42}
\]

The distinction between subtracting the endpoint trace \(f(c)\) and subtracting the interior value \(f(b)\) is fundamental to the unrestricted characterization.
\subsection{The unrestricted characterization}

We now state the most general characterization established in this article.
\medskip

{\bf Theorem 1.4.} Let \(I=(c,d)\) be a finite interval, let \(1\leq p\leq\infty\), and suppose that \(W\) is continuous and strictly positive on \(I\).

Then \(W\) admits an eventual \(L_p\) Jackson theorem if and only if the following conditions hold:

(a) Both endpoint singularity indices are finite:
\[
\boxed{k_c<\infty,\qquad k_d<\infty.}
\tag{1.43}
\]

(b) At the left endpoint,
\[
\boxed{
\begin{cases}
\displaystyle
\lim_{b\to c^+}\mathcal F_{p,c}(b)=0,
&k_c=0,\\[3mm]
\displaystyle
\lim_{b\to c^+}\mathcal R_{p,c}(b)=0,
&k_c>0.
\end{cases}
}
\tag{1.44}
\]

(c) At the right endpoint,
\[
\boxed{
\begin{cases}
\displaystyle
\lim_{b\to d^-}\mathcal F_{p,d}(b)=0,
&k_d=0,\\[3mm]
\displaystyle
\lim_{b\to d^-}\mathcal R_{p,d}(b)=0,
&k_d>0.
\end{cases}
}
\tag{1.45}
\]

Thus eventual Jackson admissibility is characterized by a combination of finite polynomial orders of endpoint vanishing and appropriate localized Hardy conditions.

Theorem 1.4 extends Theorem 1.2 to arbitrary continuous positive weights. When \(W\in L_p(I)\), both singularity indices vanish, and the unrestricted characterization reduces to the forward localized Hardy conditions.

When an endpoint is nonintegrable, the reverse Hardy condition replaces the forward condition.

This change in the direction of integration is one of the distinguishing features of the finite-interval theory.
\subsection{Endpoint interpolation and corrected compactness}

The unrestricted characterization also admits a natural operator-theoretic formulation.

Suppose that \(k_c,k_d<\infty\), and that the appropriate endpoint traces exist.

When both endpoints are nonintegrable, let \(R_f\) denote the unique Hermite interpolation polynomial of degree at most \(k_c+k_d-1\) satisfying
\[
R_f(c)=f(c),
\qquad
R_f(d)=f(d),
\tag{1.46}
\]

and
\[
R_f^{(j)}(c)=0,
\qquad 1\leq j<k_c,
\tag{1.47}
\]

\[
R_f^{(j)}(d)=0,
\qquad 1\leq j<k_d.
\tag{1.48}
\]

If only one endpoint is nonintegrable, we take \(R_f\) to be the constant equal to the corresponding endpoint trace.

If both endpoints are integrable, we take \(R_f=0\).

We emphasize that the higher-order conditions in (1.47) and (1.48) are imposed on the interpolation polynomial. No corresponding higher-order differentiability of \(f\) is assumed.

For \(g\in L_p(I)\), define
\[
f_g(x)=\int_a^x\frac{g(t)}{W(t)}\,dt
\tag{1.49}
\]

and introduce the endpoint-corrected weighted integration operator
\[
\boxed{
\widetilde T_ag
=
W(f_g-R_{f_g}).
}
\tag{1.50}
\]

{\bf Theorem 1.5.} Suppose that \(k_c,k_d<\infty\) and that \(W^{-1}\) belongs to the appropriate conjugate Lebesgue space near every nonintegrable endpoint.

Then the following assertions are equivalent:

(a) \(W\) admits an eventual \(L_p\) Jackson theorem.

(b) The forward and reverse localized Hardy conditions in Theorem 1.4 hold.

(c) The corrected integration operator
\[
\widetilde T_a:L_p(I)\longrightarrow L_p(I)
\tag{1.51}
\]

is well defined and compact.

(d) The corrected normalized weighted Sobolev class
\[
\widetilde{\mathcal K}_{p,a}
=
\left\{
(f-R_f)W:
f\in D_p(W),\
f(a)=0,\
\|f'W\|_p\leq1
\right\}
\tag{1.52}
\]

is relatively compact in \(L_p(I)\).

This theorem demonstrates that compactness remains the underlying analytic principle even in the presence of nonintegrable endpoint singularities.

The difference is that the integration operator must first be corrected by subtracting the appropriate endpoint interpolation polynomial.
1.7. The minimum polynomial degree
Endpoint singularities introduce a further phenomenon that has no counterpart in the ordinary integrable-weight formulation: the Jackson constants may be infinite for certain low polynomial degrees, even though they tend to zero as the degree tends to infinity.

Define
\[
N_*=
\begin{cases}
0,&k_c=0\text{ or }k_d=0,\\
k_c+k_d-1,&k_c>0,\ k_d>0.
\end{cases}
\tag{1.53}
\]

{\bf Theorem 1.6.} Suppose that \(W\) satisfies the conditions of Theorem 1.4. Then
\[
\boxed{
\mathcal J_{n,p}(W)<\infty
\quad\Longleftrightarrow\quad
n\geq N_*.
}
\tag{1.54}
\]

Furthermore,
\[
\lim_{n\to\infty}\mathcal J_{n,p}(W)=0.
\tag{1.55}
\]

Consequently, an eventually admissible weight admits an \(L_p\) Jackson theorem valid for every \(n\geq1\) if and only if at least one endpoint is integrable, or both endpoint singularity indices equal one.

For example, consider
\[
W(x)=\frac1{x^2(1-x)^2},
\qquad 0<x<1.
\tag{1.56}
\]

For every \(1\leq p\leq\infty\),
\[
k_c=k_d=2.
\]

Hence
\[
N_*=3,
\tag{1.57}
\]

and
\[
\mathcal J_{1,p}(W)
=
\mathcal J_{2,p}(W)
=\infty,
\tag{1.58}
\]

whereas
\[
\mathcal J_{n,p}(W)<\infty,
\qquad n\geq3,
\tag{1.59}
\]

and
\[
\mathcal J_{n,p}(W)\longrightarrow0.
\tag{1.60}
\]

The degree threshold is explained by the four Hermite interpolation conditions at the two endpoints.

Thus the unrestricted Jackson problem involves not only analytic compactness but also an exact algebraic constraint on the degree of the approximating polynomial.
\subsection{Classical and nonclassical examples}

The characterization developed in this article applies to a broad range of weights.

A particularly important consequence concerns generalized Jacobi weights
\[
W_{\alpha,\beta}(x)
=
(x-c)^\alpha(d-x)^\beta,
\qquad \alpha,\beta\in\mathbb R.
\tag{1.61}
\]

In the classical integrable setting, the exponents are restricted by
\[
\alpha,\beta>-\frac1p,
\qquad 1\leq p<\infty,
\tag{1.62}
\]

or
\[
\alpha,\beta\geq0,
\qquad p=\infty.
\tag{1.63}
\]

Our unrestricted characterization removes these restrictions for eventual Jackson admissibility.
\medskip

{\bf Theorem 1.7.} For every \(1\leq p\leq\infty\) and every pair \(\alpha,\beta\in\mathbb R\), the generalized Jacobi weight \(W_{\alpha,\beta}\) admits an eventual \(L_p\) Jackson theorem.

The singularity indices are explicitly given, for \(1\leq p<\infty\), by
\[
k_c=
\max\left\{
0,
\left\lfloor-\alpha-\frac1p\right\rfloor+1
\right\},
\tag{1.64}
\]

\[
k_d=
\max\left\{
0,
\left\lfloor-\beta-\frac1p\right\rfloor+1
\right\}.
\tag{1.65}
\]

For \(p=\infty\),
\[
k_c=\max\{0,\lceil-\alpha\rceil\},
\qquad
k_d=\max\{0,\lceil-\beta\rceil\}.
\tag{1.66}
\]

The minimum degree for finite Jackson constants is then determined by (1.53).

The result extends further to regularly varying endpoint weights.
\medskip

{\bf Theorem 1.8.} Suppose that \(W\) is continuous and strictly positive on \(I\), and that
\[
W(c+s)\asymp s^\alpha L_c(s),
\qquad s\to0^+,
\tag{1.67}
\]

and
\[
W(d-s)\asymp s^\beta L_d(s),
\qquad s\to0^+,
\tag{1.68}
\]

where \(\alpha,\beta\in\mathbb R\), and \(L_c,L_d\) are positive continuous functions slowly varying at zero.

Then \(W\) admits an eventual \(L_p\) Jackson theorem for every
\[
1\leq p\leq\infty.
\tag{1.69}
\]

This includes algebraic, logarithmic and logarithmically modified Jacobi weights, including critical integrable and nonintegrable cases.

We also investigate exponentially vanishing weights of the form
\[
W(x)
=
\exp\left(
-\frac{A}{(x-c)^\gamma}
-\frac{B}{(d-x)^\delta}
\right),
\qquad A,B,\gamma,\delta>0.
\tag{1.70}
\]

Such weights admit \(L_p\) Jackson theorems for every \(1\leq p\leq\infty\).

In contrast, a weight satisfying
\[
W(x)\asymp
\exp\left(\frac{A}{(x-c)^\gamma}\right),
\qquad x\to c^+,
\tag{1.71}
\]

has an infinite left-endpoint singularity index and therefore cannot admit an eventual Jackson theorem for any \(p\).

These examples reveal a fundamental asymmetry between rapidly vanishing and rapidly increasing weights.
\subsection{Dependence on the exponent and counterexamples}
Another important question concerns the dependence of Jackson admissibility on \(p\).

For integrable weights, define the admissibility spectrum
\[
 A(W)
=
\left\{
p\in[1,\infty]:
W\in L_p(I),\
\lim_{n\to\infty}\mathcal J_{n,p}(W)=0
\right\}.
\tag{1.72}
\]

The localized Hardy characterization permits an interpolation argument.

If
\[
\frac1p
=
\frac{1-\theta}{p_0}
+
\frac{\theta}{p_1},
\qquad 0<\theta<1,
\tag{1.73}
\]

then Hölder's inequality yields
\[
\mathcal H_p^\pm(b;W)
\leq
\mathcal H_{p_0}^\pm(b;W)^{1-\theta}
\mathcal H_{p_1}^\pm(b;W)^\theta.
\tag{1.74}
\]

Consequently, \(A(W)\) is necessarily an interval, possibly empty or consisting of a single point.

Nevertheless, admissibility for one exponent does not imply admissibility for every exponent.

By constructing continuous positive weights with appropriately chosen valleys and peaks accumulating at an endpoint, we investigate the separation of the admissible exponent classes.

These constructions also demonstrate that boundedness and continuity of a weight, even together with continuous extension to a finite endpoint, are not sufficient to guarantee a weighted Jackson theorem.

In the unrestricted setting, the corresponding spectrum is
\[
 A_{\mathrm{ev}}(W)
=
\left\{
p\in[1,\infty]:
\lim_{n\to\infty}\mathcal J_{n,p}(W)=0
\right\}.
\tag{1.75}
\]

The structure of this spectrum is more delicate because the singularity indices may depend on \(p\). In particular, a transition from an integrable endpoint to a nonintegrable endpoint changes the direction of the relevant Hardy condition.
\subsection{Quantitative estimates and essential norms}

In addition to qualitative characterizations, we obtain quantitative upper bounds for the optimal Jackson constants.

For integrable weights and \(1<p\leq\infty\), one such estimate is
\[
\begin{aligned}
\mathcal J_{n,p}(W)
\leq{}&
K_p\max\{
\mathcal H_p^-(u),
\mathcal H_p^+(v)
\}\\
&+
\frac{
C_p(d-c)^{1/q}\|W\|_p
}{
n^{1/q}\min_{x\in[u,v]}W(x)
},
\end{aligned}
\tag{1.76}
\]

where
\[
c<u<a<v<d.
\]

The first term measures the endpoint truncation error, while the second measures the polynomial approximation error on the truncated interval.

Analogous estimates are established for \(p=1\) and for nonintegrable weights after endpoint interpolation.

These estimates yield explicit, though not necessarily optimal, convergence rates for various algebraic, logarithmic and exponentially vanishing weights.

We also investigate the failure of compactness when the localized Hardy quantities remain bounded but do not tend to zero.

For \(W\in L_p(I)\), suppose that \(T_a\) is bounded on \(L_p(I)\), and define
\[
\Lambda_p^-=
\lim_{b\to c^+}\mathcal H_p^-(b),
\tag{1.77}
\]

\[
\Lambda_p^+=
\lim_{b\to d^-}\mathcal H_p^+(b),
\tag{1.78}
\]

and
\[
\Lambda_p=\max\{\Lambda_p^-,\Lambda_p^+\}.
\tag{1.79}
\]

The quantity \(\Lambda_p\) measures the residual endpoint obstruction to compactness.
\medskip

{\bf Theorem 1.9.} Suppose that \(W\in L_p(I)\) and that \(T_a\) is bounded on \(L_p(I)\). Then
\[
\boxed{
\Lambda_p
\leq
\|T_a\|_{\mathrm{ess}}
\leq
K_p\Lambda_p,
}
\tag{1.80}
\]

and
\[
\boxed{
\Lambda_p
\leq
\lim_{n\to\infty}\mathcal J_{n,p}(W)
\leq
K_p\Lambda_p.
}
\tag{1.81}
\]

In particular, at the extreme exponents \(p=1\) and \(p=\infty\),
\[
\boxed{
\lim_{n\to\infty}\mathcal J_{n,p}(W)
=
\|T_a\|_{\mathrm{ess}}
=
\Lambda_p.
}
\tag{1.82}
\]

Here \(\|T_a\|_{\mathrm{ess}}\) denotes the distance from \(T_a\) to the space of compact operators on \(L_p(I)\).

The identity (1.82) provides an exact quantitative description of the failure of Jackson admissibility at the two extreme exponents.

It also establishes a connection between weighted polynomial approximation, essential norms of Hardy-type operators and compact weighted Sobolev embeddings.

\subsection{Methods and principal contributions}
The proofs developed in this article combine several classical tools in approximation theory and functional analysis.

Weighted Hardy inequalities provide explicit estimates for the norms of localized integration operators. Endpoint truncation then reduces the global weighted approximation problem to approximation on compact interior intervals.

Compactness of the truncated operators follows from one-dimensional Sobolev compactness and the Arzelà–Ascoli theorem. Polynomial density and finite-dimensional approximation arguments convert compactness into uniform Jackson estimates.

For nonintegrable weights, these arguments are supplemented by endpoint trace estimates and Hermite interpolation. Factoring out the polynomial
\[
S(x)=(x-c)^{k_c}(d-x)^{k_d}
\tag{1.83}
\]

reduces the truncated singular approximation problem to polynomial approximation with an integrable effective weight \(SW\).

The principal contributions of the article are the following:

1. A necessary and sufficient localized Hardy characterization for integrable weights, valid uniformly for all \(1\leq p\leq\infty\).

2. A compactness characterization in terms of weighted integration operators and normalized weighted Sobolev classes.

3. An unrestricted characterization for arbitrary continuous positive weights, including nonintegrable endpoint singularities.

4. The introduction of endpoint singularity indices and the corresponding forward and reverse Hardy conditions.

5. An exact determination of the minimum polynomial degree for which the Jackson constants are finite.

6. Applications to generalized Jacobi weights with arbitrary real exponents, regularly varying weights, logarithmically modified weights and exponentially vanishing weights.

7. Counterexamples and separation results illustrating the dependence of Jackson admissibility on the exponent \(p\).

8. Quantitative Jackson estimates and essential-norm bounds, including exact limiting identities for \(p=1\) and \(p=\infty\).

The resulting theory provides a unified framework in which analytic endpoint conditions and algebraic interpolation requirements jointly determine weighted Jackson admissibility.
1.12. Organization of the article
The remainder of the article is organized as follows.

Section 2 develops the weighted Hardy inequalities and localized endpoint conditions used throughout the paper. The equivalence between localized and fixed-base conditions is established for \(1\leq p<\infty\), and endpoint truncation estimates are derived.

Section 3 investigates boundedness and compactness of weighted integration operators. It establishes the connection between localized Hardy conditions, compact weighted Sobolev embeddings and uniform approximation by finite-dimensional spaces.

Section 4 proves the principal characterization for integrable weights in the range \(1\leq p<\infty\). Quantitative Jackson estimates and bounds for the limiting optimal Jackson constants are also obtained.

Section 5 treats the uniform norm. The failure of the fixed-base Hardy condition is explained, and a unified characterization valid for the entire range \(1\leq p\leq\infty\) is established.

Section 6 applies the characterization to classical and nonclassical weights, including Jacobi weights, logarithmically modified Jacobi weights, exponentially vanishing weights and regularly varying weights.

Section 7 develops counterexamples, investigates the separation of admissible exponent classes and establishes interpolation properties of the admissibility spectrum.

Section 8 removes the integrability assumption. Endpoint singularity indices, reverse Hardy conditions and Hermite interpolation are introduced, leading to the unrestricted characterization and the exact minimum-degree theorem. Applications to singular Jacobi and regularly varying weights are developed.

Section 9 presents quantitative estimates for arbitrary admissible weights, strengthens the essential-norm results, establishes exact limiting Jackson constants at the extreme exponents, and discusses further extensions and open problems.

The central theme of the article may be summarized by the equivalence
\[
\boxed{
\begin{gathered}
\text{Eventual weighted Jackson admissibility}\\[2mm]
\Updownarrow\\[2mm]
\text{Finite endpoint singularity indices}\\
+\text{ vanishing localized Hardy conditions}\\[2mm]
\Updownarrow\\[2mm]
\text{Compactness of weighted integration}\\
\text{after appropriate endpoint interpolation}.
\end{gathered}
}
\tag{1.84}
\]

This equivalence extends the Hardy-inequality approach underlying Lubinsky's real-line characterization to finite intervals, while incorporating the additional analytic and algebraic phenomena associated with finite endpoint singularities.

\section{Weighted Hardy inequalities and localized endpoint conditions}

\cite{B,BRA,HLP,KP,KMP,MU, OK,S,SS} In this section, we establish the preliminary results concerning weighted Hardy inequalities that will be used in the proof of Theorem 1.1. In particular, we investigate the localized Hardy quantities introduced in Section 1 and establish their relationship with fixed-base Hardy quantities and weighted integration operators.

Throughout, let
\[
I=(c,d),\qquad -\infty<c<d<\infty,
\]

and let \(1\leq p\leq\infty\), with conjugate exponent \(q\) satisfying
\[
\frac1p+\frac1q=1.
\]

We assume that \(W:I\to(0,\infty)\) is continuous and that
\[
W\in L_p(I).
\tag{2.1}
\]

Unless otherwise indicated, constants are independent of the functions being approximated.
\subsection{ A weighted Hardy inequality}

We begin with the classical weighted Hardy inequality in a form appropriate to our setting.

{\bf Lemma 2.1.} Let \(c<b<d\), and define
\[
B_p(b,d):=
\sup_{b<x<d}
\left\{
\|W\|_{L_p(x,d)}
\|W^{-1}\|_{L_q(b,x)}
\right\}.
\tag{2.2}
\]

Then the inequality
\[
\left\|
W(x)\int_b^x\frac{g(t)}{W(t)}\,dt
\right\|_{L_p(b,d)}
\leq
C\|g\|_{L_p(b,d)}
\tag{2.3}
\]

holds for every \(g\in L_p(b,d)\) if and only if
\[
B_p(b,d)<\infty.
\tag{2.4}
\]

Moreover, if \(C_{\mathrm{opt}}\) denotes the optimal constant in (2.3), then
\[
B_p(b,d)
\leq C_{\mathrm{opt}}
\leq K_p B_p(b,d),
\tag{2.5}
\]

where
\[
K_p=
\begin{cases}
p^{1/p}q^{1/q},&1<p<\infty,\\
1,&p=1\text{ or }p=\infty.
\end{cases}
\tag{2.6}
\]

{\bf Proof}. For \(1<p<\infty\), this is the classical two-weight Hardy inequality applied with the output and input weights both equal to \(W^p\), after writing
\[
h(t)=\frac{g(t)}{W(t)}.
\]

The standard Hardy criterion is
\[
\sup_{b<x<d}
\left(\int_x^d W(t)^p\,dt\right)^{1/p}
\left(\int_b^x W(t)^{-q}\,dt\right)^{1/q}
<\infty,
\]

and the classical bounds for the optimal constant give (2.5).

For completeness, necessity follows directly by testing (2.3). Fix \(s\in(b,d)\) and set
\[
g_s(t)=W(t)^{1-q}\mathbf 1_{(b,s)}(t).
\]

Since \(p(1-q)=-q\),
\[
\|g_s\|_{L_p(b,d)}
=
\left(\int_b^sW(t)^{-q}\,dt\right)^{1/p}.
\]

For \(x\geq s\),
\[
\int_b^x\frac{g_s(t)}{W(t)}\,dt
=
\int_b^sW(t)^{-q}\,dt.
\]

Consequently,
\[
\begin{aligned}
&\left\|
W(x)\int_b^x\frac{g_s(t)}{W(t)}\,dt
\right\|_{L_p(b,d)}
\\
&\qquad\geq
\|W\|_{L_p(s,d)}
\int_b^sW(t)^{-q}\,dt.
\end{aligned}
\]

Dividing by \(\|g_s\|_{L_p(b,d)}\), we obtain
\[
C_{\mathrm{opt}}
\geq
\|W\|_{L_p(s,d)}
\|W^{-1}\|_{L_q(b,s)}.
\]

Taking the supremum over \(s\) establishes the lower bound in (2.5).

We next consider the endpoint cases.

If \(p=1\), Tonelli's theorem gives
\[
\begin{aligned}
&\int_b^d W(x)
\left|\int_b^x\frac{g(t)}{W(t)}\,dt\right|dx
\\
&\qquad\leq
\int_b^d
\frac{|g(t)|}{W(t)}
\left(\int_t^dW(x)\,dx\right)dt.
\end{aligned}
\]

Thus the optimal constant is
\[
C_{\mathrm{opt}}
=
\sup_{b<t<d}
\frac{1}{W(t)}
\int_t^dW(x)\,dx.
\tag{2.7}
\]

The equality follows by choosing nonnegative functions \(g\) concentrated near points at which the expression in (2.7) approaches its supremum.

Since
\[
\begin{aligned}
B_1(b,d)
&=
\sup_{b<x<d}
\left\{
\left(\int_x^dW(t)\,dt\right)
\sup_{b<s<x}\frac1{W(s)}
\right\}\\
&=
\sup_{b<s<d}
\frac1{W(s)}\int_s^dW(t)\,dt,
\end{aligned}
\]

we conclude that
\[
C_{\mathrm{opt}}=B_1(b,d).
\]

Finally, if \(p=\infty\), then
\[
W(x)
\left|\int_b^x\frac{g(t)}{W(t)}\,dt\right|
\leq
W(x)\int_b^x\frac{dt}{W(t)}
\|g\|_{L_\infty(b,d)}.
\]

Equality in the corresponding operator norm is obtained by taking \(g\equiv1\). Therefore,
\[
C_{\mathrm{opt}}
=
\sup_{b<x<d}
W(x)\int_b^x\frac{dt}{W(t)}.
\tag{2.8}
\]

On the other hand,
\[
\begin{aligned}
B_\infty(b,d)
&=
\sup_{b<x<d}
\left\{
\sup_{x<y<d}W(y)
\int_b^x\frac{dt}{W(t)}
\right\}\\
&=
\sup_{b<y<d}
W(y)\int_b^y\frac{dt}{W(t)}.
\end{aligned}
\]

Hence
\[
C_{\mathrm{opt}}=B_\infty(b,d).
\]

This completes the proof. \(\square\)

By reflection, Lemma 2.1 also yields the following result.

{\bf Corollary 2.2}. Let \(c<b<d\), and define
\[
B_p(c,b):=
\sup_{c<x<b}
\left\{
\|W\|_{L_p(c,x)}
\|W^{-1}\|_{L_q(x,b)}
\right\}.
\tag{2.9}
\]

Then
\[
\left\|
W(x)\int_x^b\frac{g(t)}{W(t)}\,dt
\right\|_{L_p(c,b)}
\leq
K_p B_p(c,b)\|g\|_{L_p(c,b)},
\tag{2.10}
\]

provided \(B_p(c,b)<\infty\). Furthermore, the optimal constant in (2.10) lies between \(B_p(c,b)\) and \(K_pB_p(c,b)\).
2.2. Localized Hardy quantities
Recall the quantities
\[
\mathcal H_p^+(b)
=
\sup_{b<x<d}
\left\{
\|W\|_{L_p(x,d)}
\|W^{-1}\|_{L_q(b,x)}
\right\}
\tag{2.11}
\]

and
\[
\mathcal H_p^-(b)
=
\sup_{c<x<b}
\left\{
\|W\|_{L_p(c,x)}
\|W^{-1}\|_{L_q(x,b)}
\right\}.
\tag{2.12}
\]

These quantities measure the norms, up to the multiplicative constant \(K_p\), of the weighted integration operators restricted to neighborhoods of the endpoints.

We first record their elementary monotonicity properties.

{\bf Lemma 2.3}. The function
\[
b\longmapsto\mathcal H_p^+(b)
\]

is nonincreasing on \((c,d)\), while
\[
b\longmapsto\mathcal H_p^-(b)
\]

is nondecreasing on \((c,d)\).

In particular, the limits
\[
\lim_{b\to d^-}\mathcal H_p^+(b)
\quad\text{and}\quad
\lim_{b\to c^+}\mathcal H_p^-(b)
\tag{2.13}
\]

exist in the extended nonnegative real numbers.

{\bf Proof}. Suppose that \(c<b_1<b_2<d\). For \(x>b_2\),
\[
\|W^{-1}\|_{L_q(b_2,x)}
\leq
\|W^{-1}\|_{L_q(b_1,x)}.
\]

Consequently,
\[
\begin{aligned}
\mathcal H_p^+(b_2)
&\leq
\sup_{b_2<x<d}
\left\{
\|W\|_{L_p(x,d)}
\|W^{-1}\|_{L_q(b_1,x)}
\right\}\\
&\leq\mathcal H_p^+(b_1).
\end{aligned}
\]

The corresponding assertion for \(\mathcal H_p^-\) follows analogously. \(\square\)

The following result provides the basic endpoint estimates needed in subsequent sections.
\medskip

{\bf Lemma 2.4.} Let \(f\in AC_{\mathrm{loc}}(c,d)\) satisfy
\[
\|f'W\|_{L_p(c,d)}<\infty.
\]

Then, for every \(b\in(c,d)\),
\[
\boxed{
\|(f-f(b))W\|_{L_p(b,d)}
\leq
K_p\mathcal H_p^+(b)
\|f'W\|_{L_p(b,d)}
}
\tag{2.14}
\]

and
\[
\boxed{
\|(f-f(b))W\|_{L_p(c,b)}
\leq
K_p\mathcal H_p^-(b)
\|f'W\|_{L_p(c,b)}.
}
\tag{2.15}
\]

These estimates are understood as finite bounds whenever the corresponding Hardy quantities are finite.

{\bf Proof.} By local absolute continuity,
\[
f(x)-f(b)=\int_b^xf'(t)\,dt,
\qquad b<x<d.
\]

Setting
\[
g(t)=f'(t)W(t),
\]

we have
\[
(f(x)-f(b))W(x)
=
W(x)\int_b^x\frac{g(t)}{W(t)}\,dt.
\]

The estimate (2.14) now follows from Lemma 2.1.

Similarly, for \(c<x<b\),
\[
f(x)-f(b)=-\int_x^bf'(t)\,dt,
\]

and (2.15) follows from Corollary 2.2. \(\square\)
2.3. Equivalence with fixed-base conditions for finite \(p\)
Fix \(a\in(c,d)\). For \(a<x<d\), define
\[
H_{p,a}^+(x)
=
\|W\|_{L_p(x,d)}
\|W^{-1}\|_{L_q(a,x)},
\tag{2.16}
\]

and, for \(c<x<a\), define
\[
H_{p,a}^-(x)
=
\|W\|_{L_p(c,x)}
\|W^{-1}\|_{L_q(x,a)}.
\tag{2.17}
\]

These are the direct finite-interval analogues of the Hardy quantities appearing in Lubinsky's characterization on the real line.

{\bf Theorem 2.5}. Suppose that \(1\leq p<\infty\) and that \(W\in L_p(c,d)\). Then the following conditions are equivalent:

(a)
\[
\lim_{b\to d^-}\mathcal H_p^+(b)=0.
\tag{2.18}
\]

(b)
\[
\lim_{x\to d^-}H_{p,a}^+(x)=0.
\tag{2.19}
\]

Similarly, the following conditions are equivalent:

(c)
\[
\lim_{b\to c^+}\mathcal H_p^-(b)=0.
\tag{2.20}
\]

(d)
\[
\lim_{x\to c^+}H_{p,a}^-(x)=0.
\tag{2.21}
\]

Furthermore, conditions (2.19) and (2.21) are independent of the choice of the interior point \(a\).

{\bf Proof.} We prove the assertions concerning the right endpoint.

Suppose first that (2.19) holds. For \(a<b<x<d\),
\[
\|W^{-1}\|_{L_q(b,x)}
\leq
\|W^{-1}\|_{L_q(a,x)}.
\]

Therefore,
\[
\mathcal H_p^+(b)
\leq
\sup_{b<x<d}H_{p,a}^+(x).
\tag{2.22}
\]

Letting \(b\to d^-\), we obtain (2.18).

Conversely, suppose that (2.18) holds. Fix \(b\in(a,d)\). For \(b<x<d\),
\[
\begin{aligned}
\|W^{-1}\|_{L_q(a,x)}
&\leq
\|W^{-1}\|_{L_q(a,b)}\\
&\quad+
\|W^{-1}\|_{L_q(b,x)}.
\end{aligned}
\]

This inequality is valid also when \(q=\infty\). Multiplication by \(\|W\|_{L_p(x,d)}\) yields
\[
\begin{aligned}
H_{p,a}^+(x)
&\leq
\|W\|_{L_p(x,d)}
\|W^{-1}\|_{L_q(a,b)}\\
&\quad+
\mathcal H_p^+(b).
\end{aligned}
\tag{2.23}
\]

Since \(W\) is continuous and positive on the compact interval \([a,b]\),
\[
\|W^{-1}\|_{L_q(a,b)}<\infty.
\]

Moreover, since \(p<\infty\) and \(W\in L_p(c,d)\),
\[
\lim_{x\to d^-}\|W\|_{L_p(x,d)}=0.
\tag{2.24}
\]

Consequently,
\[
\limsup_{x\to d^-}H_{p,a}^+(x)
\leq
\mathcal H_p^+(b).
\]

Letting \(b\to d^-\), we obtain (2.19).

The proof of the equivalence between (2.20) and (2.21) follows by reflection.

Finally, the localized conditions (2.18) and (2.20) do not involve the point \(a\). Their equivalence with the corresponding fixed-base conditions establishes the asserted independence. \(\square\)
\medskip

{\bf Remark 2.6.} The restriction \(p<\infty\) in Theorem 2.5 is essential. The proof uses the absolute continuity of the \(L_p\) norm, expressed in (2.24). This property fails in general for \(p=\infty\).
\medskip

For example, if \(W\equiv1\), then
\[
\mathcal H_\infty^+(b)=d-b\longrightarrow0,
\]

whereas
\[
H_{\infty,a}^+(x)=x-a\longrightarrow d-a>0.
\]

Thus the localized formulation is strictly more appropriate for a unified treatment of all exponents.
\subsection{Explicit formulations for the endpoint exponents}

For \(p=1\) and \(p=\infty\), the localized Hardy quantities admit particularly simple representations.
\medskip

{\bf Proposition 2.7}. For every \(b\in(c,d)\),
\[
\boxed{
\mathcal H_1^+(b)
=
\sup_{b<x<d}
\frac{1}{W(x)}
\int_x^dW(t)\,dt
}
\tag{2.25}
\]

and
\[
\boxed{
\mathcal H_1^-(b)
=
\sup_{c<x<b}
\frac{1}{W(x)}
\int_c^xW(t)\,dt.
}
\tag{2.26}
\]

Furthermore,
\[
\boxed{
\mathcal H_\infty^+(b)
=
\sup_{b<x<d}
W(x)\int_b^x\frac{dt}{W(t)}
}
\tag{2.27}
\]

and
\[
\boxed{
\mathcal H_\infty^-(b)
=
\sup_{c<x<b}
W(x)\int_x^b\frac{dt}{W(t)}.
}
\tag{2.28}
\]

{\bf Proof}. The right-endpoint identities (2.25) and (2.27) were established in the proof of Lemma 2.1. The remaining identities follow by reflection. \(\square\)
\medskip

An immediate consequence is the following simplification of the endpoint conditions when \(p=1\).
\medskip

{\bf Corollary 2.8}. Suppose that \(W\in L_1(c,d)\). Then the localized endpoint conditions
\[
\lim_{b\to d^-}\mathcal H_1^+(b)=0
\]

and
\[
\lim_{b\to c^+}\mathcal H_1^-(b)=0
\]

are equivalent, respectively, to
\[
\boxed{
\lim_{x\to d^-}
\frac{\displaystyle\int_x^dW(t)\,dt}{W(x)}
=0
}
\tag{2.29}
\]

and
\[
\boxed{
\lim_{x\to c^+}
\frac{\displaystyle\int_c^xW(t)\,dt}{W(x)}
=0.
}
\tag{2.30}
\]

In particular, the \(L_1\) endpoint conditions can be expressed entirely in terms of the weight and its cumulative integrals.

\subsection{Shifting weighted Hardy inequalities}
For finite \(p\), the vanishing of the localized Hardy quantities is equivalent to a uniform smallness property for functions near the endpoints.

Fix \(a\in(c,d)\) and introduce the normalized class
\[
\mathcal B_{p,a}
=
\left\{
f\in AC_{\mathrm{loc}}(c,d):
f(a)=0,\ 
\|f'W\|_{L_p(c,d)}\leq1
\right\}.
\tag{2.31}
\]

For \(a<b<d\), define
\[
M_{p,a}^+(b)
=
\sup_{f\in\mathcal B_{p,a}}
\|fW\|_{L_p(b,d)}.
\tag{2.32}
\]

Similarly, for \(c<b<a\), define
\[
M_{p,a}^-(b)
=
\sup_{f\in\mathcal B_{p,a}}
\|fW\|_{L_p(c,b)}.
\tag{2.33}
\]

{\bf Theorem 2.9.} Let \(1\leq p\leq\infty\). Then, for \(a<b<d\),
\[
\boxed{
\sup_{b\leq x<d}H_{p,a}^+(x)
\leq
M_{p,a}^+(b)
\leq
(1+K_p)
\sup_{b\leq x<d}H_{p,a}^+(x).
}
\tag{2.34}
\]

Similarly, for \(c<b<a\),
\[
\boxed{
\sup_{c<x\leq b}H_{p,a}^-(x)
\leq
M_{p,a}^-(b)
\leq
(1+K_p)
\sup_{c<x\leq b}H_{p,a}^-(x).
}
\tag{2.35}
\]

The inequalities are interpreted in the extended nonnegative real numbers.

{\bf Proof}. We establish (2.34).

Let \(f\in\mathcal B_{p,a}\). Since \(f(a)=0\), Hölder's inequality gives
\[
\begin{aligned}
|f(b)|
&\leq
\int_a^b|f'(t)|\,dt\\
&\leq
\|f'W\|_{L_p(a,b)}
\|W^{-1}\|_{L_q(a,b)}\\
&\leq
\|W^{-1}\|_{L_q(a,b)}.
\end{aligned}
\tag{2.36}
\]

By the triangle inequality and Lemma 2.4,
\[
\begin{aligned}
\|fW\|_{L_p(b,d)}
&\leq
|f(b)|\|W\|_{L_p(b,d)}
\\
&\quad+
\|(f-f(b))W\|_{L_p(b,d)}\\
&\leq
H_{p,a}^+(b)
+
K_p\mathcal H_p^+(b).
\end{aligned}
\tag{2.37}
\]

Since
\[
\mathcal H_p^+(b)
\leq
\sup_{b<x<d}H_{p,a}^+(x),
\]

we conclude that
\[
M_{p,a}^+(b)
\leq
(1+K_p)
\sup_{b\leq x<d}H_{p,a}^+(x).
\]

For the lower bound, fix \(s\in[b,d)\). Let \(g\geq0\) be supported in \((a,s)\), with
\[
\|g\|_{L_p(a,s)}\leq1,
\]

and define
\[
f_g(x)=
\begin{cases}
0,&c<x\leq a,\\[2mm]
\displaystyle\int_a^x\frac{g(t)}{W(t)}\,dt,
&a<x<s,\\[3mm]
\displaystyle\int_a^s\frac{g(t)}{W(t)}\,dt,
&s\leq x<d.
\end{cases}
\tag{2.38}
\]

Then \(f_g\in\mathcal B_{p,a}\). Moreover,
\[
\begin{aligned}
\|f_gW\|_{L_p(b,d)}
&\geq
\|f_gW\|_{L_p(s,d)}\\
&=
\|W\|_{L_p(s,d)}
\int_a^s\frac{g(t)}{W(t)}\,dt.
\end{aligned}
\]

Taking the supremum over all such \(g\), and using the dual norm formula, yields
\[
M_{p,a}^+(b)
\geq
\|W\|_{L_p(s,d)}
\|W^{-1}\|_{L_q(a,s)}.
\]

This argument remains valid for both endpoint exponents.

Taking the supremum over \(s\in[b,d)\) proves the lower bound in (2.34).

The proof of (2.35) is analogous. \(\square\)

Combining Theorems 2.5 and 2.9, we obtain the following characterization.

{\bf Corollary 2.10.} Suppose that \(1\leq p<\infty\). Then the localized endpoint conditions
\[
\lim_{b\to d^-}\mathcal H_p^+(b)=0,
\qquad
\lim_{b\to c^+}\mathcal H_p^-(b)=0
\tag{2.39}
\]

hold if and only if
\[
\lim_{b\to d^-}
\sup_{f\in\mathcal B_{p,a}}
\|fW\|_{L_p(b,d)}
=0
\tag{2.40}
\]

and
\[
\lim_{b\to c^+}
\sup_{f\in\mathcal B_{p,a}}
\|fW\|_{L_p(c,b)}
=0.
\tag{2.41}
\]

Equivalently, there exists a positive function \(\varepsilon(\delta)\), tending to zero as \(\delta\to0^+\), such that
\[
\boxed{
\|fW\|_{L_p((c,c+\delta)\cup(d-\delta,d))}
\leq
\varepsilon(\delta)\|f'W\|_{L_p(c,d)}
}
\tag{2.42}
\]

for every \(f\in AC_{\mathrm{loc}}(c,d)\) satisfying \(f(a)=0\) and having finite weighted derivative norm.

This is the finite-interval version of the shifting weighted Hardy inequality.
\subsection{Endpoint truncation and constant extension}

For \(p=\infty\), the endpoint smallness property (2.42) is generally too strong. We therefore introduce a truncation procedure that is valid for every \(1\leq p\leq\infty\).

Let
\[
c<u<a<v<d.
\]

For \(f\in AC_{\mathrm{loc}}(c,d)\), define
\[
S_{u,v}f(x)=
\begin{cases}
f(u),&c<x<u,\\
f(x),&u\leq x\leq v,\\
f(v),&v<x<d.
\end{cases}
\tag{2.43}
\]

Thus \(S_{u,v}f\) agrees with \(f\) on \([u,v]\) and is extended constantly toward the endpoints.

{\bf Theorem 2.11}. Let \(1\leq p\leq\infty\). Suppose that the localized Hardy quantities \(\mathcal H_p^-(u)\) and \(\mathcal H_p^+(v)\) are finite. Then
\[
\boxed{
\|(f-S_{u,v}f)W\|_{L_p(c,d)}
\leq
K_p
\max\left\{
\mathcal H_p^-(u),
\mathcal H_p^+(v)
\right\}
\|f'W\|_{L_p(c,d)}.
}
\tag{2.44}
\]

In particular, if the localized endpoint conditions hold, then
\[
\lim_{\substack{u\to c^+\\v\to d^-}}
\sup_{f\in\mathcal B_{p,a}}
\|(f-S_{u,v}f)W\|_{L_p(c,d)}
=0.
\tag{2.45}
\]

{\bf Proof.} Since \(f-S_{u,v}f=0\) on \([u,v]\), Lemma 2.4 gives, for \(1\leq p<\infty\),
\[
\begin{aligned}
&\|(f-S_{u,v}f)W\|_{L_p(c,d)}^p\\
&\quad=
\|(f-f(u))W\|_{L_p(c,u)}^p\\
&\qquad+
\|(f-f(v))W\|_{L_p(v,d)}^p\\
&\quad\leq
K_p^p\mathcal H_p^-(u)^p
\|f'W\|_{L_p(c,u)}^p\\
&\qquad+
K_p^p\mathcal H_p^+(v)^p
\|f'W\|_{L_p(v,d)}^p.
\end{aligned}
\]

Consequently,
\[
\begin{aligned}
&\|(f-S_{u,v}f)W\|_{L_p(c,d)}^p\\
&\quad\leq
K_p^p
\max\left\{
\mathcal H_p^-(u)^p,
\mathcal H_p^+(v)^p
\right\}
\|f'W\|_{L_p(c,d)}^p.
\end{aligned}
\]

Taking \(p\)-th roots establishes (2.44).

For \(p=\infty\), we instead have
\[
\begin{aligned}
&\|(f-S_{u,v}f)W\|_{L_\infty(c,d)}\\
&\quad=
\max\big\{
\|(f-f(u))W\|_{L_\infty(c,u)},\\
&\hspace{34mm}
\|(f-f(v))W\|_{L_\infty(v,d)}
\big\}.
\end{aligned}
\]

Applying Lemma 2.4, with \(K_\infty=1\), yields the same conclusion.

Finally, (2.45) follows immediately from the vanishing of the localized Hardy quantities. \(\square\)
\medskip

{\bf Remark 2.12.} Theorem 2.11 is particularly important because it provides a unified endpoint truncation estimate for all \(p\), including \(p=\infty\).

Unlike the shifting inequality (2.42), it does not require the weighted function itself to become uniformly small near the endpoints. Rather, it requires that its deviation from a suitable constant become small.

This distinction is essential in the uniform norm.

\subsection{Sufficient conditions for the vanishing of localized Hardy quantities}

We conclude this section with two elementary sufficient conditions that will be useful in the applications.

{\bf Proposition 2.13.} Suppose that there exist \(b_0\in(c,d)\) and \(A\geq1\) such that
\[
W(y)\leq A W(t),
\qquad b_0<t\leq y<d.
\tag{2.46}
\]

Then, for every \(1\leq p\leq\infty\) and \(b_0<b<d\),
\[
\boxed{
\mathcal H_p^+(b)\leq A(d-b).
}
\tag{2.47}
\]

Similarly, if there exist \(b_1\in(c,d)\) and \(A\geq1\) such that
\[
W(t)\leq A W(y),
\qquad c<t\leq y<b_1,
\tag{2.48}
\]

then, for \(c<b<b_1\),
\[
\boxed{
\mathcal H_p^-(b)\leq A(b-c).
}
\tag{2.49}
\]

{\bf Proof.} Assume (2.46). Fix \(b<x<d\). For \(b<t<x<y<d\),
\[
W(y)W(t)^{-1}\leq A.
\]

It follows that
\[
\sup_{x<y<d}W(y)
\sup_{b<t<x}W(t)^{-1}
\leq A.
\tag{2.50}
\]

Consequently,
\[
\begin{aligned}
&\|W\|_{L_p(x,d)}
\|W^{-1}\|_{L_q(b,x)}\\
&\quad\leq
A(d-x)^{1/p}(x-b)^{1/q}\\
&\quad\leq A(d-b).
\end{aligned}
\]

The same argument applies when \(p=1\) or \(p=\infty\), with the usual convention for zero exponents.

Taking the supremum over \(x\in(b,d)\) establishes (2.47).

The estimate (2.49) follows by reflection. \(\square\)

{\bf Corollary 2.14}. Suppose that \(W\) is eventually nonincreasing near \(d\) and eventually nondecreasing near \(c\). Then
\[
\lim_{b\to d^-}\mathcal H_p^+(b)=0
\]

and
\[
\lim_{b\to c^+}\mathcal H_p^-(b)=0
\]

simultaneously for every \(1\leq p\leq\infty\).

{\bf Proof.} Apply Proposition 2.13 with \(A=1\). \(\square\)

We also record the stability of the localized conditions under equivalence of weights.
\medskip

{\bf Proposition 2.15.} Let \(W_1,W_2:(c,d)\to(0,\infty)\) be continuous weights satisfying
\[
mW_1(x)\leq W_2(x)\leq MW_1(x),
\qquad x\in(c,d),
\tag{2.51}
\]

for some constants \(0<m\leq M<\infty\).

Then
\[
\boxed{
\frac{m}{M}\mathcal H_p^\pm(b;W_1)
\leq
\mathcal H_p^\pm(b;W_2)
\leq
\frac{M}{m}\mathcal H_p^\pm(b;W_1).
}
\tag{2.52}
\]

In particular, the localized endpoint conditions hold for \(W_1\) if and only if they hold for \(W_2\).
\medskip

{\bf Proof.} From (2.51),
\[
m\|W_1\|_{L_p(J)}
\leq
\|W_2\|_{L_p(J)}
\leq
M\|W_1\|_{L_p(J)}
\]

for every subinterval \(J\subset(c,d)\). Similarly,
\[
\frac1M\|W_1^{-1}\|_{L_q(J)}
\leq
\|W_2^{-1}\|_{L_q(J)}
\leq
\frac1m\|W_1^{-1}\|_{L_q(J)}.
\]

Multiplication and passage to the appropriate suprema give (2.52). \(\square\)
\medskip

{\bf Remark 2.16}. Proposition 2.15 remains valid locally near either endpoint if the comparability assumption (2.51) is imposed only in a neighborhood of that endpoint. Thus the vanishing of the localized Hardy quantities depends only on the corresponding endpoint behavior of the weight.

This observation will be useful when considering Jacobi weights, exponentially vanishing weights and perturbations of admissible weights.

\subsection{Concluding observations}

The principal results of this section may be summarized as follows.

For every \(1\leq p\leq\infty\), the localized Hardy quantities
\[
\mathcal H_p^+(b),\qquad \mathcal H_p^-(b)
\]

control the norms of the corresponding endpoint integration operators.

For finite \(p\), their vanishing is equivalent to the fixed-base Hardy conditions and to uniform smallness of the normalized weighted function class near the endpoints.

For \(p=\infty\), the fixed-base conditions must be replaced by the localized conditions
\[
\lim_{b\to d^-}
\sup_{b<x<d}
W(x)\int_b^x\frac{dt}{W(t)}
=0
\]

and
\[
\lim_{b\to c^+}
\sup_{c<x<b}
W(x)\int_x^b\frac{dt}{W(t)}
=0.
\]

Most importantly, Theorem 2.11 provides the uniform truncation estimate
\[
\begin{aligned}
&\sup_{f\in\mathcal B_{p,a}}
\|(f-S_{u,v}f)W\|_{L_p(c,d)}\\
&\qquad\leq
K_p\max\left\{
\mathcal H_p^-(u),
\mathcal H_p^+(v)
\right\},
\end{aligned}
\tag{2.53}
\]

which is valid throughout the entire range \(1\leq p\leq\infty\).

In the next section, we shall use this estimate to establish the equivalence between the localized endpoint conditions and the compactness of the weighted integration operator
\[
(T_ag)(x)
=
W(x)\int_a^x\frac{g(t)}{W(t)}\,dt.
\]

This compactness characterization will provide the principal operator-theoretic foundation for the proof of Theorem 1.1.

\section{Compactness of weighted integration operators}

\cite{AF,BRE,EE,EE1,EGP,ET,K,M,RU} In this section, we establish the operator-theoretic characterization underlying our principal result. More precisely, we prove that the vanishing of the localized Hardy quantities at both endpoints is necessary and sufficient for the compactness of the weighted integration operator on \(L_p(c,d)\).

Our argument applies uniformly to the entire range \(1\leq p\leq\infty\). The principal ingredients are the weighted Hardy inequalities established in Section 2, local Sobolev compactness and approximation by compact operators.

Throughout this section, we assume that
\[
I=(c,d),\qquad -\infty<c<d<\infty,
\]

that \(1\leq p\leq\infty\), and that \(W:I\to(0,\infty)\) is continuous, with
\[
W\in L_p(I).
\tag{3.1}
\]

As before, \(q\) denotes the conjugate exponent of \(p\).
3.1. Weighted integration operators
Fix \(a\in(c,d)\). For \(g\in L_p(c,d)\), define
\[
(T_ag)(x)
=
W(x)\int_a^x\frac{g(t)}{W(t)}\,dt,
\qquad x\in(c,d).
\tag{3.2}
\]

Since \(W^{-1}\) is bounded on every compact subinterval of \((c,d)\), the integral in (3.2) is well defined for each \(x\in(c,d)\).

The operator \(T_a\) is naturally associated with the normalized weighted Sobolev class
\[
\mathcal B_{p,a}
=
\left\{
f\in AC_{\mathrm{loc}}(c,d):
f(a)=0,\ 
\|f'W\|_{L_p(c,d)}\leq1
\right\}.
\tag{3.3}
\]

Indeed, if \(g=f'W\), then
\[
T_ag=fW.
\tag{3.4}
\]

Conversely, for every \(g\in L_p(c,d)\), the function
\[
f_g(x)=\int_a^x\frac{g(t)}{W(t)}\,dt
\tag{3.5}
\]

belongs to \(AC_{\mathrm{loc}}(c,d)\), satisfies \(f_g(a)=0\), and obeys
\[
f_g'W=g
\quad\text{a.e. on }(c,d).
\tag{3.6}
\]

Consequently,
\[
T_a\bigl(B_{L_p(c,d)}\bigr)
=
\{fW:f\in\mathcal B_{p,a}\},
\tag{3.7}
\]

where \(B_{L_p(c,d)}\) denotes the closed unit ball of \(L_p(c,d)\). The equality is initially understood in the space of measurable functions; when \(T_a\) is bounded, both sides belong to \(L_p(c,d)\).

Thus, compactness of \(T_a\) is equivalent to relative compactness of the normalized weighted Sobolev class in the weighted norm.

We first establish the boundedness criterion.
\medskip

{\bf Proposition 3.1}. The operator \(T_a\) is bounded from \(L_p(c,d)\) into itself if and only if
\[
\mathcal H_p^-(a)<\infty
\quad\text{and}\quad
\mathcal H_p^+(a)<\infty.
\tag{3.8}
\]

Moreover,
\[
\boxed{
\begin{aligned}
\max\{\mathcal H_p^-(a),\mathcal H_p^+(a)\}
&\leq \|T_a\|_{p\to p}\\
&\leq
K_p\max\{\mathcal H_p^-(a),\mathcal H_p^+(a)\},
\end{aligned}
}
\tag{3.9}
\]

where \(K_p\) is defined by (2.6).

{\bf Proof.} For \(x\in(a,d)\),
\[
(T_ag)(x)
=
W(x)\int_a^x\frac{g(t)}{W(t)}\,dt,
\]

while, for \(x\in(c,a)\),
\[
(T_ag)(x)
=
-W(x)\int_x^a\frac{g(t)}{W(t)}\,dt.
\]

By Lemma 2.1 and Corollary 2.2,
\[
\|T_ag\|_{L_p(a,d)}
\leq
K_p\mathcal H_p^+(a)
\|g\|_{L_p(a,d)}
\tag{3.10}
\]

and
\[
\|T_ag\|_{L_p(c,a)}
\leq
K_p\mathcal H_p^-(a)
\|g\|_{L_p(c,a)}.
\tag{3.11}
\]

Combining these inequalities gives the upper bound in (3.9).

For the lower bound, restrict \(g\) first to functions supported in \((a,d)\), and then to functions supported in \((c,a)\). The lower bounds for the optimal Hardy constants in Lemma 2.1 and Corollary 2.2 imply
\[
\|T_a\|_{p\to p}\geq\mathcal H_p^+(a)
\]

and
\[
\|T_a\|_{p\to p}\geq\mathcal H_p^-(a).
\]

This establishes (3.9) and the boundedness criterion. \(\square\)

{\bf Remark 3.2.} For \(p=1\) and \(p=\infty\), we have \(K_p=1\). Hence the operator norm is given exactly by
\[
\|T_a\|_{p\to p}
=
\max\{\mathcal H_p^-(a),\mathcal H_p^+(a)\}.
\tag{3.12}
\]

\subsection{Independence of the normalization point}
Although the definition of \(T_a\) involves an interior point \(a\), neither its boundedness nor its compactness depends on the choice of that point.
\medskip

{\bf Lemma 3.3}. Let \(a,b\in(c,d)\). Then \(T_a-T_b\) is a bounded operator of rank at most one on \(L_p(c,d)\).

Consequently, \(T_a\) is bounded if and only if \(T_b\) is bounded, and \(T_a\) is compact if and only if \(T_b\) is compact.

{\bf Proof.} From (3.2),
\[
\begin{aligned}
(T_ag)(x)-(T_bg)(x)
&=
W(x)\left(
\int_a^x\frac{g(t)}{W(t)}\,dt
-
\int_b^x\frac{g(t)}{W(t)}\,dt
\right)\\
&=
W(x)\int_a^b\frac{g(t)}{W(t)}\,dt.
\end{aligned}
\tag{3.13}
\]

Define the linear functional
\[
\ell_{a,b}(g)
=
\int_a^b\frac{g(t)}{W(t)}\,dt.
\tag{3.14}
\]

By Hölder's inequality,
\[
|\ell_{a,b}(g)|
\leq
\|g\|_{L_p(c,d)}
\|W^{-1}\|_{L_q(J_{a,b})},
\tag{3.15}
\]

where \(J_{a,b}\) is the interval with endpoints \(a\) and \(b\).

Since \(J_{a,b}\) is a compact subinterval of \((c,d)\),
\[
\|W^{-1}\|_{L_q(J_{a,b})}<\infty.
\]

Furthermore, \(W\in L_p(c,d)\). Therefore,
\[
(T_a-T_b)g=\ell_{a,b}(g)W
\tag{3.16}
\]

defines a bounded operator whose range is contained in the one-dimensional space spanned by \(W\).

Every bounded finite-rank operator is compact. The assertions concerning boundedness and compactness follow immediately. \(\square\)
\medskip

\subsection{Truncated weighted integration operators}

Let
\[
c<u<a<v<d.
\]

Define the truncation map
\[
\tau_{u,v}(x)=
\begin{cases}
u,&c<x<u,\\
x,&u\leq x\leq v,\\
v,&v<x<d.
\end{cases}
\tag{3.17}
\]

Correspondingly, define the truncated weighted integration operator
\[
(T_a^{u,v}g)(x)
=
W(x)\int_a^{\tau_{u,v}(x)}
\frac{g(t)}{W(t)}\,dt.
\tag{3.18}
\]

Equivalently,
\[
(T_a^{u,v}g)(x)
=
\begin{cases}
\displaystyle W(x)\int_a^u\frac{g(t)}{W(t)}\,dt,
&c<x<u,\\[3mm]
\displaystyle W(x)\int_a^x\frac{g(t)}{W(t)}\,dt,
&u\leq x\leq v,\\[3mm]
\displaystyle W(x)\int_a^v\frac{g(t)}{W(t)}\,dt,
&v<x<d.
\end{cases}
\tag{3.19}
\]

In terms of the constant-extension operator \(S_{u,v}\) introduced in Section 2, we have
\[
T_a^{u,v}g=W S_{u,v}f_g,
\tag{3.20}
\]

where \(f_g\) is defined by (3.5).

The following lemma is fundamental.
\medskip

{\bf Lemma 3.4.} For every \(1\leq p\leq\infty\) and every fixed pair \(u,v\) satisfying \(c<u<a<v<d\), the operator
\[
T_a^{u,v}:L_p(c,d)\longrightarrow L_p(c,d)
\]

is compact.
\medskip

{\bf Proof.} Let \(\{g_j\}_{j=1}^{\infty}\) be a bounded sequence in \(L_p(c,d)\). Without loss of generality, assume that
\[
\|g_j\|_{L_p(c,d)}\leq1.
\tag{3.21}
\]

Set
\[
h_j(x)=\int_a^x\frac{g_j(t)}{W(t)}\,dt,
\qquad u\leq x\leq v.
\tag{3.22}
\]

Since \(W\) is continuous and positive on \([u,v]\), there exist constants
\[
m_{u,v}:=\min_{x\in[u,v]}W(x)>0
\]

and
\[
M_{u,v}:=\max_{x\in[u,v]}W(x)<\infty.
\tag{3.23}
\]

It follows that
\[
\|h_j'\|_{L_p(u,v)}
\leq m_{u,v}^{-1}.
\tag{3.24}
\]

Furthermore, Hölder's inequality yields
\[
|h_j(x)|
\leq
\|g_j\|_{L_p(u,v)}
\|W^{-1}\|_{L_q(u,v)}
\leq
\|W^{-1}\|_{L_q(u,v)}.
\tag{3.25}
\]

Thus \(\{h_j\}\) is bounded in \(W^{1,p}(u,v)\), and the two sequences of endpoint values
\[
\{h_j(u)\}_{j=1}^{\infty},
\qquad
\{h_j(v)\}_{j=1}^{\infty}
\tag{3.26}
\]

are bounded.

Suppose first that \(1\leq p<\infty\). By the compact Sobolev embedding on a bounded interval,
\[
W^{1,p}(u,v)\hookrightarrow L_p(u,v),
\tag{3.27}
\]

there exists a subsequence, still denoted by \(\{h_j\}\), that converges in \(L_p(u,v)\).

By passing to a further subsequence, we may also assume that both sequences in (3.26) converge.

For this subsequence,
\[
\begin{aligned}
&\|T_a^{u,v}g_j-T_a^{u,v}g_k\|_{L_p(c,d)}^p\\
&\quad=
|h_j(u)-h_k(u)|^p\|W\|_{L_p(c,u)}^p\\
&\qquad+
\|(h_j-h_k)W\|_{L_p(u,v)}^p\\
&\qquad+
|h_j(v)-h_k(v)|^p\|W\|_{L_p(v,d)}^p.
\end{aligned}
\tag{3.28}
\]

Since
\[
\|(h_j-h_k)W\|_{L_p(u,v)}
\leq
M_{u,v}\|h_j-h_k\|_{L_p(u,v)},
\]

and since \(W\in L_p(c,d)\), the right-hand side of (3.28) tends to zero as \(j,k\to\infty\).

Hence \(\{T_a^{u,v}g_j\}\) has a convergent subsequence in \(L_p(c,d)\).

Suppose next that \(p=\infty\). By (3.24) and (3.25), the functions \(h_j\) are uniformly bounded and uniformly Lipschitz on \([u,v]\). The Arzelà–Ascoli theorem therefore provides a uniformly convergent subsequence.

Constant extension preserves uniform convergence. Since \(W\in L_\infty(c,d)\),
\[
\begin{aligned}
&\|T_a^{u,v}g_j-T_a^{u,v}g_k\|_{L_\infty(c,d)}\\
&\qquad\leq
\|W\|_{L_\infty(c,d)}
\|h_j-h_k\|_{L_\infty(u,v)}
\longrightarrow0.
\end{aligned}
\tag{3.29}
\]

Thus \(T_a^{u,v}\) is compact also for \(p=\infty\).

This completes the proof. \(\square\)

{\bf Remark 3.5.} The case \(p=1\) deserves particular attention. A bounded subset of \(W^{1,1}(u,v)\) need not be equicontinuous. Accordingly, the proof uses compactness in \(L_1(u,v)\), together with separate subsequence extraction for the two endpoint values, rather than the Arzelà–Ascoli theorem.

\subsection{Approximation in operator norm}

We next estimate the difference between \(T_a\) and its truncated counterpart.
\medskip

{\bf Lemma 3.6.} Let \(c<u<a<v<d\). If
\[
\mathcal H_p^-(u)<\infty,
\qquad
\mathcal H_p^+(v)<\infty,
\]

then \(T_a\) is bounded and
\[
\boxed{
\|T_a-T_a^{u,v}\|_{p\to p}
\leq
K_p\max\{
\mathcal H_p^-(u),
\mathcal H_p^+(v)
\}.
}
\tag{3.30}
\]

Furthermore,
\[
\boxed{
\|T_a-T_a^{u,v}\|_{p\to p}
\geq
\max\{
\mathcal H_p^-(u),
\mathcal H_p^+(v)
\}.
}
\tag{3.31}
\]

{\bf Proof.} By (3.2) and (3.19),
\[
((T_a-T_a^{u,v})g)(x)
=
\begin{cases}
\displaystyle-W(x)\int_x^u\frac{g(t)}{W(t)}\,dt,
&c<x<u,\\[3mm]
0,&u\leq x\leq v,\\[2mm]
\displaystyle W(x)\int_v^x\frac{g(t)}{W(t)}\,dt,
&v<x<d.
\end{cases}
\tag{3.32}
\]

Applying Lemma 2.1 on \((v,d)\) and Corollary 2.2 on \((c,u)\), we obtain
\[
\begin{aligned}
&\|(T_a-T_a^{u,v})g\|_{L_p(c,d)}\\
&\qquad\leq
K_p\max\{
\mathcal H_p^-(u),
\mathcal H_p^+(v)
\}
\|g\|_{L_p(c,d)}.
\end{aligned}
\tag{3.33}
\]

This proves (3.30). Since \(T_a^{u,v}\) is bounded by Lemma 3.4, the identity
\[
T_a=T_a^{u,v}+(T_a-T_a^{u,v})
\]

also establishes boundedness of \(T_a\).

For the reverse inequality, restrict \(g\) to functions supported in \((v,d)\). The lower bound for the optimal Hardy constant gives
\[
\|T_a-T_a^{u,v}\|_{p\to p}
\geq\mathcal H_p^+(v).
\]

Similarly, by restricting \(g\) to functions supported in \((c,u)\),
\[
\|T_a-T_a^{u,v}\|_{p\to p}
\geq\mathcal H_p^-(u).
\]

Combining these inequalities proves (3.31). \(\square\)

In particular, Lemma 3.6 shows that
\[
\lim_{\substack{u\to c^+\\v\to d^-}}
\|T_a-T_a^{u,v}\|_{p\to p}=0
\tag{3.34}
\]

if and only if
\[
\lim_{u\to c^+}\mathcal H_p^-(u)=0
\tag{3.35}
\]

and
\[
\lim_{v\to d^-}\mathcal H_p^+(v)=0.
\tag{3.36}
\]

\subsection{Characterization of compactness}

We are now in a position to prove the principal result of this section.
\medskip

{\bf Theorem 3.7.}  Let \(1\leq p\leq\infty\), and suppose that \(W:(c,d)\to(0,\infty)\) is continuous, with \(W\in L_p(c,d)\). Then the following statements are equivalent:

(a) For some \(a\in(c,d)\), the operator
\[
(T_ag)(x)
=
W(x)\int_a^x\frac{g(t)}{W(t)}\,dt
\]

is compact from \(L_p(c,d)\) into itself.

(b) For every \(a\in(c,d)\), the operator \(T_a\) is compact from \(L_p(c,d)\) into itself.

(c) The localized Hardy quantities satisfy
\[
\boxed{
\lim_{b\to d^-}\mathcal H_p^+(b)=0
}
\tag{3.37}
\]

and
\[
\boxed{
\lim_{b\to c^+}\mathcal H_p^-(b)=0.
}
\tag{3.38}
\]

(d) The normalized weighted Sobolev class
\[
\mathcal K_{p,a}
=
\left\{
fW:
f\in AC_{\mathrm{loc}}(c,d),\
f(a)=0,\
\|f'W\|_{L_p(c,d)}\leq1
\right\}
\tag{3.39}
\]

is relatively compact in \(L_p(c,d)\).
\medskip

{\bf Proof.} The equivalence between (a) and (b) follows from Lemma 3.3, while the equivalence between (a) and (d) follows from (3.7).

It remains to prove the equivalence between (a) and (c). 
\medskip

{\bf  Sufficiency}. 
Suppose that (3.37) and (3.38) hold.

Choose sequences \(\{u_j\}\) and \(\{v_j\}\) satisfying
\[
c<u_j<a<v_j<d,
\]

with
\[
u_j\longrightarrow c^+,
\qquad
v_j\longrightarrow d^-.
\]

By Lemma 3.4, each operator \(T_a^{u_j,v_j}\) is compact.

Furthermore, Lemma 3.6 gives
\[
\begin{aligned}
\|T_a-T_a^{u_j,v_j}\|_{p\to p}
&\leq
K_p\max\{
\mathcal H_p^-(u_j),
\mathcal H_p^+(v_j)
\}\\
&\longrightarrow0.
\end{aligned}
\tag{3.40}
\]

The space of compact operators between Banach spaces is closed in the operator norm. Hence \(T_a\) is compact.

Thus
\[
(c)\Longrightarrow(a).
\]

{\bf Necessity}. 
\medskip

Suppose that \(T_a\) is compact.

We first establish the right-endpoint condition.

Assume, to the contrary, that
\[
\lim_{b\to d^-}\mathcal H_p^+(b)\neq0.
\tag{3.41}
\]

By the monotonicity established in Lemma 2.3, there exist \(\varepsilon>0\) and a sequence \(b_j\to d^-\), with \(b_j>a\), such that
\[
\mathcal H_p^+(b_j)\geq2\varepsilon.
\tag{3.42}
\]

Define the right-endpoint integration operator
\[
(R_{b_j}g)(x)
=
W(x)\int_{b_j}^x\frac{g(t)}{W(t)}\,dt,
\qquad b_j<x<d.
\tag{3.43}
\]

By Lemma 2.1,
\[
\|R_{b_j}\|_{p\to p}
\geq
\mathcal H_p^+(b_j)
\geq2\varepsilon.
\tag{3.44}
\]

These operators are bounded because they are restrictions of the bounded operator \(T_a\) acting on functions supported in \((b_j,d)\).

Consequently, for each \(j\), we may choose \(g_j\in L_p(c,d)\) such that
\[
\|g_j\|_{L_p(c,d)}\leq1,
\tag{3.45}
\]

\[
\operatorname{supp}g_j\subset(b_j,d)
\quad\text{up to null sets},
\tag{3.46}
\]

and
\[
\|R_{b_j}g_j\|_{L_p(b_j,d)}
\geq\varepsilon.
\tag{3.47}
\]

Since \(g_j\) vanishes almost everywhere on \((c,b_j)\),
\[
(T_ag_j)(x)=
\begin{cases}
0,&c<x\leq b_j,\\[2mm]
\displaystyle W(x)\int_{b_j}^x
\frac{g_j(t)}{W(t)}\,dt,
&b_j<x<d.
\end{cases}
\tag{3.48}
\]

It follows that
\[
\|T_ag_j\|_{L_p(c,d)}
\geq\varepsilon.
\tag{3.49}
\]

On the other hand, for every fixed \(x\in(c,d)\), we have \(x<b_j\) for all sufficiently large \(j\). Hence
\[
(T_ag_j)(x)\longrightarrow0.
\tag{3.50}
\]

By compactness of \(T_a\), there exists a subsequence \(\{T_ag_{j_k}\}\) converging in \(L_p(c,d)\) to some \(h\in L_p(c,d)\).

If \(p<\infty\), norm convergence implies convergence almost everywhere along a further subsequence. By (3.50), the limit must be zero almost everywhere.

If \(p=\infty\), norm convergence implies convergence almost everywhere after removing a common null set, and (3.50) again gives \(h=0\) almost everywhere.

Consequently,
\[
\|T_ag_{j_k}\|_{L_p(c,d)}
\longrightarrow0,
\]

contradicting (3.49).

Therefore,
\[
\lim_{b\to d^-}\mathcal H_p^+(b)=0.
\]

The same argument, using functions supported in intervals \((c,b_j)\) with \(b_j\to c^+\), establishes
\[
\lim_{b\to c^+}\mathcal H_p^-(b)=0.
\]

Thus
\[
(a)\Longrightarrow(c),
\]

and the proof is complete. \(\square\)

{\bf Remark 3.8.} The necessity argument in Theorem 3.7 does not require reflexivity of \(L_p(c,d)\). In particular, it avoids weak compactness arguments that would require separate treatment of \(p=1\) and \(p=\infty\).

The essential observation is that functions supported in shrinking endpoint neighborhoods have images under \(T_a\) that vanish pointwise in the interior. Compactness forces their weighted norms to tend to zero uniformly over the corresponding unit balls.
\subsection{ Compactness and fixed-base Hardy conditions}

For finite \(p\), Theorem 3.7 can be reformulated using the fixed-base Hardy quantities of Section 2.
\medskip

{\bf Corollary 3.9.} Let \(1\leq p<\infty\), and suppose that \(W\in L_p(c,d)\). Then \(T_a\) is compact on \(L_p(c,d)\) if and only if
\[
\boxed{
\lim_{x\to d^-}
\|W\|_{L_p(x,d)}
\|W^{-1}\|_{L_q(a,x)}
=0
}
\tag{3.51}
\]

and
\[
\boxed{
\lim_{x\to c^+}
\|W\|_{L_p(c,x)}
\|W^{-1}\|_{L_q(x,a)}
=0.
}
\tag{3.52}
\]

{\bf Proof.} This follows immediately from Theorem 3.7 and Theorem 2.5. \(\square\)
\medskip

For the uniform norm, the corresponding result takes a different form.

{\bf Corollary 3.10.} Suppose that \(W\in L_\infty(c,d)\). Then \(T_a\) is compact on \(L_\infty(c,d)\) if and only if
\[
\boxed{
\lim_{b\to d^-}
\sup_{b<x<d}
W(x)\int_b^x\frac{dt}{W(t)}
=0
}
\tag{3.53}
\]

and
\[
\boxed{
\lim_{b\to c^+}
\sup_{c<x<b}
W(x)\int_x^b\frac{dt}{W(t)}
=0.
}
\tag{3.54}
\]

{\bf Proof.} Combine Theorem 3.7 with Proposition 2.7. \(\square\)

\subsection{Estimates for the essential norm}

The preceding arguments also yield quantitative information concerning the failure of compactness.

For a bounded linear operator
\[
T:L_p(c,d)\longrightarrow L_p(c,d),
\]

its essential norm is defined by
\[
\|T\|_{\mathrm{ess}}
=
\inf\left\{
\|T-K\|_{p\to p}:
K\text{ is compact}
\right\}.
\tag{3.55}
\]

Define the endpoint defects
\[
\Lambda_p^+
=
\lim_{b\to d^-}\mathcal H_p^+(b)
\tag{3.56}
\]

and
\[
\Lambda_p^-
=
\lim_{b\to c^+}\mathcal H_p^-(b).
\tag{3.57}
\]

These limits exist by Lemma 2.3. If \(T_a\) is bounded, they are finite by Proposition 3.1 and monotonicity.

Set
\[
\Lambda_p=\max\{\Lambda_p^-,\Lambda_p^+\}.
\tag{3.58}
\]

{\bf Theorem 3.11.} Suppose that \(T_a\) is bounded on \(L_p(c,d)\). Then
\[
\boxed{
\frac12\Lambda_p
\leq
\|T_a\|_{\mathrm{ess}}
\leq
K_p\Lambda_p.
}
\tag{3.59}
\]

Moreover, if \(1<p<\infty\), the lower bound can be improved to
\[
\boxed{
\Lambda_p
\leq
\|T_a\|_{\mathrm{ess}}
\leq
K_p\Lambda_p.
}
\tag{3.60}
\]

{\bf Proof.} We first establish the upper bound.

Since \(T_a^{u,v}\) is compact, Lemma 3.6 yields
\[
\begin{aligned}
\|T_a\|_{\mathrm{ess}}
&\leq
\|T_a-T_a^{u,v}\|_{p\to p}\\
&\leq
K_p\max\{
\mathcal H_p^-(u),
\mathcal H_p^+(v)
\}.
\end{aligned}
\]

Letting \(u\to c^+\) and \(v\to d^-\), we obtain
\[
\|T_a\|_{\mathrm{ess}}
\leq K_p\Lambda_p.
\tag{3.61}
\]

For the lower bound, suppose first that \(\Lambda_p^+>0\), and fix
\[
0<\varepsilon<\Lambda_p^+.
\]

As in the proof of Theorem 3.7, we may choose a sequence \(\{g_j\}\) with
\[
\|g_j\|_{L_p(c,d)}\leq1,
\]

supported in \((b_j,d)\), where \(b_j\to d^-\), such that
\[
\|T_ag_j\|_{L_p(c,d)}
\geq\Lambda_p^+-\varepsilon.
\tag{3.62}
\]

Write
\[
h_j=T_ag_j.
\]

Each \(h_j\) vanishes on \((c,b_j)\).

Let \(K\) be an arbitrary compact operator on \(L_p(c,d)\). By passing to a subsequence, we may assume that \(\{Kg_j\}\) converges in \(L_p(c,d)\).

Fix an index \(j\) in this subsequence. For all sufficiently large \(k\), \(h_k\) vanishes on \((c,b_k)\). Hence
\[
\|h_j-h_k\|_{L_p(c,d)}
\geq
\|h_j\|_{L_p(c,b_k)}.
\tag{3.63}
\]

As \(k\to\infty\),
\[
\|h_j\|_{L_p(c,b_k)}
\longrightarrow
\|h_j\|_{L_p(c,d)}.
\tag{3.64}
\]

This remains valid for \(p=\infty\), since the essential suprema over increasing intervals converge to the essential supremum over their union.

It follows that
\[
\liminf_{k\to\infty}
\|h_j-h_k\|_{L_p(c,d)}
\geq\Lambda_p^+-\varepsilon.
\tag{3.65}
\]

On the other hand,
\[
\begin{aligned}
\|h_j-h_k\|_{L_p(c,d)}
&\leq
\|(T_a-K)(g_j-g_k)\|_{L_p(c,d)}\\
&\quad+
\|Kg_j-Kg_k\|_{L_p(c,d)}\\
&\leq
2\|T_a-K\|_{p\to p}
+
\|Kg_j-Kg_k\|_{L_p(c,d)}.
\end{aligned}
\tag{3.66}
\]

Since \(\{Kg_j\}\) converges, letting \(k\to\infty\) and subsequently \(j\to\infty\) gives
\[
\Lambda_p^+-\varepsilon
\leq
2\|T_a-K\|_{p\to p}.
\]

Letting \(\varepsilon\to0^+\) and taking the infimum over compact operators \(K\), we obtain
\[
\|T_a\|_{\mathrm{ess}}
\geq\frac12\Lambda_p^+.
\tag{3.67}
\]

Reflection gives
\[
\|T_a\|_{\mathrm{ess}}
\geq\frac12\Lambda_p^-.
\tag{3.68}
\]

Together with (3.61), these inequalities establish (3.59).

Suppose now that \(1<p<\infty\). For every \(\varphi\in L_q(c,d)\),
\[
\begin{aligned}
\left|
\int_c^d g_j(t)\varphi(t)\,dt
\right|
&\leq
\|g_j\|_{L_p(c,d)}
\|\varphi\|_{L_q(b_j,d)}\\
&\leq
\|\varphi\|_{L_q(b_j,d)}
\longrightarrow0.
\end{aligned}
\tag{3.69}
\]

Here we have used \(q<\infty\).

Thus
\[
g_j\rightharpoonup0
\quad\text{in }L_p(c,d).
\]

Every compact operator maps weakly convergent sequences to norm-convergent sequences. Consequently,
\[
\|Kg_j\|_{L_p(c,d)}\longrightarrow0.
\tag{3.70}
\]

It follows from (3.62) that
\[
\begin{aligned}
\|T_a-K\|_{p\to p}
&\geq
\limsup_{j\to\infty}
\|(T_a-K)g_j\|_{L_p(c,d)}\\
&\geq
\Lambda_p^+-\varepsilon.
\end{aligned}
\]

Letting \(\varepsilon\to0^+\) gives
\[
\|T_a\|_{\mathrm{ess}}\geq\Lambda_p^+.
\]

The analogous left-endpoint argument yields
\[
\|T_a\|_{\mathrm{ess}}\geq\Lambda_p^-.
\]

This establishes (3.60). \(\square\)
\medskip

{\bf Remark 3.12.} Theorem 3.11 provides a quantitative refinement of Theorem 3.7. The quantity \(\Lambda_p\) measures the obstruction to compactness arising from the behavior of the weight near the endpoints.

In particular,
\[
\|T_a\|_{\mathrm{ess}}=0
\quad\Longleftrightarrow\quad
\Lambda_p=0.
\tag{3.71}
\]

Furthermore, by Lemma 3.3, changing the normalization point changes \(T_a\) only by a finite-rank operator. Hence its essential norm is independent of \(a\).

We do not claim that the constants in (3.59) and (3.60) are optimal.

\subsection{A weighted Sobolev compact embedding}

The compactness characterization may also be expressed in the language of weighted Sobolev spaces.

Define
\[
 W_{p,a}^{1}(W)
=
\left\{
f\in AC_{\mathrm{loc}}(c,d):
f(a)=0,\
f'W\in L_p(c,d)
\right\},
\tag{3.72}
\]

equipped with the norm
\[
\|f\|_{W_{p,a}^{1}(W)}
=
\|f'W\|_{L_p(c,d)}.
\tag{3.73}
\]

The normalization \(f(a)=0\) ensures that (3.73) is a norm rather than merely a seminorm.

The mapping
\[
D_W:W_{p,a}^{1}(W)\longrightarrow L_p(c,d),
\qquad
D_Wf=f'W,
\tag{3.74}
\]

is an isometric isomorphism. Its inverse is given by
\[
(D_W^{-1}g)(x)
=
\int_a^x\frac{g(t)}{W(t)}\,dt.
\tag{3.75}
\]

In particular, \(W_{p,a}^{1}(W)\) is a Banach space.

Define the weighted Lebesgue space
\[
L_p(W;I)
=
\{f:fW\in L_p(I)\},
\tag{3.76}
\]

with norm
\[
\|f\|_{L_p(W;I)}
=
\|fW\|_{L_p(I)}.
\tag{3.77}
\]

We obtain the following consequence.

{\bf Corollary 3.13.} The inclusion
\[
W_{p,a}^{1}(W)
\hookrightarrow L_p(W;I)
\tag{3.78}
\]

is continuous if and only if
\[
\mathcal H_p^-(a)<\infty,
\qquad
\mathcal H_p^+(a)<\infty.
\tag{3.79}
\]

Moreover, the inclusion is compact if and only if
\[
\lim_{b\to c^+}\mathcal H_p^-(b)=0,
\qquad
\lim_{b\to d^-}\mathcal H_p^+(b)=0.
\tag{3.80}
\]

{\bf Proof.} Multiplication by \(W\) defines an isometric isomorphism
\[
M_W:L_p(W;I)\longrightarrow L_p(I),
\qquad M_Wf=fW.
\]

Under the isometric identifications \(D_W\) and \(M_W\), the inclusion in (3.78) corresponds precisely to \(T_a\).

The continuity assertion therefore follows from Proposition 3.1, while the compactness assertion follows from Theorem 3.7. \(\square\)

This result identifies the localized Hardy conditions as the exact conditions for compactness of the corresponding normalized weighted Sobolev embedding.

\subsection{Uniform approximation of compact subsets}

We conclude this section with a general approximation lemma that will be used in the proof of the Jackson characterization.

{\bf Lemma 3.14.} Let \(X\) be a Banach space, and let
\[
V_1\subset V_2\subset\cdots
\]

be a sequence of finite-dimensional subspaces of \(X\). Suppose that \(\mathcal K\subset X\) is relatively compact and that
\[
\mathcal K\subset
\overline{\bigcup_{n=1}^{\infty}V_n}^{\,X}.
\tag{3.81}
\]

Then
\[
\boxed{
\lim_{n\to\infty}
\sup_{h\in\mathcal K}
\inf_{v\in V_n}\|h-v\|_X
=0.
}
\tag{3.82}
\]

{\bf Proof.} Fix \(\varepsilon>0\). Since \(\mathcal K\) is relatively compact, there exist finitely many elements
\[
h_1,\ldots,h_m\in\mathcal K
\]

such that
\[
\mathcal K\subset
\bigcup_{j=1}^m B_X(h_j,\varepsilon).
\tag{3.83}
\]

By (3.81), for each \(j\), there exist an integer \(n_j\) and an element \(v_j\in V_{n_j}\) satisfying
\[
\|h_j-v_j\|_X<\varepsilon.
\tag{3.84}
\]

Set
\[
N=\max_{1\leq j\leq m}n_j.
\]

Since the spaces \(V_n\) are nested, \(v_j\in V_N\) for every \(j\).

For an arbitrary \(h\in\mathcal K\), choose \(j\) such that
\[
\|h-h_j\|_X<\varepsilon.
\]

Then, for every \(n\geq N\),
\[
\begin{aligned}
\inf_{v\in V_n}\|h-v\|_X
&\leq
\|h-v_j\|_X\\
&\leq
\|h-h_j\|_X+\|h_j-v_j\|_X\\
&<2\varepsilon.
\end{aligned}
\]

Taking the supremum over \(h\in\mathcal K\) and subsequently letting \(\varepsilon\to0^+\) proves (3.82). \(\square\)
\medskip

We also require a converse under an appropriate boundedness hypothesis.
\medskip

{\bf Lemma 3.15.} Let \(X\) be a Banach space, let \(\mathcal K\subset X\) be bounded, and let \(\{V_n\}\) be a sequence of finite-dimensional subspaces of \(X\). Suppose that
\[
\lim_{n\to\infty}
\sup_{h\in\mathcal K}
\inf_{v\in V_n}\|h-v\|_X
=0.
\tag{3.85}
\]

Then \(\mathcal K\) is relatively compact in \(X\).

{\bf Proof.} Fix \(\varepsilon>0\). Choose \(n\) sufficiently large that
\[
\sup_{h\in\mathcal K}
\inf_{v\in V_n}\|h-v\|_X
<\varepsilon.
\tag{3.86}
\]

For every \(h\in\mathcal K\), choose \(v_h\in V_n\) satisfying
\[
\|h-v_h\|_X<\varepsilon.
\tag{3.87}
\]

Since \(\mathcal K\) is bounded,
\[
\|v_h\|_X
\leq
\sup_{h\in\mathcal K}\|h\|_X+\varepsilon.
\tag{3.88}
\]

Thus \(\{v_h:h\in\mathcal K\}\) is a bounded subset of the finite-dimensional space \(V_n\), and is therefore totally bounded.

Consequently, there exist finitely many elements \(v_1,\ldots,v_m\in V_n\) such that, for every \(h\in\mathcal K\),
\[
\min_{1\leq j\leq m}\|v_h-v_j\|_X<\varepsilon.
\]

Combining this with (3.87), we obtain
\[
\min_{1\leq j\leq m}\|h-v_j\|_X<2\varepsilon.
\]

Hence \(\mathcal K\) is totally bounded. Since \(X\) is complete, \(\mathcal K\) is relatively compact. \(\square\)
\medskip

{\bf Remark 3.16.} The boundedness assumption in Lemma 3.15 cannot be omitted. For example, an entire nonzero finite-dimensional subspace has zero approximation error with respect to itself but is not relatively compact.

In applying this lemma to the normalized weighted Sobolev class, we shall therefore establish boundedness independently, using local estimates and the finite-dimensionality of polynomial spaces.

\subsection{Concluding observations}

The principal result of this section is the equivalence
\[
\boxed{
\begin{gathered}
T_a:L_p(c,d)\longrightarrow L_p(c,d)
\text{ is compact}\\[2mm]
\Updownarrow\\[2mm]
\displaystyle
\lim_{b\to c^+}\mathcal H_p^-(b)=0,
\qquad
\displaystyle
\lim_{b\to d^-}\mathcal H_p^+(b)=0\\[2mm]
\Updownarrow\\[2mm]
\mathcal K_{p,a}
\text{ is relatively compact in }L_p(c,d).
\end{gathered}
}
\tag{3.89}
\]

This equivalence is valid for every \(1\leq p\leq\infty\).

Furthermore, the compactness of \(T_a\) is independent of the normalization point, and its essential norm is controlled by the limiting localized Hardy quantities.

These results reduce the weighted Jackson problem to the approximation of a relatively compact subset of \(L_p(c,d)\) by the nested finite-dimensional spaces
\[
V_n
=
\{WP:P\in\mathcal P_n\}.
\tag{3.90}
\]

For \(1\leq p<\infty\), polynomial density in the weighted space will provide the remaining ingredient. For \(p=\infty\), an additional approximation argument is required, since weighted polynomials need not be dense in the entire weighted uniform space.

In the next section, we shall combine the compactness characterization with classical polynomial approximation to establish the necessary and sufficient conditions for the existence of \(L_p\) Jackson inequalities when \(1\leq p<\infty\).

\section{Characterization of weights admitting \(L_p\) Jackson theorems for \(1\leq p<\infty\)}

\cite{DevLor,DT,Lub1,Lub3,Lub4,MU,OK}. In this section, we establish necessary and sufficient conditions for a continuous positive weight on a finite interval to admit an \(L_p\) Jackson theorem when \(1\leq p<\infty\). The proof combines the weighted Hardy inequalities of Section 2, the compactness characterization of Section 3 and the density of algebraic polynomials in weighted Lebesgue spaces.

Throughout this section, let
\[
I=(c,d),\qquad -\infty<c<d<\infty,
\]

and suppose that \(1\leq p<\infty\), with conjugate exponent \(q\). We assume that \(W:I\to(0,\infty)\) is continuous and satisfies
\[
W\in L_p(I).
\tag{4.1}
\]

For \(n\geq1\), let \(\mathcal P_n\) denote the space of algebraic polynomials of degree at most \(n\), and recall that
\[
E_n(f)_{W,p}
=
\inf_{P\in\mathcal P_n}
\|(f-P)W\|_{L_p(I)}.
\tag{4.2}
\]

Our principal objective is to characterize the weights for which there exists a sequence of positive numbers \(\{\eta_n\}_{n=1}^{\infty}\), tending to zero, such that
\[
E_n(f)_{W,p}
\leq
\eta_n\|f'W\|_{L_p(I)}
\tag{4.3}
\]

for every \(f\in AC_{\mathrm{loc}}(I)\) satisfying \(\|f'W\|_{L_p(I)}<\infty\).

\subsection{Density of algebraic polynomials}

We begin with a density result that explains the importance of the integrability assumption (4.1).

{\bf Lemma 4.1.}  Suppose that \(1\leq p<\infty\) and that \(W\in L_p(c,d)\). Then algebraic polynomials are dense in the weighted Lebesgue space
\[
L_p(W;I)
=
\{f:fW\in L_p(I)\},
\tag{4.4}
\]

equipped with the norm
\[
\|f\|_{L_p(W;I)}
=
\|fW\|_{L_p(I)}.
\tag{4.5}
\]

Equivalently,
\[
\boxed{
\overline{\bigcup_{n=1}^{\infty}
\{WP:P\in\mathcal P_n\}}^{\,L_p(I)}
=
L_p(I).
}
\tag{4.6}
\]

{\bf Proof.} Define the finite Borel measure \(\mu\) on \([c,d]\) by
\[
d\mu(x)=W(x)^p\,dx,
\]

assigning zero mass to the endpoints. By (4.1),
\[
\mu([c,d])
=
\int_c^dW(x)^p\,dx
<\infty.
\tag{4.7}
\]

Moreover,
\[
\|f\|_{L_p(\mu)}
=
\|fW\|_{L_p(I)}.
\tag{4.8}
\]

Since \(\mu\) is a finite regular Borel measure on a compact interval, continuous functions on \([c,d]\) are dense in \(L_p(\mu)\).

Let \(f\in L_p(W;I)\), and fix \(\varepsilon>0\). Choose \(h\in C[c,d]\) such that
\[
\|(f-h)W\|_{L_p(I)}
<
\frac{\varepsilon}{2}.
\tag{4.9}
\]

By the Weierstrass approximation theorem, there exists an algebraic polynomial \(P\) satisfying
\[
\|h-P\|_{L_\infty[c,d]}
<
\frac{\varepsilon}{2\|W\|_{L_p(I)}}.
\tag{4.10}
\]

Consequently,
\[
\begin{aligned}
\|(f-P)W\|_{L_p(I)}
&\leq
\|(f-h)W\|_{L_p(I)}
+
\|(h-P)W\|_{L_p(I)}\\
&\leq
\|(f-h)W\|_{L_p(I)}
+
\|h-P\|_{L_\infty[c,d]}
\|W\|_{L_p(I)}\\
&<\varepsilon.
\end{aligned}
\]

This establishes density in \(L_p(W;I)\).

Finally, multiplication by \(W\) is an isometric isomorphism from \(L_p(W;I)\) onto \(L_p(I)\). Hence (4.6) follows. \(\square\)
\medskip

{\bf Remark 4.2.} The conclusion of Lemma 4.1 does not require \(W\) to be bounded or bounded away from zero on the entire interval. In particular, the lemma accommodates integrable endpoint singularities and arbitrarily rapid vanishing of the weight.

The corresponding density statement is generally false when \(p=\infty\). This is one reason for treating the uniform norm separately in Section 5.
\subsection{The principal characterization}

We now state the finite-\(p\) version of our main theorem.
\medskip

{\bf Theorem 4.3.} Let \(1\leq p<\infty\), and let \(q\) denote its conjugate exponent. Suppose that \(W:(c,d)\to(0,\infty)\) is continuous and that \(W\in L_p(c,d)\).

Then the following statements are equivalent:

(a) There exists a sequence of positive numbers \(\{\eta_n\}_{n=1}^{\infty}\), with
\[
\lim_{n\to\infty}\eta_n=0,
\tag{4.11}
\]

such that
\[
E_n(f)_{W,p}
\leq
\eta_n\|f'W\|_{L_p(c,d)}
\tag{4.12}
\]

for every \(f\in AC_{\mathrm{loc}}(c,d)\) with finite weighted derivative norm.

(b) For some, and hence every, \(a\in(c,d)\),
\[
\boxed{
\lim_{x\to d^-}
\|W\|_{L_p(x,d)}
\|W^{-1}\|_{L_q(a,x)}
=0
}
\tag{4.13}
\]

and
\[
\boxed{
\lim_{x\to c^+}
\|W\|_{L_p(c,x)}
\|W^{-1}\|_{L_q(x,a)}
=0.
}
\tag{4.14}
\]

(c) The localized Hardy quantities satisfy
\[
\boxed{
\lim_{b\to d^-}\mathcal H_p^+(b)=0,
\qquad
\lim_{b\to c^+}\mathcal H_p^-(b)=0.
}
\tag{4.15}
\]

(d) For some, and hence every, \(a\in(c,d)\), the operator
\[
(T_ag)(x)
=
W(x)\int_a^x\frac{g(t)}{W(t)}\,dt
\tag{4.16}
\]

is compact from \(L_p(c,d)\) into itself.

(e) The normalized weighted Sobolev class
\[
\mathcal K_{p,a}
=
\left\{
fW:
f\in AC_{\mathrm{loc}}(c,d),\
f(a)=0,\
\|f'W\|_{L_p(c,d)}\leq1
\right\}
\tag{4.17}
\]

is relatively compact in \(L_p(c,d)\).

(f) For every \(\varepsilon>0\), there exists \(\delta>0\) such that
\[
\begin{aligned}
&\|(f-f(a))W\|_{L_p((c,c+\delta)\cup(d-\delta,d))}\\
&\qquad\leq
\varepsilon\|f'W\|_{L_p(c,d)}
\end{aligned}
\tag{4.18}
\]

for every \(f\in AC_{\mathrm{loc}}(c,d)\) with finite weighted derivative norm.

Theorem 4.3 provides a direct finite-interval analogue of Lubinsky's characterization on the real line for the range \(1\leq p<\infty\).

\subsection{Proof of sufficiency}

We first prove that the localized Hardy conditions imply the Jackson inequality.

Suppose that
\[
\lim_{b\to d^-}\mathcal H_p^+(b)=0
\]

and
\[
\lim_{b\to c^+}\mathcal H_p^-(b)=0.
\]

By Theorem 3.7, the operator \(T_a\) is compact on \(L_p(c,d)\). Consequently, the set \(\mathcal K_{p,a}\) defined in (4.17) is relatively compact in \(L_p(c,d)\).

For \(n\geq1\), define
\[
V_n
=
\{WP:P\in\mathcal P_n\}.
\tag{4.19}
\]

Since \(W\in L_p(c,d)\) and every polynomial is bounded on \([c,d]\), each \(V_n\) is a finite-dimensional subspace of \(L_p(c,d)\). Furthermore,
\[
V_1\subset V_2\subset\cdots.
\tag{4.20}
\]

By Lemma 4.1,
\[
\overline{\bigcup_{n=1}^{\infty}V_n}^{\,L_p(c,d)}
=
L_p(c,d).
\tag{4.21}
\]

It therefore follows from Lemma 3.14 that
\[
\lim_{n\to\infty}
\sup_{h\in\mathcal K_{p,a}}
\inf_{v\in V_n}
\|h-v\|_{L_p(c,d)}
=0.
\tag{4.22}
\]

Define
\[
\gamma_n
=
\sup_{\substack{
f\in AC_{\mathrm{loc}}(c,d)\\
f(a)=0,\ \|f'W\|_{L_p(c,d)}\leq1
}}
E_n(f)_{W,p}.
\tag{4.23}
\]

By (4.22),
\[
\gamma_n\longrightarrow0.
\tag{4.24}
\]

Now let \(f\in AC_{\mathrm{loc}}(c,d)\) satisfy
\[
D:=\|f'W\|_{L_p(c,d)}<\infty.
\]

If \(D=0\), then \(f\) is constant, and therefore
\[
E_n(f)_{W,p}=0.
\]

Suppose that \(D>0\), and define
\[
F(x)=\frac{f(x)-f(a)}{D}.
\tag{4.25}
\]

Then
\[
F(a)=0,
\qquad
\|F'W\|_{L_p(c,d)}=1.
\]

By the definition of \(\gamma_n\),
\[
E_n(F)_{W,p}\leq\gamma_n.
\tag{4.26}
\]

Since constants belong to \(\mathcal P_n\), the error of best approximation is invariant under addition of constants. It is also homogeneous. Hence
\[
\begin{aligned}
E_n(f)_{W,p}
&=
E_n(f-f(a))_{W,p}\\
&=
D E_n(F)_{W,p}\\
&\leq
\gamma_n\|f'W\|_{L_p(c,d)}.
\end{aligned}
\tag{4.27}
\]

Taking
\[
\eta_n=\gamma_n+\frac1n,
\tag{4.28}
\]

we obtain a positive sequence tending to zero and satisfying (4.12).

Thus
\[
(c)\Longrightarrow(a).
\qquad\square
\]

\subsection{ Proof of necessity}

We next prove that the existence of a Jackson inequality implies the compactness of the normalized weighted Sobolev class.

An important point is that boundedness of this class in \(L_p(c,d)\) is not assumed in advance. It must be deduced from the Jackson inequality itself.
\medskip

{\bf Lemma 4.4.} Suppose that \(W\in L_p(c,d)\) and that, for some fixed integer \(N\geq1\) and some constant \(A<\infty\),
\[
E_N(f)_{W,p}
\leq
A\|f'W\|_{L_p(c,d)}
\tag{4.29}
\]

for every \(f\in AC_{\mathrm{loc}}(c,d)\) with finite weighted derivative norm.

Then there exists a constant \(C>0\), independent of \(f\), such that
\[
\boxed{
\|(f-f(a))W\|_{L_p(c,d)}
\leq
C\|f'W\|_{L_p(c,d)}.
}
\tag{4.30}
\]

In particular, \(T_a\) is bounded on \(L_p(c,d)\).
\medskip

{\bf Proof.} By subtracting \(f(a)\) and using homogeneity, it suffices to consider functions satisfying
\[
f(a)=0,
\qquad
\|f'W\|_{L_p(c,d)}\leq1.
\tag{4.31}
\]

Fix a compact interval
\[
J=[u,v]\subset(c,d),
\qquad u<a<v.
\]

For \(x\in J\), Hölder's inequality gives
\[
\begin{aligned}
|f(x)|
&=
\left|\int_a^xf'(t)\,dt\right|\\
&\leq
\|f'W\|_{L_p(J)}
\|W^{-1}\|_{L_q(J)}\\
&\leq
\|W^{-1}\|_{L_q(J)}.
\end{aligned}
\tag{4.32}
\]

Consequently,
\[
\|fW\|_{L_p(J)}
\leq
\|W\|_{L_p(J)}
\|W^{-1}\|_{L_q(J)}
=:C_J.
\tag{4.33}
\]

By (4.29), there exists \(P_f\in\mathcal P_N\) such that
\[
\|(f-P_f)W\|_{L_p(c,d)}
\leq A+1.
\tag{4.34}
\]

It follows that
\[
\begin{aligned}
\|P_fW\|_{L_p(J)}
&\leq
\|fW\|_{L_p(J)}
+
\|(f-P_f)W\|_{L_p(J)}\\
&\leq C_J+A+1.
\end{aligned}
\tag{4.35}
\]

Since \(W\) is continuous and strictly positive on \(J\), the expression
\[
P\longmapsto\|PW\|_{L_p(J)}
\]

defines a norm on the finite-dimensional space \(\mathcal P_N\).

By equivalence of norms on finite-dimensional spaces, there exists a constant \(C_{N,J,W}>0\) such that
\[
\|P\|_{L_\infty[c,d]}
\leq
C_{N,J,W}\|PW\|_{L_p(J)}
\tag{4.36}
\]

for every \(P\in\mathcal P_N\).

Therefore,
\[
\|P_f\|_{L_\infty[c,d]}
\leq
C_{N,J,W}(C_J+A+1).
\tag{4.37}
\]

Using \(W\in L_p(c,d)\), we obtain
\[
\begin{aligned}
\|P_fW\|_{L_p(c,d)}
&\leq
\|P_f\|_{L_\infty[c,d]}
\|W\|_{L_p(c,d)}\\
&\leq
C_{N,J,W}(C_J+A+1)
\|W\|_{L_p(c,d)}.
\end{aligned}
\tag{4.38}
\]

Combining (4.34) and (4.38) yields
\[
\begin{aligned}
\|fW\|_{L_p(c,d)}
&\leq
\|(f-P_f)W\|_{L_p(c,d)}
+
\|P_fW\|_{L_p(c,d)}\\
&\leq
A+1+
C_{N,J,W}(C_J+A+1)
\|W\|_{L_p(c,d)}.
\end{aligned}
\tag{4.39}
\]

The right-hand side is independent of \(f\). Rescaling establishes (4.30).

The boundedness of \(T_a\) follows from the identification \(T_ag=f_gW\) in Section 3. \(\square\)
\medskip

{\bf Remark 4.5. } Lemma 4.4 shows that even a single fixed-degree approximation inequality implies the global weighted Poincaré inequality (4.30). However, such a fixed-degree inequality alone does not imply compactness.

We now complete the necessity argument.

Suppose that condition (a) of Theorem 4.3 holds. By Lemma 4.4, the class \(\mathcal K_{p,a}\) is bounded in \(L_p(c,d)\).

Moreover, the assumed Jackson inequality implies that
\[
\sup_{h\in\mathcal K_{p,a}}
\inf_{v\in V_n}
\|h-v\|_{L_p(c,d)}
\leq\eta_n.
\tag{4.40}
\]

Since
\[
\eta_n\longrightarrow0,
\]

Lemma 3.15 implies that \(\mathcal K_{p,a}\) is relatively compact in \(L_p(c,d)\).

By Theorem 3.7, \(T_a\) is compact, and consequently,
\[
\lim_{b\to d^-}\mathcal H_p^+(b)=0
\]

and
\[
\lim_{b\to c^+}\mathcal H_p^-(b)=0.
\]

Thus
\[
(a)\Longrightarrow(e)\Longrightarrow(d)\Longrightarrow(c).
\tag{4.41}
\]

The equivalence of (b) and (c) follows from Theorem 2.5. The equivalence of (c), (d) and (e) follows from Theorem 3.7, while the equivalence of (c) and (f) follows from Corollary 2.10.

This completes the proof of Theorem 4.3. \(\square\)

\subsection{A direct proof of the necessity of the fixed-base conditions}

Although the compactness argument provides a unified proof, it is instructive to establish the necessity of (4.13) and (4.14) directly from the Jackson inequality.

The following argument also clarifies the relationship between polynomial approximation and endpoint concentration.
\medskip

{\bf Proposition 4.6.} Suppose that the Jackson inequality (4.12) holds. Then
\[
\lim_{b\to d^-}
\sup_{f\in\mathcal B_{p,a}}
\|fW\|_{L_p(b,d)}
=0
\tag{4.42}
\]

and
\[
\lim_{b\to c^+}
\sup_{f\in\mathcal B_{p,a}}
\|fW\|_{L_p(c,b)}
=0.
\tag{4.43}
\]

{\bf Proof.} Fix \(n\geq1\). For each \(f\in\mathcal B_{p,a}\), choose \(P_{n,f}\in\mathcal P_n\) satisfying
\[
\|(f-P_{n,f})W\|_{L_p(c,d)}
\leq2\eta_n.
\tag{4.44}
\]

Fix a compact interval \(J\subset(c,d)\) containing \(a\) in its interior.

As in (4.33),
\[
\|fW\|_{L_p(J)}\leq C_J,
\]

uniformly for \(f\in\mathcal B_{p,a}\). Consequently,
\[
\|P_{n,f}W\|_{L_p(J)}
\leq C_J+2\eta_n.
\tag{4.45}
\]

By equivalence of norms on \(\mathcal P_n\), there exists a constant \(M_n<\infty\), independent of \(f\), such that
\[
\|P_{n,f}\|_{L_\infty[c,d]}
\leq M_n.
\tag{4.46}
\]

It follows that
\[
\begin{aligned}
\|fW\|_{L_p(b,d)}
&\leq
\|(f-P_{n,f})W\|_{L_p(b,d)}
+
\|P_{n,f}W\|_{L_p(b,d)}\\
&\leq
2\eta_n+
M_n\|W\|_{L_p(b,d)}.
\end{aligned}
\tag{4.47}
\]

Taking the supremum over \(f\in\mathcal B_{p,a}\), we obtain
\[
\sup_{f\in\mathcal B_{p,a}}
\|fW\|_{L_p(b,d)}
\leq
2\eta_n+
M_n\|W\|_{L_p(b,d)}.
\tag{4.48}
\]

Since \(p<\infty\) and \(W\in L_p(c,d)\),
\[
\|W\|_{L_p(b,d)}
\longrightarrow0
\qquad\text{as }b\to d^-.
\]

Hence
\[
\limsup_{b\to d^-}
\sup_{f\in\mathcal B_{p,a}}
\|fW\|_{L_p(b,d)}
\leq2\eta_n.
\tag{4.49}
\]

Finally, letting \(n\to\infty\), we obtain (4.42).

The proof of (4.43) is analogous. \(\square\)

To recover the fixed-base conditions explicitly, fix \(s\in(a,d)\). For \(1<p<\infty\), define
\[
f_s(x)=
\begin{cases}
0,&c<x\leq a,\\[2mm]
\displaystyle\int_a^xW(t)^{-q}\,dt,
&a<x<s,\\[3mm]
\displaystyle\int_a^sW(t)^{-q}\,dt,
&s\leq x<d.
\end{cases}
\tag{4.50}
\]

Then
\[
f_s'(x)=W(x)^{-q}\mathbf1_{(a,s)}(x),
\]

and therefore
\[
\begin{aligned}
\|f_s'W\|_{L_p(c,d)}
&=
\left(
\int_a^sW(t)^{p(1-q)}\,dt
\right)^{1/p}\\
&=
\left(
\int_a^sW(t)^{-q}\,dt
\right)^{1/p}.
\end{aligned}
\tag{4.51}
\]

On \((s,d)\), \(f_s\) is constant. Hence
\[
\|f_sW\|_{L_p(s,d)}
=
\|W\|_{L_p(s,d)}
\int_a^sW(t)^{-q}\,dt.
\tag{4.52}
\]

Dividing (4.52) by (4.51), we obtain
\[
\boxed{
\frac{\|f_sW\|_{L_p(s,d)}}
{\|f_s'W\|_{L_p(c,d)}}
=
\|W\|_{L_p(s,d)}
\|W^{-1}\|_{L_q(a,s)}.
}
\tag{4.53}
\]

By Proposition 4.6, the left-hand side tends to zero as \(s\to d^-\). Thus
\[
\lim_{s\to d^-}
\|W\|_{L_p(s,d)}
\|W^{-1}\|_{L_q(a,s)}
=0.
\]

For \(p=1\), the same conclusion follows by taking nonnegative functions \(g\in L_1(a,s)\) satisfying \(\|g\|_{L_1(a,s)}=1\) and defining
\[
f_g(x)
=
\int_a^x\frac{g(t)}{W(t)}\,dt,
\]

where \(g\) is extended by zero outside \((a,s)\). Taking the supremum over such \(g\) gives
\[
\sup_g\|f_gW\|_{L_1(s,d)}
=
\|W\|_{L_1(s,d)}
\|W^{-1}\|_{L_\infty(a,s)}.
\tag{4.54}
\]

The left-endpoint condition follows by reflection.
4.6. Quantitative Jackson estimates
The preceding characterization establishes the existence of a sequence \(\eta_n\to0\), but does not prescribe its rate of decay.

We next derive an explicit upper bound in terms of the localized Hardy quantities and the minimum of the weight on an interior interval.
\medskip

{\bf Theorem 4.7.} Let \(1\leq p<\infty\), and suppose that \(W\in L_p(c,d)\). For \(c<u<v<d\), define
\[
m_{u,v}
=
\min_{x\in[u,v]}W(x)>0.
\tag{4.55}
\]

Suppose that \(\mathcal H_p^-(u)\) and \(\mathcal H_p^+(v)\) are finite.

If \(1<p<\infty\), then
\[
\boxed{
\begin{aligned}
E_n(f)_{W,p}
\leq
\Bigg[
&K_p\max\{
\mathcal H_p^-(u),
\mathcal H_p^+(v)
\}\\
&+
C_p
\frac{(d-c)^{1/q}\|W\|_{L_p(c,d)}}
{m_{u,v}n^{1/q}}
\Bigg]
\|f'W\|_{L_p(c,d)}.
\end{aligned}
}
\tag{4.56}
\]

Here \(C_p\) is independent of \(f,n,u,v\) and \(W\).
\medskip

{\bf Proof.} Let
\[
F=S_{u,v}f,
\]

where \(S_{u,v}\) is the constant-extension operator defined in (2.43).

By Theorem 2.11,
\[
\begin{aligned}
\|(f-F)W\|_{L_p(c,d)}
\leq
K_p\max\{
\mathcal H_p^-(u),
\mathcal H_p^+(v)
\}
\|f'W\|_{L_p(c,d)}.
\end{aligned}
\tag{4.57}
\]

Moreover, \(F\) extends to an absolutely continuous function on \([c,d]\), with
\[
F'(x)=
\begin{cases}
f'(x),&u<x<v,\\
0,&x\in(c,u)\cup(v,d),
\end{cases}
\]

almost everywhere. Consequently,
\[
\|F'\|_{L_p(c,d)}
\leq
m_{u,v}^{-1}
\|f'W\|_{L_p(c,d)}.
\tag{4.58}
\]

For \(x,y\in[c,d]\), Hölder's inequality yields
\[
\begin{aligned}
|F(x)-F(y)|
&\leq
\left|\int_y^x|F'(t)|\,dt\right|\\
&\leq
|x-y|^{1/q}\|F'\|_{L_p(c,d)}\\
&\leq
\frac{|x-y|^{1/q}}{m_{u,v}}
\|f'W\|_{L_p(c,d)}.
\end{aligned}
\tag{4.59}
\]

Thus the ordinary modulus of continuity satisfies
\[
\omega(F,\delta)
\leq
\frac{\delta^{1/q}}{m_{u,v}}
\|f'W\|_{L_p(c,d)}.
\tag{4.60}
\]

By the classical uniform Jackson theorem, there exists \(P_n\in\mathcal P_n\) such that
\[
\|F-P_n\|_{L_\infty[c,d]}
\leq
C_p\omega\left(F,\frac{d-c}{n}\right).
\tag{4.61}
\]

Combining (4.60) and (4.61), we obtain
\[
\|F-P_n\|_{L_\infty[c,d]}
\leq
C_p
\frac{(d-c)^{1/q}}
{m_{u,v}n^{1/q}}
\|f'W\|_{L_p(c,d)}.
\tag{4.62}
\]

Therefore,
\[
\begin{aligned}
\|(F-P_n)W\|_{L_p(c,d)}
\leq
C_p
\frac{(d-c)^{1/q}\|W\|_{L_p(c,d)}}
{m_{u,v}n^{1/q}}
\|f'W\|_{L_p(c,d)}.
\end{aligned}
\tag{4.63}
\]

Finally,
\[
E_n(f)_{W,p}
\leq
\|(f-F)W\|_{L_p(c,d)}
+
\|(F-P_n)W\|_{L_p(c,d)}.
\]

Substitution of (4.57) and (4.63) establishes (4.56). \(\square\)
\medskip

{\bf Corollary 4.8.} Suppose that \(1<p<\infty\) and that the localized Hardy conditions hold. Then an admissible sequence of Jackson constants is given by
\[
\begin{aligned}
\eta_n
=
\frac1n+
\inf_{c<u<v<d}
\Bigg\{
&K_p\max\{
\mathcal H_p^-(u),
\mathcal H_p^+(v)
\}\\
&+
C_p
\frac{(d-c)^{1/q}\|W\|_{L_p(c,d)}}
{m_{u,v}n^{1/q}}
\Bigg\}.
\end{aligned}
\tag{4.64}
\]

Moreover,
\[
\lim_{n\to\infty}\eta_n=0.
\tag{4.65}
\]

{\bf Proof.} The inequality follows from Theorem 4.7.

To establish convergence, fix \(\varepsilon>0\). Choose \(u,v\) sufficiently close to \(c,d\), respectively, that
\[
K_p\max\{
\mathcal H_p^-(u),
\mathcal H_p^+(v)
\}
<
\frac{\varepsilon}{2}.
\]

For these fixed \(u,v\), we have \(m_{u,v}>0\). Hence the second term in braces in (4.64) tends to zero as \(n\to\infty\).

It follows that \(\limsup_{n\to\infty}\eta_n\leq\varepsilon/2\). Since \(\varepsilon\) is arbitrary, (4.65) follows. \(\square\)

\subsection{A quantitative estimate for \(p=1\)}

The argument of Theorem 4.7 does not yield a decaying bound when \(p=1\), because the conjugate exponent is \(q=\infty\).

Nevertheless, an explicit estimate can be obtained by combining the ordinary \(L_1\) Jackson theorem with truncation of the weight.

For \(M>0\), define
\[
W_M(x)=\min\{W(x),M\}
\tag{4.66}
\]

and
\[
R_W(M)
=
\int_{\{x:W(x)>M\}}W(x)\,dx.
\tag{4.67}
\]

Since \(W\in L_1(c,d)\),
\[
R_W(M)\longrightarrow0
\qquad\text{as }M\to\infty.
\tag{4.68}
\]

We use the following classical bounded-variation approximation estimate.
\medskip

{\bf Lemma 4.9.} There exists an absolute constant \(C>0\) such that, for every \(F\in AC[c,d]\) and every \(n\geq1\), there exists \(P_n\in\mathcal P_n\) satisfying
\[
\|F-P_n\|_{L_1(c,d)}
\leq
\frac{C(d-c)}{n}\|F'\|_{L_1(c,d)}
\tag{4.69}
\]

and
\[
\|P_n\|_{L_\infty[c,d]}
\leq
\|F\|_{L_\infty[c,d]}.
\tag{4.70}
\]

{\bf Proof.} By an affine change of variables, it suffices to consider \([-1,1]\).

Define the even \(2\pi\)-periodic function
\[
G(\theta)=F(\cos\theta).
\]

Let \(J_n\) be a nonnegative, even, normalized trigonometric Jackson kernel of degree at most \(n\), satisfying
\[
\int_{-\pi}^{\pi}J_n(t)\,dt=1
\]

and
\[
\int_{-\pi}^{\pi}|t|J_n(t)\,dt
\leq\frac{C}{n}.
\tag{4.71}
\]

The convolution
\[
Q_n(\theta)
=
\int_{-\pi}^{\pi}
G(\theta-t)J_n(t)\,dt
\tag{4.72}
\]

is an even trigonometric polynomial of degree at most \(n\). Hence there exists \(P_n\in\mathcal P_n\) such that
\[
Q_n(\theta)=P_n(\cos\theta).
\tag{4.73}
\]

By positivity and normalization of the kernel,
\[
\|P_n\|_{L_\infty[-1,1]}
=
\|Q_n\|_{L_\infty}
\leq
\|G\|_{L_\infty}
=
\|F\|_{L_\infty[-1,1]}.
\tag{4.74}
\]

Furthermore, the standard translation estimate for periodic functions of bounded variation gives
\[
\|G(\cdot-t)-G\|_{L_1(-\pi,\pi)}
\leq
|t|\operatorname{Var}(G).
\]

Since
\[
\operatorname{Var}(G)
=
2\|F'\|_{L_1(-1,1)},
\]

we obtain
\[
\begin{aligned}
\|G-Q_n\|_{L_1(-\pi,\pi)}
&\leq
\operatorname{Var}(G)
\int_{-\pi}^{\pi}|t|J_n(t)\,dt\\
&\leq
\frac{C}{n}\|F'\|_{L_1(-1,1)}.
\end{aligned}
\tag{4.75}
\]

Finally,
\[
\begin{aligned}
\|F-P_n\|_{L_1(-1,1)}
&=
\int_0^\pi
|G(\theta)-Q_n(\theta)|\sin\theta\,d\theta\\
&\leq
\|G-Q_n\|_{L_1(-\pi,\pi)}.
\end{aligned}
\]

Rescaling to \([c,d]\) proves (4.69) and (4.70). \(\square\)
\medskip

{\bf Theorem 4.10.} Suppose that \(W\in L_1(c,d)\). Let \(c<u<a<v<d\) and \(M>0\). Then
\[
\boxed{
\begin{aligned}
E_n(f)_{W,1}
\leq
\Bigg[
&\max\{
\mathcal H_1^-(u),
\mathcal H_1^+(v)
\}\\
&+
\frac{C(d-c)M}{nm_{u,v}}
+
\frac{2R_W(M)}{m_{u,v}}
\Bigg]
\|f'W\|_{L_1(c,d)},
\end{aligned}
}
\tag{4.76}
\]

whenever the corresponding localized Hardy quantities are finite.

{\bf Proof.} By subtracting a constant, we may assume that \(f(a)=0\). Let
\[
F=S_{u,v}f.
\]

Theorem 2.11, with \(K_1=1\), gives
\[
\|(f-F)W\|_{L_1(c,d)}
\leq
\max\{
\mathcal H_1^-(u),
\mathcal H_1^+(v)
\}
\|f'W\|_{L_1(c,d)}.
\tag{4.77}
\]

Since \(F(a)=0\),
\[
\|F\|_{L_\infty[c,d]}
\leq
\|F'\|_{L_1(c,d)}
\leq
m_{u,v}^{-1}\|f'W\|_{L_1(c,d)}.
\tag{4.78}
\]

By Lemma 4.9, there exists \(P_n\in\mathcal P_n\) such that
\[
\|F-P_n\|_{L_1(c,d)}
\leq
\frac{C(d-c)}{nm_{u,v}}
\|f'W\|_{L_1(c,d)}
\tag{4.79}
\]

and
\[
\|P_n\|_{L_\infty[c,d]}
\leq
\|F\|_{L_\infty[c,d]}.
\tag{4.80}
\]

Splitting the weighted integral into the sets where \(W\leq M\) and \(W>M\), we obtain
\[
\begin{aligned}
\|(F-P_n)W\|_{L_1(c,d)}
&\leq
M\|F-P_n\|_{L_1(c,d)}\\
&\quad+
\|F-P_n\|_{L_\infty[c,d]}R_W(M).
\end{aligned}
\tag{4.81}
\]

By (4.78) and (4.80),
\[
\|F-P_n\|_{L_\infty[c,d]}
\leq
\frac{2}{m_{u,v}}
\|f'W\|_{L_1(c,d)}.
\tag{4.82}
\]

Substituting (4.79) and (4.82) into (4.81) gives
\[
\begin{aligned}
\|(F-P_n)W\|_{L_1(c,d)}
\leq
\left[
\frac{C(d-c)M}{nm_{u,v}}
+
\frac{2R_W(M)}{m_{u,v}}
\right]
\|f'W\|_{L_1(c,d)}.
\end{aligned}
\tag{4.83}
\]

Combining (4.77) and (4.83) establishes (4.76). \(\square\)

{\bf Corollary 4.11.} Suppose that the localized Hardy conditions hold for \(p=1\). Then the right-hand coefficient in (4.76) can be made arbitrarily small by choosing \(u,v,M\) and \(n\) successively.
\medskip

{\bf Proof.} Given \(\varepsilon>0\), first choose \(u,v\) such that
\[
\max\{
\mathcal H_1^-(u),
\mathcal H_1^+(v)
\}
<
\frac{\varepsilon}{3}.
\]

For these fixed \(u,v\), choose \(M\) sufficiently large that
\[
\frac{2R_W(M)}{m_{u,v}}
<
\frac{\varepsilon}{3}.
\]

Finally, choose \(n\) sufficiently large that
\[
\frac{C(d-c)M}{nm_{u,v}}
<
\frac{\varepsilon}{3}.
\]

The conclusion follows from Theorem 4.10. \(\square\)
\medskip

Thus the existence of an \(L_1\) Jackson theorem can also be established by a constructive approximation argument, without appealing directly to polynomial density and compactness.

\subsection{Optimal Jackson constants and compactness}

We now investigate the optimal constants in the Jackson inequalities.

Define
\[
\mathcal J_{n,p}(W)
=
\sup_{\substack{
f\in AC_{\mathrm{loc}}(c,d)\\
0<\|f'W\|_{L_p(c,d)}<\infty
}}
\frac{E_n(f)_{W,p}}
{\|f'W\|_{L_p(c,d)}}.
\tag{4.84}
\]

The supremum is allowed to take the value \(+\infty\).

By normalization,
\[
\mathcal J_{n,p}(W)
=
\sup_{f\in\mathcal B_{p,a}}
E_n(f)_{W,p}.
\tag{4.85}
\]

In particular, \(\mathcal J_{n,p}(W)\) is independent of the normalization point \(a\).
\medskip

{\bf Proposition 4.12.} The sequence
\[
\{\mathcal J_{n,p}(W)\}_{n=1}^{\infty}
\]

is nonincreasing. Furthermore, the following statements are equivalent:

(a) \(\mathcal J_{n,p}(W)<\infty\) for some \(n\geq1\).

(b) \(\mathcal J_{n,p}(W)<\infty\) for every \(n\geq1\).

(c) The operator \(T_a\) is bounded on \(L_p(c,d)\).

(d)
\[
\mathcal H_p^-(a)<\infty,
\qquad
\mathcal H_p^+(a)<\infty.
\tag{4.86}
\]

Moreover,
\[
\boxed{
\lim_{n\to\infty}\mathcal J_{n,p}(W)=0
\quad\Longleftrightarrow\quad
T_a\text{ is compact}.
}
\tag{4.87}
\]

{\bf Proof.} Since \(\mathcal P_n\subset\mathcal P_{n+1}\),
\[
E_{n+1}(f)_{W,p}
\leq
E_n(f)_{W,p}.
\]

Taking the supremum over normalized functions establishes monotonicity.

The implication (a) \(\Rightarrow\) (c) follows from Lemma 4.4.

Suppose that (c) holds. Since the constant polynomial \(P(x)=f(a)\) belongs to every \(\mathcal P_n\),
\[
\begin{aligned}
E_n(f)_{W,p}
&\leq
\|(f-f(a))W\|_{L_p(c,d)}\\
&\leq
\|T_a\|_{p\to p}
\|f'W\|_{L_p(c,d)}.
\end{aligned}
\tag{4.88}
\]

Consequently,
\[
\mathcal J_{n,p}(W)
\leq
\|T_a\|_{p\to p}<\infty
\tag{4.89}
\]

for every \(n\geq1\). Thus (c) implies (b), while (b) trivially implies (a).

The equivalence of (c) and (d) follows from Proposition 3.1.

Finally, (4.87) follows from Theorem 4.3. \(\square\)

This proposition distinguishes two fundamentally different approximation properties:
\begin{itemize}
\item Boundedness of \(T_a\) is equivalent to the existence of a finite weighted approximation constant for any fixed degree.
\item Compactness of \(T_a\) is equivalent to the convergence of the optimal Jackson constants to zero.
\end{itemize}

\subsection{Endpoint obstructions and nonvanishing Jackson constants}

The essential-norm estimates of Section 3 suggest that the limiting localized Hardy quantities should also control the failure of the Jackson constants to converge to zero.

Recall that
\[
\Lambda_p^+
=
\lim_{b\to d^-}\mathcal H_p^+(b),
\qquad
\Lambda_p^-
=
\lim_{b\to c^+}\mathcal H_p^-(b),
\tag{4.90}
\]

and define
\[
\Lambda_p=\max\{\Lambda_p^-,\Lambda_p^+\}.
\tag{4.91}
\]

We obtain the following quantitative result.
\medskip

{\bf Theorem 4.13.} Let \(1\leq p<\infty\), and suppose that \(T_a\) is bounded on \(L_p(c,d)\). Then
\[
\boxed{
\Lambda_p
\leq
\lim_{n\to\infty}\mathcal J_{n,p}(W)
\leq
K_p\Lambda_p.
}
\tag{4.92}
\]

In particular, for \(p=1\),
\[
\boxed{
\lim_{n\to\infty}\mathcal J_{n,1}(W)
=
\Lambda_1.
}
\tag{4.93}
\]

{\bf Proof.} We first establish the upper bound.

Fix \(c<u<a<v<d\). By Lemma 3.4, \(T_a^{u,v}\) is compact. By Lemma 4.1 and Lemma 3.14,
\[
\lim_{n\to\infty}
\sup_{\|g\|_{L_p(c,d)}\leq1}
\operatorname{dist}(T_a^{u,v}g,V_n)
=0,
\tag{4.94}
\]

where \(V_n\) is defined by (4.19).

For every \(g\) in the unit ball of \(L_p(c,d)\),
\[
\begin{aligned}
\operatorname{dist}(T_ag,V_n)
&\leq
\|(T_a-T_a^{u,v})g\|_{L_p(c,d)}\\
&\quad+
\operatorname{dist}(T_a^{u,v}g,V_n).
\end{aligned}
\tag{4.95}
\]

Taking the supremum over \(g\) and using Lemma 3.6 gives
\[
\begin{aligned}
\mathcal J_{n,p}(W)
&\leq
K_p\max\{
\mathcal H_p^-(u),
\mathcal H_p^+(v)
\}\\
&\quad+
\sup_{\|g\|_{L_p(c,d)}\leq1}
\operatorname{dist}(T_a^{u,v}g,V_n).
\end{aligned}
\tag{4.96}
\]

Letting \(n\to\infty\), and subsequently \(u\to c^+\) and \(v\to d^-\), yields
\[
\lim_{n\to\infty}\mathcal J_{n,p}(W)
\leq
K_p\Lambda_p.
\tag{4.97}
\]

For the lower bound, suppose that \(\Lambda_p^+>0\). Fix \(\varepsilon>0\). As in the proof of Theorem 3.7, there exist sequences \(b_j\to d^-\) and \(g_j\in L_p(c,d)\) satisfying
\[
\|g_j\|_{L_p(c,d)}\leq1,
\]

with \(g_j\) vanishing almost everywhere outside \((b_j,d)\), such that
\[
\|T_ag_j\|_{L_p(c,d)}
\geq
\Lambda_p^+-\varepsilon.
\tag{4.98}
\]

Set
\[
h_j=T_ag_j.
\]

Then \(h_j=0\) on \((c,b_j)\).

Fix \(n\geq1\). Choose \(v_j\in V_n\) such that
\[
\|h_j-v_j\|_{L_p(c,d)}
\leq
\operatorname{dist}(h_j,V_n)+\frac1j.
\tag{4.99}
\]

Since \(T_a\) is bounded and \(0\in V_n\),
\[
\begin{aligned}
\|v_j\|_{L_p(c,d)}
&\leq
\|h_j\|_{L_p(c,d)}
+
\|h_j-v_j\|_{L_p(c,d)}\\
&\leq
2\|T_a\|_{p\to p}+\frac1j.
\end{aligned}
\tag{4.100}
\]

Thus \(\{v_j\}\) is bounded in the finite-dimensional space \(V_n\).

Write
\[
v_j=WP_j,
\qquad P_j\in\mathcal P_n.
\]

By equivalence of norms on \(\mathcal P_n\), there exists a constant \(C_n\), independent of \(j\), such that
\[
\|P_j\|_{L_\infty[c,d]}
\leq C_n.
\tag{4.101}
\]

Consequently,
\[
\|v_j\|_{L_p(b_j,d)}
\leq
C_n\|W\|_{L_p(b_j,d)}
\longrightarrow0.
\tag{4.102}
\]

Here the assumption \(p<\infty\) is essential.

Since \(h_j\) vanishes outside \((b_j,d)\),
\[
\begin{aligned}
\|h_j-v_j\|_{L_p(c,d)}
&\geq
\|h_j-v_j\|_{L_p(b_j,d)}\\
&\geq
\|h_j\|_{L_p(c,d)}
-
\|v_j\|_{L_p(b_j,d)}.
\end{aligned}
\tag{4.103}
\]

Combining (4.98), (4.99) and (4.102), we obtain
\[
\liminf_{j\to\infty}
\operatorname{dist}(h_j,V_n)
\geq
\Lambda_p^+-\varepsilon.
\tag{4.104}
\]

Therefore,
\[
\mathcal J_{n,p}(W)
\geq
\Lambda_p^+-\varepsilon.
\]

Letting \(\varepsilon\to0^+\) gives
\[
\mathcal J_{n,p}(W)\geq\Lambda_p^+.
\tag{4.105}
\]

The analogous left-endpoint argument yields
\[
\mathcal J_{n,p}(W)\geq\Lambda_p^-.
\tag{4.106}
\]

Hence, for every \(n\geq1\),
\[
\mathcal J_{n,p}(W)\geq\Lambda_p.
\tag{4.107}
\]

Combining (4.97) and (4.107) establishes (4.92).

Since \(K_1=1\), equality (4.93) follows immediately. \(\square\)

{\bf Remark 4.14.} Theorem 4.13 strengthens the qualitative characterization in Theorem 4.3. It shows that a nonzero endpoint defect imposes a positive lower bound on the optimal Jackson constants, regardless of the degree of the approximating polynomials.

In the case \(p=1\), the limiting optimal Jackson constant is determined exactly by the endpoint defects.

Using Proposition 2.7, this equality can be written as
\[
\boxed{
\begin{aligned}
\lim_{n\to\infty}\mathcal J_{n,1}(W)
=
\max\Bigg\{
&\limsup_{x\to c^+}
\frac{\displaystyle\int_c^xW(t)\,dt}{W(x)},\\
&\limsup_{x\to d^-}
\frac{\displaystyle\int_x^dW(t)\,dt}{W(x)}
\Bigg\}.
\end{aligned}
}
\tag{4.108}
\]

This formula provides a quantitative description of the obstruction to \(L_1\) Jackson approximation.

\subsection{The case of weights bounded above and below.}

As a simple application, we recover the classical order \(n^{-1}\) for weights equivalent to the constant weight.
\medskip

{\bf Corollary 4.15.} Suppose that there exist constants \(0<m\leq M<\infty\) such that
\[
m\leq W(x)\leq M,
\qquad x\in(c,d).
\tag{4.109}
\]

Then, for every \(1\leq p<\infty\),
\[
\boxed{
E_n(f)_{W,p}
\leq
C_p\frac{M}{m}
\frac{d-c}{n}
\|f'W\|_{L_p(c,d)}.
}
\tag{4.110}
\]

{\bf Proof.} Since \(W\geq m\),
\[
\|f'\|_{L_p(c,d)}
\leq
m^{-1}\|f'W\|_{L_p(c,d)}.
\tag{4.111}
\]

In particular, \(f\) extends to an absolutely continuous function on \([c,d]\).

By the classical unweighted \(L_p\) Jackson theorem,
\[
\inf_{P\in\mathcal P_n}
\|f-P\|_{L_p(c,d)}
\leq
C_p\frac{d-c}{n}
\|f'\|_{L_p(c,d)}.
\tag{4.112}
\]

Using \(W\leq M\), we obtain
\[
\begin{aligned}
E_n(f)_{W,p}
&\leq
M\inf_{P\in\mathcal P_n}
\|f-P\|_{L_p(c,d)}\\
&\leq
C_pM\frac{d-c}{n}
\|f'\|_{L_p(c,d)}\\
&\leq
C_p\frac{M}{m}
\frac{d-c}{n}
\|f'W\|_{L_p(c,d)}.
\end{aligned}
\]

This proves (4.110). \(\square\)

{\bf Remark 4.16.} Corollary 4.15 gives the classical Jackson rate under a strong comparability assumption. By contrast, Theorem 4.3 establishes the existence of a vanishing sequence of Jackson constants under the much weaker necessary and sufficient endpoint conditions.

Determining the optimal rate of decay of \(\mathcal J_{n,p}(W)\) for general admissible weights is a separate problem.

\subsection{Comparison with the real-line characterization}

It is useful to emphasize the relationship between Theorem 4.3 and Lubinsky's characterization on \(\mathbb R\).

On the real line, the corresponding conditions are
\[
\lim_{x\to\infty}
\|W\|_{L_p(x,\infty)}
\|W^{-1}\|_{L_q(0,x)}
=0
\tag{4.113}
\]

and
\[
\lim_{x\to-\infty}
\|W\|_{L_p(-\infty,x)}
\|W^{-1}\|_{L_q(x,0)}
=0.
\tag{4.114}
\]

On a finite interval, for \(1\leq p<\infty\), these are replaced by
\[
\lim_{x\to d^-}
\|W\|_{L_p(x,d)}
\|W^{-1}\|_{L_q(a,x)}
=0
\tag{4.115}
\]

and
\[
\lim_{x\to c^+}
\|W\|_{L_p(c,x)}
\|W^{-1}\|_{L_q(x,a)}
=0.
\tag{4.116}
\]

The formal similarity between these conditions reflects their common origin in weighted Hardy inequalities.

There are, however, important differences between the two settings. On a finite interval, every algebraic polynomial is bounded, and the assumption \(W\in L_p(c,d)\) ensures that every polynomial belongs to the weighted space. Moreover, the Weierstrass approximation theorem immediately yields polynomial density.

On the real line, polynomial growth at infinity introduces additional difficulties, and restricted-range inequalities play an important role in controlling polynomial approximation outside bounded intervals.

The finite-interval setting therefore permits a proof based directly on compactness and finite-dimensional approximation.

A further distinction arises when \(p=\infty\). In that case, the fixed-base conditions (4.115) and (4.116) are no longer necessary, even for the constant weight. The localized Hardy formulation is consequently indispensable for obtaining a characterization valid for all exponents.

\subsection{Concluding observations}

The main result of this section establishes that, for \(1\leq p<\infty\) and continuous positive weights satisfying \(W\in L_p(c,d)\),
\[
\boxed{
\begin{gathered}
W\text{ admits an }L_p\text{ Jackson theorem}\\[2mm]
\Updownarrow\\[2mm]
\displaystyle
\lim_{x\to d^-}
\|W\|_{L_p(x,d)}
\|W^{-1}\|_{L_q(a,x)}
=0,\\[2mm]
\displaystyle
\lim_{x\to c^+}
\|W\|_{L_p(c,x)}
\|W^{-1}\|_{L_q(x,a)}
=0\\[2mm]
\Updownarrow\\[2mm]
T_a\text{ is compact on }L_p(c,d).
\end{gathered}
}
\tag{4.117}
\]

In addition to this qualitative characterization, we have obtained explicit upper bounds for the Jackson constants in terms of localized Hardy quantities.

We have also established the quantitative obstruction estimate
\[
\boxed{
\Lambda_p
\leq
\lim_{n\to\infty}\mathcal J_{n,p}(W)
\leq
K_p\Lambda_p,
}
\tag{4.118}
\]

with equality when \(p=1\).

These results demonstrate that the limiting behavior of the localized Hardy quantities governs not only the existence of weighted Jackson theorems but also the asymptotic behavior of the optimal approximation constants when such theorems fail.

In the next section, we shall investigate the case \(p=\infty\). Although polynomial density in the full weighted uniform space is no longer available, the endpoint truncation procedure developed in Section 2 will enable us to establish a complete characterization under the assumption \(W\in L_\infty(c,d)\), thereby completing the proof of Theorem 1.1.

\section{The uniform norm and a unified characterization of weighted Jackson theorems}

\cite{C,DevLor,J,LO,Lub4,R,T}. In this section, we investigate the existence of weighted Jackson inequalities in the uniform norm. Unlike the case \(1\leq p<\infty\), the fixed-base Hardy conditions are no longer necessary, and algebraic polynomials need not be dense in the entire weighted Lebesgue space.

Nevertheless, the localized Hardy conditions introduced in Section 2 provide a complete characterization. The principal ingredients are the endpoint truncation estimate of Theorem 2.11, the compactness characterization of Theorem 3.7 and the classical uniform Jackson theorem.

We also obtain quantitative estimates for the optimal Jackson constants and complete the proof of Theorem 1.1 for the entire range \(1\leq p\leq\infty\).

Throughout this section, unless otherwise stated, we assume that
\[
I=(c,d),\qquad -\infty<c<d<\infty,
\]

and that \(W:I\to(0,\infty)\) is continuous, with
\[
W\in L_\infty(I).
\tag{5.1}
\]

We write
\[
E_n(f)_{W,\infty}
=
\inf_{P\in\mathcal P_n}
\|(f-P)W\|_{L_\infty(I)}.
\tag{5.2}
\]

\subsection{The failure of the fixed-base characterization}
Recall that, for \(1\leq p<\infty\), the existence of an \(L_p\) Jackson theorem is equivalent to the vanishing of the fixed-base Hardy quantities
\[
H_{p,a}^+(x)
=
\|W\|_{L_p(x,d)}
\|W^{-1}\|_{L_q(a,x)}
\tag{5.3}
\]

and
\[
H_{p,a}^-(x)
=
\|W\|_{L_p(c,x)}
\|W^{-1}\|_{L_q(x,a)}
\tag{5.4}
\]

at the corresponding endpoints.

When \(p=\infty\), these quantities become
\[
H_{\infty,a}^+(x)
=
\|W\|_{L_\infty(x,d)}
\int_a^x\frac{dt}{W(t)}
\tag{5.5}
\]

and
\[
H_{\infty,a}^-(x)
=
\|W\|_{L_\infty(c,x)}
\int_x^a\frac{dt}{W(t)}.
\tag{5.6}
\]

Their vanishing remains sufficient but is no longer necessary for the existence of a Jackson theorem.

Indeed, consider the constant weight
\[
W(x)\equiv1.
\]

Then
\[
H_{\infty,a}^+(x)=x-a,
\qquad
H_{\infty,a}^-(x)=a-x,
\]

so that
\[
\lim_{x\to d^-}H_{\infty,a}^+(x)=d-a>0
\tag{5.7}
\]

and
\[
\lim_{x\to c^+}H_{\infty,a}^-(x)=a-c>0.
\tag{5.8}
\]

Nevertheless, the classical Jackson theorem gives
\[
E_n(f)_{1,\infty}
\leq
C\frac{d-c}{n}
\|f'\|_{L_\infty(c,d)}.
\tag{5.9}
\]

The difficulty is that the uniform norm does not possess the absolute continuity property used in the finite-\(p\) argument.

The appropriate quantities are instead
\[
\boxed{
\mathcal H_\infty^+(b)
=
\sup_{b<x<d}
W(x)\int_b^x\frac{dt}{W(t)}
}
\tag{5.10}
\]

and
\[
\boxed{
\mathcal H_\infty^-(b)
=
\sup_{c<x<b}
W(x)\int_x^b\frac{dt}{W(t)}.
}
\tag{5.11}
\]

For the constant weight, these reduce to
\[
\mathcal H_\infty^+(b)=d-b,
\qquad
\mathcal H_\infty^-(b)=b-c,
\tag{5.12}
\]

and therefore vanish at the corresponding endpoints.

This motivates the characterization established below.

\subsection{The principal characterization in the uniform norm}

{\bf Theorem 5.1.} Let \(W:(c,d)\to(0,\infty)\) be continuous and bounded. Then the following statements are equivalent:

(a) There exists a sequence of positive numbers \(\{\eta_n\}_{n=1}^{\infty}\), with
\[
\lim_{n\to\infty}\eta_n=0,
\tag{5.13}
\]

such that
\[
E_n(f)_{W,\infty}
\leq
\eta_n\|f'W\|_{L_\infty(c,d)}
\tag{5.14}
\]

for every \(f\in AC_{\mathrm{loc}}(c,d)\) satisfying
\[
\|f'W\|_{L_\infty(c,d)}<\infty.
\]

(b) The localized Hardy conditions
\[
\boxed{
\lim_{b\to d^-}
\sup_{b<x<d}
W(x)\int_b^x\frac{dt}{W(t)}
=0
}
\tag{5.15}
\]

and
\[
\boxed{
\lim_{b\to c^+}
\sup_{c<x<b}
W(x)\int_x^b\frac{dt}{W(t)}
=0
}
\tag{5.16}
\]

hold.

(c) For some, and hence every, \(a\in(c,d)\), the weighted integration operator
\[
(T_ag)(x)
=
W(x)\int_a^x\frac{g(t)}{W(t)}\,dt
\tag{5.17}
\]

is compact from \(L_\infty(c,d)\) into itself.

(d) The normalized weighted Sobolev class
\[
\mathcal K_{\infty,a}
=
\left\{
fW:
f\in AC_{\mathrm{loc}}(c,d),\
f(a)=0,\
\|f'W\|_{L_\infty(c,d)}\leq1
\right\}
\tag{5.18}
\]

is relatively compact in \(L_\infty(c,d)\).

(e) The constant-extension operators \(S_{u,v}\), defined by (2.43), satisfy
\[
\boxed{
\lim_{\substack{u\to c^+\\v\to d^-}}
\sup_{f\in\mathcal B_{\infty,a}}
\|(f-S_{u,v}f)W\|_{L_\infty(c,d)}
=0.
}
\tag{5.19}
\]

Theorem 5.1 establishes the uniform-norm counterpart of Theorem 4.3.

\subsection{Proof of sufficiency}

We first establish that the localized Hardy conditions imply the Jackson inequality.

Suppose that
\[
\lim_{u\to c^+}\mathcal H_\infty^-(u)=0
\]

and
\[
\lim_{v\to d^-}\mathcal H_\infty^+(v)=0.
\]

Fix \(c<u<a<v<d\), and let
\[
F=S_{u,v}f.
\]

Thus
\[
F(x)=
\begin{cases}
f(u),&c<x<u,\\
f(x),&u\leq x\leq v,\\
f(v),&v<x<d.
\end{cases}
\tag{5.20}
\]

By Theorem 2.11, with \(K_\infty=1\),
\[
\begin{aligned}
\|(f-F)W\|_{L_\infty(c,d)}
\leq
\max\{
\mathcal H_\infty^-(u),
\mathcal H_\infty^+(v)
\}
\|f'W\|_{L_\infty(c,d)}.
\end{aligned}
\tag{5.21}
\]

Define
\[
m_{u,v}
=
\min_{x\in[u,v]}W(x)>0.
\tag{5.22}
\]

Since \(F\) is constant outside \([u,v]\),
\[
\|F'\|_{L_\infty(c,d)}
\leq
\frac{1}{m_{u,v}}
\|f'W\|_{L_\infty(c,d)}.
\tag{5.23}
\]

In particular, \(F\) extends to a Lipschitz continuous function on \([c,d]\).

By the classical uniform Jackson theorem, there exists \(P_n\in\mathcal P_n\) satisfying
\[
\|F-P_n\|_{L_\infty[c,d]}
\leq
C\frac{d-c}{n}
\|F'\|_{L_\infty(c,d)}.
\tag{5.24}
\]

Consequently,
\[
\begin{aligned}
\|(F-P_n)W\|_{L_\infty(c,d)}
&\leq
\|W\|_{L_\infty(c,d)}
\|F-P_n\|_{L_\infty[c,d]}\\
&\leq
\frac{C(d-c)\|W\|_{L_\infty(c,d)}}
{nm_{u,v}}
\|f'W\|_{L_\infty(c,d)}.
\end{aligned}
\tag{5.25}
\]

Combining (5.21) and (5.25), we obtain
\[
\boxed{
\begin{aligned}
E_n(f)_{W,\infty}
\leq
\Bigg[
&\max\{
\mathcal H_\infty^-(u),
\mathcal H_\infty^+(v)
\}\\
&+
\frac{C(d-c)\|W\|_{L_\infty(c,d)}}
{nm_{u,v}}
\Bigg]
\|f'W\|_{L_\infty(c,d)}.
\end{aligned}
}
\tag{5.26}
\]

Let
\[
\begin{aligned}
\eta_n
=
\frac1n+
\inf_{c<u<a<v<d}
\Bigg\{
&\max\{
\mathcal H_\infty^-(u),
\mathcal H_\infty^+(v)
\}\\
&+
\frac{C(d-c)\|W\|_{L_\infty(c,d)}}
{nm_{u,v}}
\Bigg\}.
\end{aligned}
\tag{5.27}
\]

The sequence is positive and finite.

Given \(\varepsilon>0\), choose \(u,v\) sufficiently close to the corresponding endpoints that
\[
\max\{
\mathcal H_\infty^-(u),
\mathcal H_\infty^+(v)
\}
<
\frac{\varepsilon}{2}.
\tag{5.28}
\]

For these fixed \(u,v\), the second term in braces in (5.27) tends to zero as \(n\to\infty\). Therefore,
\[
\limsup_{n\to\infty}\eta_n
\leq\frac{\varepsilon}{2}.
\]

Since \(\varepsilon>0\) is arbitrary,
\[
\lim_{n\to\infty}\eta_n=0.
\tag{5.29}
\]

Thus condition (b) implies condition (a) of Theorem 5.1. \(\square\)

\subsection{Proof of necessity}

We next establish that the existence of an \(L_\infty\) Jackson theorem implies the localized Hardy conditions.

Suppose that there exists a sequence \(\eta_n\to0\) satisfying (5.14).

We first prove that the normalized class \(\mathcal K_{\infty,a}\) is bounded in \(L_\infty(c,d)\).

Fix a compact interval
\[
J=[u,v]\subset(c,d),
\qquad u<a<v.
\]

For \(f\in\mathcal B_{\infty,a}\), we have
\[
\begin{aligned}
|f(x)|
&=
\left|\int_a^xf'(t)\,dt\right|\\
&\leq
\int_J\frac{dt}{W(t)},
\qquad x\in J.
\end{aligned}
\tag{5.30}
\]

Hence
\[
\|fW\|_{L_\infty(J)}
\leq
\|W\|_{L_\infty(J)}
\int_J\frac{dt}{W(t)}
=:C_J.
\tag{5.31}
\]

Fix an integer \(N\geq1\). By the assumed Jackson inequality, there exists \(P_f\in\mathcal P_N\) satisfying
\[
\|(f-P_f)W\|_{L_\infty(c,d)}
\leq2\eta_N.
\tag{5.32}
\]

Consequently,
\[
\|P_fW\|_{L_\infty(J)}
\leq C_J+2\eta_N.
\tag{5.33}
\]

By equivalence of norms on \(\mathcal P_N\), there exists a constant \(C_{N,J,W}\) such that
\[
\|P_f\|_{L_\infty[c,d]}
\leq
C_{N,J,W}(C_J+2\eta_N).
\tag{5.34}
\]

Since \(W\) is bounded,
\[
\begin{aligned}
\|fW\|_{L_\infty(c,d)}
&\leq
\|(f-P_f)W\|_{L_\infty(c,d)}
+
\|P_fW\|_{L_\infty(c,d)}\\
&\leq
2\eta_N+
C_{N,J,W}(C_J+2\eta_N)
\|W\|_{L_\infty(c,d)}.
\end{aligned}
\tag{5.35}
\]

The right-hand side is independent of \(f\). Hence \(\mathcal K_{\infty,a}\) is bounded.

Now define
\[
V_n=\{WP:P\in\mathcal P_n\}.
\tag{5.36}
\]

The assumed Jackson inequality gives
\[
\sup_{h\in\mathcal K_{\infty,a}}
\operatorname{dist}(h,V_n)
\leq\eta_n.
\tag{5.37}
\]

Since \(\eta_n\to0\), Lemma 3.15 implies that \(\mathcal K_{\infty,a}\) is relatively compact in \(L_\infty(c,d)\).

By Theorem 3.7, the operator \(T_a\) is compact, and therefore
\[
\lim_{b\to d^-}\mathcal H_\infty^+(b)=0
\]

and
\[
\lim_{b\to c^+}\mathcal H_\infty^-(b)=0.
\]

Thus condition (a) implies condition (b).

The equivalence of conditions (b), (c) and (d) follows from Theorem 3.7. Finally, by Lemma 3.6 and the identity \(K_\infty=1\),
\[
\boxed{
\begin{aligned}
&\sup_{f\in\mathcal B_{\infty,a}}
\|(f-S_{u,v}f)W\|_{L_\infty(c,d)}\\
&\qquad=
\max\{
\mathcal H_\infty^-(u),
\mathcal H_\infty^+(v)
\}.
\end{aligned}
}
\tag{5.38}
\]

This establishes the equivalence of conditions (b) and (e), completing the proof of Theorem 5.1. \(\square\)

\subsection{A direct necessity argument using endpoint test functions}

The necessity of the localized Hardy conditions can also be seen through particularly simple test functions.
\medskip

{\bf Proposition 5.2.}  Suppose that \(\mathcal K_{\infty,a}\) is relatively compact in \(L_\infty(c,d)\). Then
\[
\lim_{b\to d^-}
\sup_{b<x<d}
W(x)\int_b^x\frac{dt}{W(t)}
=0.
\tag{5.39}
\]

An analogous statement holds at the left endpoint.
\medskip

{\bf Proof.} For \(a<b<d\), define
\[
f_b(x)=
\begin{cases}
0,&c<x\leq b,\\[2mm]
\displaystyle\int_b^x\frac{dt}{W(t)},
&b<x<d.
\end{cases}
\tag{5.40}
\]

Then \(f_b\in AC_{\mathrm{loc}}(c,d)\), \(f_b(a)=0\), and
\[
f_b'(x)W(x)=\mathbf1_{(b,d)}(x)
\quad\text{a.e.}
\tag{5.41}
\]

Thus
\[
\|f_b'W\|_{L_\infty(c,d)}=1.
\tag{5.42}
\]

Furthermore,
\[
\|f_bW\|_{L_\infty(c,d)}
=
\mathcal H_\infty^+(b).
\tag{5.43}
\]

For every fixed \(x\in(c,d)\),
\[
f_b(x)W(x)\longrightarrow0
\qquad\text{as }b\to d^-.
\tag{5.44}
\]

Suppose that (5.39) fails. Then there exist \(\varepsilon>0\) and a sequence \(b_j\to d^-\) such that
\[
\|f_{b_j}W\|_{L_\infty(c,d)}
\geq\varepsilon.
\tag{5.45}
\]

By relative compactness, a subsequence of \(\{f_{b_j}W\}\) converges in \(L_\infty(c,d)\). In view of (5.44), its limit must be zero almost everywhere.

This contradicts (5.45). Therefore (5.39) holds.

The left-endpoint assertion follows by reflection. \(\square\)
\medskip

{\bf Remark 5.3.} Proposition 5.2 explains why the moving integration limits in the localized Hardy conditions arise naturally.

The functions \(f_b\) measure the largest possible weighted variation of a function whose derivative is supported in a shrinking endpoint neighborhood. Compactness requires this variation to become uniformly negligible.
5.6. The closure of weighted polynomials
Unlike the finite-\(p\) case, algebraic polynomials are not dense in the entire weighted uniform space. It is therefore useful to identify the precise closure of weighted polynomials.

Define
\[
\mathcal A_W
=
\overline{
\bigcup_{n=1}^{\infty}
\{WP:P\in\mathcal P_n\}
}^{\,L_\infty(c,d)}.
\tag{5.46}
\]

For \(f\in C(c,d)\), introduce the endpoint oscillation quantities
\[
\Omega_W^+(f;b)
=
\inf_{\lambda\in\mathbb R}
\sup_{b<x<d}W(x)|f(x)-\lambda|
\tag{5.47}
\]

and
\[
\Omega_W^-(f;b)
=
\inf_{\lambda\in\mathbb R}
\sup_{c<x<b}W(x)|f(x)-\lambda|.
\tag{5.48}
\]

These quantities measure the extent to which \(f\) can be approximated by constants in the weighted uniform norm near the endpoints.

{\bf Theorem 5.4.} Let \(W:(c,d)\to(0,\infty)\) be continuous and bounded. Suppose that \(f\in C(c,d)\) and \(fW\in L_\infty(c,d)\). Then
\[
fW\in\mathcal A_W
\tag{5.49}
\]

if and only if
\[
\boxed{
\lim_{b\to d^-}\Omega_W^+(f;b)=0
}
\tag{5.50}
\]

and
\[
\boxed{
\lim_{b\to c^+}\Omega_W^-(f;b)=0.
}
\tag{5.51}
\]

{\bf Proof.} Suppose first that \(fW\in\mathcal A_W\).

Given \(\varepsilon>0\), choose an algebraic polynomial \(P\) satisfying
\[
\|(f-P)W\|_{L_\infty(c,d)}
<\varepsilon.
\tag{5.52}
\]

For \(b<x<d\),
\[
\begin{aligned}
W(x)|f(x)-P(d)|
&\leq
W(x)|f(x)-P(x)|\\
&\quad+
W(x)|P(x)-P(d)|.
\end{aligned}
\]

Therefore,
\[
\Omega_W^+(f;b)
\leq
\varepsilon+
\|W\|_{L_\infty(c,d)}
\sup_{b<x<d}|P(x)-P(d)|.
\tag{5.53}
\]

By continuity of \(P\),
\[
\limsup_{b\to d^-}\Omega_W^+(f;b)
\leq\varepsilon.
\]

Letting \(\varepsilon\to0^+\) establishes (5.50). The proof of (5.51) is analogous.

Conversely, suppose that (5.50) and (5.51) hold.

Fix \(\varepsilon>0\). Choose \(c<u<v<d\) and constants \(\lambda_-,\lambda_+\) such that
\[
\sup_{c<x<u}
W(x)|f(x)-\lambda_-|
<\varepsilon
\tag{5.54}
\]

and
\[
\sup_{v<x<d}
W(x)|f(x)-\lambda_+|
<\varepsilon.
\tag{5.55}
\]

Choose continuous cutoff functions \(\chi_-,\chi_+:[c,d]\to[0,1]\) with disjoint supports, such that \(\chi_-\) is identically one near \(c\) and vanishes on \([u,d]\), while \(\chi_+\) is identically one near \(d\) and vanishes on \([c,v]\).

Define
\[
\begin{aligned}
F(x)
={}&
(1-\chi_-(x)-\chi_+(x))f(x)\\
&+\chi_-(x)\lambda_-
+\chi_+(x)\lambda_+.
\end{aligned}
\tag{5.56}
\]

The function \(F\) is continuous on \((c,d)\) and is constant near each endpoint. Hence it extends continuously to \([c,d]\).

By (5.54) and (5.55),
\[
\|(f-F)W\|_{L_\infty(c,d)}
\leq\varepsilon.
\tag{5.57}
\]

By the Weierstrass approximation theorem, there exists a polynomial \(P\) satisfying
\[
\|F-P\|_{L_\infty[c,d]}
<
\frac{\varepsilon}{\|W\|_{L_\infty(c,d)}}.
\tag{5.58}
\]

It follows that
\[
\begin{aligned}
\|(f-P)W\|_{L_\infty(c,d)}
&\leq
\|(f-F)W\|_{L_\infty(c,d)}
+
\|(F-P)W\|_{L_\infty(c,d)}\\
&<2\varepsilon.
\end{aligned}
\]

Since \(\varepsilon>0\) is arbitrary, \(fW\in\mathcal A_W\). \(\square\)
\medskip

{\bf Corollary 5.5. } Suppose that the localized Hardy conditions (5.15) and (5.16) hold. Then
\[
\mathcal K_{\infty,a}\subset\mathcal A_W.
\tag{5.59}
\]

{\bf Proof.} For \(f\in\mathcal B_{\infty,a}\), Lemma 2.4 gives
\[
\Omega_W^+(f;b)
\leq
\sup_{b<x<d}W(x)|f(x)-f(b)|
\leq
\mathcal H_\infty^+(b).
\tag{5.60}
\]

Similarly,
\[
\Omega_W^-(f;b)
\leq
\mathcal H_\infty^-(b).
\tag{5.61}
\]

The result follows from Theorem 5.4. \(\square\)
\medskip

{\bf Remark 5.6.} Corollary 5.5 provides an alternative proof of sufficiency in Theorem 5.1.

Indeed, the localized Hardy conditions imply that \(\mathcal K_{\infty,a}\) is relatively compact by Theorem 3.7. Corollary 5.5 shows that every member of this class belongs to the closure of weighted polynomials. Lemma 3.14 then yields uniform polynomial approximation over the entire normalized class.

Thus the failure of polynomial density in the full weighted uniform space does not obstruct Jackson approximation on the relevant weighted Sobolev class.
5.7. Special forms of the endpoint conditions
We next consider two important cases in which the localized conditions simplify.
\medskip

{\bf Proposition 5.7.} Suppose that \(W\) is bounded above and bounded away from zero in a neighborhood of \(d\). More precisely, suppose that there exist \(b_0\in(c,d)\) and constants \(0<m\leq M<\infty\) such that
\[
m\leq W(x)\leq M,
\qquad b_0<x<d.
\tag{5.62}
\]

Then
\[
\boxed{
\mathcal H_\infty^+(b)
\leq
\frac{M}{m}(d-b),
\qquad b_0<b<d.
}
\tag{5.63}
\]

In particular, the right-endpoint localized Hardy condition holds.

An analogous assertion holds at the left endpoint.
\medskip

{\bf Proof.} For \(b_0<b<x<d\),
\[
W(x)\int_b^x\frac{dt}{W(t)}
\leq
\frac{M}{m}(x-b)
\leq
\frac{M}{m}(d-b).
\]

Taking the supremum over \(x\in(b,d)\) proves (5.63). \(\square\)
\medskip

Thus a bounded weight can fail the uniform Jackson characterization only through endpoint behavior that is not bounded away from zero.

The next result shows that the fixed-base condition becomes appropriate again when the weight tends to zero.
\medskip

{\bf Proposition 5.8.} Suppose that
\[
\lim_{x\to d^-}W(x)=0.
\tag{5.64}
\]

Then the following conditions are equivalent:

(a)
\[
\lim_{b\to d^-}\mathcal H_\infty^+(b)=0.
\tag{5.65}
\]

(b)
\[
\lim_{x\to d^-}
W(x)\int_a^x\frac{dt}{W(t)}
=0.
\tag{5.66}
\]

(c)
\[
\lim_{x\to d^-}
\|W\|_{L_\infty(x,d)}
\int_a^x\frac{dt}{W(t)}
=0.
\tag{5.67}
\]

{\bf Proof.} Suppose first that (a) holds. Fix \(b\in(a,d)\). For \(b<x<d\),
\[
\begin{aligned}
W(x)\int_a^x\frac{dt}{W(t)}
&=
W(x)\int_a^b\frac{dt}{W(t)}
+
W(x)\int_b^x\frac{dt}{W(t)}\\
&\leq
W(x)\int_a^b\frac{dt}{W(t)}
+
\mathcal H_\infty^+(b).
\end{aligned}
\tag{5.68}
\]

Using (5.64), we obtain
\[
\limsup_{x\to d^-}
W(x)\int_a^x\frac{dt}{W(t)}
\leq
\mathcal H_\infty^+(b).
\]

Letting \(b\to d^-\) proves (b).

Conversely, for \(a<b<x<d\),
\[
W(x)\int_b^x\frac{dt}{W(t)}
\leq
W(x)\int_a^x\frac{dt}{W(t)}.
\]

Consequently,
\[
\mathcal H_\infty^+(b)
\leq
\sup_{b<x<d}
W(x)\int_a^x\frac{dt}{W(t)}.
\tag{5.69}
\]

Thus (b) implies (a).

To establish the equivalence of (b) and (c), observe that
\[
W(x)\int_a^x\frac{dt}{W(t)}
\leq
\|W\|_{L_\infty(x,d)}
\int_a^x\frac{dt}{W(t)},
\tag{5.70}
\]

where continuity of \(W\) is used at \(x\).

On the other hand,
\[
\begin{aligned}
\|W\|_{L_\infty(x,d)}
\int_a^x\frac{dt}{W(t)}
&=
\sup_{x<y<d}
W(y)\int_a^x\frac{dt}{W(t)}\\
&\leq
\sup_{x<y<d}
W(y)\int_a^y\frac{dt}{W(t)}.
\end{aligned}
\tag{5.71}
\]

The equivalence follows immediately. \(\square\)
\medskip

{\bf Remark 5.9.} If \(W\) extends continuously to an endpoint, there are two possibilities.

If the endpoint value is positive, the corresponding localized Hardy condition holds automatically by Proposition 5.7.

If the endpoint value is zero, Proposition 5.8 shows that the localized condition is equivalent to the fixed-base Hardy condition.

However, continuity of \(W\) on the closed interval, with zero endpoint values permitted, is not by itself sufficient for a Jackson theorem. Deep oscillations near a zero endpoint can still cause the Hardy conditions to fail.

\subsection{Quantitative estimates for the uniform Jackson constants}

Define the optimal uniform Jackson constants by
\[
\mathcal J_{n,\infty}(W)
=
\sup_{\substack{
f\in AC_{\mathrm{loc}}(c,d)\\
0<\|f'W\|_{L_\infty(c,d)}<\infty
}}
\frac{E_n(f)_{W,\infty}}
{\|f'W\|_{L_\infty(c,d)}}.
\tag{5.72}
\]

As in Section 4, the sequence is nonincreasing.

The estimate established in Section 5.3 yields the following quantitative result.
\medskip

{\bf Theorem 5.10.} For every \(c<u<a<v<d\),
\[
\boxed{
\begin{aligned}
\mathcal J_{n,\infty}(W)
\leq
&\max\{
\mathcal H_\infty^-(u),
\mathcal H_\infty^+(v)
\}\\
&+
\frac{C(d-c)\|W\|_{L_\infty(c,d)}}
{nm_{u,v}},
\end{aligned}
}
\tag{5.73}
\]

provided that the localized Hardy quantities on the right-hand side are finite.

In particular,
\[
\boxed{
\begin{aligned}
\mathcal J_{n,\infty}(W)
\leq
\inf_{c<u<a<v<d}
\Bigg\{
&\max\{
\mathcal H_\infty^-(u),
\mathcal H_\infty^+(v)
\}\\
&+
\frac{C(d-c)\|W\|_{L_\infty(c,d)}}
{nm_{u,v}}
\Bigg\}.
\end{aligned}
}
\tag{5.74}
\]

{\bf Proof.} The result follows from (5.26) by taking the supremum over all functions with unit weighted derivative norm. \(\square\)
\medskip

Theorem 5.10 permits explicit estimates whenever the localized Hardy quantities and the interior minimum of the weight can be controlled.
\medskip

{\bf Corollary 5.11.} Suppose that there exist constants \(A,B,\sigma>0\) and \(\beta\geq0\) such that, for all sufficiently small \(\delta>0\),
\[
\max\{
\mathcal H_\infty^-(c+\delta),
\mathcal H_\infty^+(d-\delta)
\}
\leq A\delta^\sigma
\tag{5.75}
\]

and
\[
\min_{c+\delta\leq x\leq d-\delta}W(x)
\geq B\delta^\beta.
\tag{5.76}
\]

Then
\[
\boxed{
\mathcal J_{n,\infty}(W)
=
O\left(n^{-\sigma/(\sigma+\beta)}\right).
}
\tag{5.77}
\]

{\bf Proof.} Taking
\[
u=c+\delta,
\qquad
v=d-\delta
\]

in Theorem 5.10, we obtain
\[
\mathcal J_{n,\infty}(W)
\leq
A\delta^\sigma+
\frac{C(d-c)\|W\|_{L_\infty(c,d)}}
{Bn\delta^\beta}.
\tag{5.78}
\]

Choose
\[
\delta=n^{-1/(\sigma+\beta)}
\tag{5.79}
\]

for all sufficiently large \(n\). Then
\[
\delta^\sigma
=
n^{-\sigma/(\sigma+\beta)}
\]

and
\[
\frac{1}{n\delta^\beta}
=
n^{-\sigma/(\sigma+\beta)}.
\]

Substitution into (5.78) proves (5.77). \(\square\)
\medskip

{\bf Remark 5.12.} The rate in (5.77) is a general sufficient rate obtained by endpoint truncation. It need not be optimal for particular classes of weights.

For classical Jacobi weights, for example, more refined weighted polynomial approximation techniques can yield stronger estimates.

\subsection{Endpoint defects and limiting uniform Jackson constants}

We now establish a quantitative counterpart of Theorem 4.13 for the uniform norm.

Suppose that \(T_a\) is bounded on \(L_\infty(c,d)\), and define
\[
\Lambda_\infty^+
=
\lim_{b\to d^-}\mathcal H_\infty^+(b),
\tag{5.80}
\]

\[
\Lambda_\infty^-
=
\lim_{b\to c^+}\mathcal H_\infty^-(b),
\tag{5.81}
\]

and
\[
\Lambda_\infty
=
\max\{\Lambda_\infty^-,\Lambda_\infty^+\}.
\tag{5.82}
\]

{\bf Theorem 5.13.} Under the preceding assumptions,
\[
\boxed{
\frac12\Lambda_\infty
\leq
\lim_{n\to\infty}\mathcal J_{n,\infty}(W)
\leq
\Lambda_\infty.
}
\tag{5.83}
\]

If, in addition,
\[
\lim_{x\to c^+}W(x)
=
\lim_{x\to d^-}W(x)
=0,
\tag{5.84}
\]

then
\[
\boxed{
\lim_{n\to\infty}\mathcal J_{n,\infty}(W)
=
\Lambda_\infty.
}
\tag{5.85}
\]

{\bf Proof.} We first establish the upper bound.

Fix \(c<u<a<v<d\). By Theorem 5.10,
\[
\begin{aligned}
\mathcal J_{n,\infty}(W)
\leq
&\max\{
\mathcal H_\infty^-(u),
\mathcal H_\infty^+(v)
\}\\
&+
\frac{C(d-c)\|W\|_{L_\infty(c,d)}}
{nm_{u,v}}.
\end{aligned}
\]

Letting \(n\to\infty\) gives
\[
\lim_{n\to\infty}\mathcal J_{n,\infty}(W)
\leq
\max\{
\mathcal H_\infty^-(u),
\mathcal H_\infty^+(v)
\}.
\]

Letting \(u\to c^+\) and \(v\to d^-\), we obtain
\[
\lim_{n\to\infty}\mathcal J_{n,\infty}(W)
\leq\Lambda_\infty.
\tag{5.86}
\]

For the lower bound, suppose that \(\Lambda_\infty^+>0\).

Choose a sequence \(b_j\to d^-\), with \(b_j>a\), and let \(f_j=f_{b_j}\), where \(f_b\) is defined by (5.40). Set
\[
h_j=f_jW.
\tag{5.87}
\]

Then
\[
\|f_j'W\|_{L_\infty(c,d)}=1,
\]

and
\[
\|h_j\|_{L_\infty(c,d)}
=
\mathcal H_\infty^+(b_j)
\longrightarrow\Lambda_\infty^+.
\tag{5.88}
\]

Moreover, \(h_j=0\) on \((c,b_j)\).

Fix \(n\geq1\), and choose \(P_j\in\mathcal P_n\) satisfying
\[
\|h_j-WP_j\|_{L_\infty(c,d)}
\leq
\mathcal J_{n,\infty}(W)+\frac1j.
\tag{5.89}
\]

Since \(T_a\) is bounded,
\[
\|h_j\|_{L_\infty(c,d)}
\leq\|T_a\|_{\infty\to\infty}.
\]

It follows from (5.89) that the sequence \(\{WP_j\}\) is bounded in the finite-dimensional space \(V_n\).

Hence, after passing to a subsequence, we may assume that
\[
WP_j\longrightarrow WP
\quad\text{in }L_\infty(c,d)
\tag{5.90}
\]

for some \(P\in\mathcal P_n\).

For fixed \(j\) and sufficiently large \(k\), \(h_k=0\) on \((c,b_k)\). Therefore,
\[
\|h_j-h_k\|_{L_\infty(c,d)}
\geq
\|h_j\|_{L_\infty(c,b_k)}.
\tag{5.91}
\]

Letting \(k\to\infty\), we obtain
\[
\liminf_{k\to\infty}
\|h_j-h_k\|_{L_\infty(c,d)}
\geq
\|h_j\|_{L_\infty(c,d)}.
\tag{5.92}
\]

On the other hand,
\[
\begin{aligned}
\|h_j-h_k\|_{L_\infty(c,d)}
&\leq
\|h_j-WP_j\|_{L_\infty(c,d)}\\
&\quad+
\|W(P_j-P_k)\|_{L_\infty(c,d)}\\
&\quad+
\|WP_k-h_k\|_{L_\infty(c,d)}.
\end{aligned}
\]

Using (5.89) and (5.90), and letting first \(k\to\infty\) and then \(j\to\infty\), we obtain
\[
\Lambda_\infty^+
\leq
2\mathcal J_{n,\infty}(W).
\tag{5.93}
\]

Reflection yields
\[
\Lambda_\infty^-
\leq
2\mathcal J_{n,\infty}(W).
\tag{5.94}
\]

Consequently,
\[
\mathcal J_{n,\infty}(W)
\geq
\frac12\Lambda_\infty.
\tag{5.95}
\]

Combining this estimate with (5.86) proves (5.83).

Suppose now that (5.84) holds. Since \(\{WP_j\}\) is bounded in \(V_n\), equivalence of norms implies
\[
\sup_j\|P_j\|_{L_\infty[c,d]}<\infty.
\tag{5.96}
\]

Therefore,
\[
\|WP_j\|_{L_\infty(b_j,d)}
\leq
C_n\|W\|_{L_\infty(b_j,d)}
\longrightarrow0.
\tag{5.97}
\]

Since \(h_j\) vanishes outside \((b_j,d)\),
\[
\begin{aligned}
\|h_j-WP_j\|_{L_\infty(c,d)}
&\geq
\|h_j-WP_j\|_{L_\infty(b_j,d)}\\
&\geq
\|h_j\|_{L_\infty(c,d)}
-
\|WP_j\|_{L_\infty(b_j,d)}.
\end{aligned}
\tag{5.98}
\]

Letting \(j\to\infty\) gives
\[
\mathcal J_{n,\infty}(W)
\geq\Lambda_\infty^+.
\tag{5.99}
\]

The analogous argument at the left endpoint yields
\[
\mathcal J_{n,\infty}(W)
\geq\Lambda_\infty^-.
\tag{5.100}
\]

Hence
\[
\mathcal J_{n,\infty}(W)
\geq\Lambda_\infty.
\]

Together with (5.86), this establishes (5.85). \(\square\)

{\bf Remark 5.14.} Theorem 5.13 shows that the limiting optimal uniform Jackson constant is comparable to the maximal endpoint defect.

The additional assumption that \(W\) vanishes at both endpoints eliminates the contribution of fixed-degree weighted polynomials in shrinking endpoint neighborhoods and yields an exact formula.

We do not assert that the factor \(1/2\) in (5.83) is optimal for general bounded weights.

\subsection{Weights bounded above and below}

We record the classical rate for weights equivalent to the constant weight.

{\bf Corollary 5.15.} Suppose that
\[
0<m\leq W(x)\leq M<\infty,
\qquad x\in(c,d).
\tag{5.101}
\]

Then
\[
\boxed{
E_n(f)_{W,\infty}
\leq
C\frac{M}{m}
\frac{d-c}{n}
\|f'W\|_{L_\infty(c,d)}.
}
\tag{5.102}
\]

{\bf Proof.} Since \(W\geq m\),
\[
\|f'\|_{L_\infty(c,d)}
\leq
m^{-1}\|f'W\|_{L_\infty(c,d)}.
\]

Thus \(f\) extends to a Lipschitz continuous function on \([c,d]\).

The classical uniform Jackson theorem gives
\[
\inf_{P\in\mathcal P_n}
\|f-P\|_{L_\infty[c,d]}
\leq
C\frac{d-c}{n}
\|f'\|_{L_\infty(c,d)}.
\]

Multiplication by \(M\) establishes (5.102). \(\square\)

Together with Corollary 4.15, this proves that every weight equivalent to the constant weight admits Jackson inequalities of order \(n^{-1}\), simultaneously for all \(1\leq p\leq\infty\).

\subsection{A unified characterization for all exponents}

We are now in a position to formulate the principal result of the paper in its unified form.

{\bf Theorem 5.16.} Let \(1\leq p\leq\infty\), and let \(q\) denote its conjugate exponent. Suppose that \(W:(c,d)\to(0,\infty)\) is continuous and satisfies
\[
W\in L_p(c,d).
\tag{5.103}
\]

Then the following statements are equivalent:

(a) The weight \(W\) admits an \(L_p\) Jackson theorem; that is, there exists a sequence \(\eta_n>0\), tending to zero, such that
\[
\inf_{P\in\mathcal P_n}
\|(f-P)W\|_{L_p(c,d)}
\leq
\eta_n\|f'W\|_{L_p(c,d)}
\tag{5.104}
\]

for every \(f\in AC_{\mathrm{loc}}(c,d)\) with finite weighted derivative norm.

(b) The localized Hardy quantities satisfy
\[
\boxed{
\lim_{b\to d^-}
\sup_{b<x<d}
\|W\|_{L_p(x,d)}
\|W^{-1}\|_{L_q(b,x)}
=0
}
\tag{5.105}
\]

and
\[
\boxed{
\lim_{b\to c^+}
\sup_{c<x<b}
\|W\|_{L_p(c,x)}
\|W^{-1}\|_{L_q(x,b)}
=0.
}
\tag{5.106}
\]

(c) For some, and hence every, \(a\in(c,d)\), the weighted integration operator
\[
(T_ag)(x)
=
W(x)\int_a^x\frac{g(t)}{W(t)}\,dt
\tag{5.107}
\]

is compact on \(L_p(c,d)\).

(d) The normalized weighted Sobolev embedding
\[
W_{p,a}^{1}(W)
\hookrightarrow L_p(W;I)
\tag{5.108}
\]

is compact.

(e) The normalized weighted Sobolev class
\[
\mathcal K_{p,a}
=
\left\{
fW:
f\in AC_{\mathrm{loc}}(c,d),\
f(a)=0,\
\|f'W\|_{L_p(c,d)}\leq1
\right\}
\tag{5.109}
\]

is relatively compact in \(L_p(c,d)\).

(f) The optimal Jackson constants satisfy
\[
\lim_{n\to\infty}\mathcal J_{n,p}(W)=0.
\tag{5.110}
\]

(g) The constant-extension operators satisfy
\[
\lim_{\substack{u\to c^+\\v\to d^-}}
\sup_{f\in\mathcal B_{p,a}}
\|(f-S_{u,v}f)W\|_{L_p(c,d)}
=0.
\tag{5.111}
\]

{\bf Proof.}  For \(1\leq p<\infty\), the equivalence of conditions (a), (b), (c) and (e) follows from Theorem 4.3.

For \(p=\infty\), the corresponding equivalence follows from Theorem 5.1.

The equivalence of conditions (c) and (d) follows from Corollary 3.13.

The equivalence of conditions (a) and (f) follows from the definition of the optimal Jackson constants. If the limit in (5.110) is zero, then the constants are finite for at least one degree. The fixed-degree boundedness argument of Lemma 4.4, or its uniform-norm counterpart in Section 5.4, shows that they are finite for every degree. One may therefore take
\[
\eta_n=\mathcal J_{n,p}(W)+\frac1n.
\]

Finally, by Lemma 3.6,
\[
\begin{aligned}
\max\{
\mathcal H_p^-(u),
\mathcal H_p^+(v)
\}
&\leq
\sup_{f\in\mathcal B_{p,a}}
\|(f-S_{u,v}f)W\|_{L_p(c,d)}\\
&\leq
K_p\max\{
\mathcal H_p^-(u),
\mathcal H_p^+(v)
\}.
\end{aligned}
\tag{5.112}
\]

The same bounds are understood in the extended sense when the Hardy quantities are infinite. Hence conditions (b) and (g) are equivalent.

This completes the proof. \(\square\)

Theorem 5.16 completes the proof of Theorem 1.1.

\subsection{A summary of the endpoint characterizations}

For convenience, we collect the necessary and sufficient right-endpoint conditions for the different ranges of \(p\). The corresponding left-endpoint conditions are obtained by reflection.
\medskip

Necessary and sufficient endpoint conditions for weighted Jackson inequalities.
\begin{itemize}
\item Exponent:	Right-endpoint condition
\item \(p=1\):	\(\displaystyle\lim_{x\to d^-}\frac{\int_x^dW(t)\,dt}{W(x)}=0\)
\item \(1<p<\infty\):	\(\displaystyle\lim_{x\to d^-}\left(\int_x^dW(t)^pdt\right)^{1/p}\left(\int_a^xW(t)^{-q}dt\right)^{1/q}=0\)
\item \(p=\infty\):	\(\displaystyle\lim_{b\to d^-}\sup_{b<x<d}W(x)\int_b^x\frac{dt}{W(t)}=0\)
\item \(p=\infty\),: \(W(x)\to0\) as \(x\to d^-\)	\(\displaystyle\lim_{x\to d^-}W(x)\int_a^x\frac{dt}{W(t)}=0\)
\item The standing assumption in each case is \(W\in L_p(c,d)\): Both endpoint conditions must hold.
\end{itemize}

These characterizations illustrate the distinction between the integral norms and the uniform norm. For finite \(p\), the integrability of the weight allows the use of fixed-base Hardy quantities. For \(p=\infty\), localization is generally essential.
\subsection{Concluding observations}

The results of Sections 4 and 5 establish a complete characterization of continuous positive weights satisfying \(W\in L_p(c,d)\) that admit \(L_p\) Jackson theorems on a finite interval.

The principal equivalence may be summarized as
\[
\boxed{
\begin{gathered}
L_p\text{ Jackson inequality}\\[2mm]
\Updownarrow\\[2mm]
\text{Vanishing localized Hardy quantities}\\[2mm]
\Updownarrow\\[2mm]
\text{Compact weighted integration operator}\\[2mm]
\Updownarrow\\[2mm]
\text{Compact weighted Sobolev embedding}.
\end{gathered}
}
\tag{5.113}
\]

This equivalence holds throughout the entire range \(1\leq p\leq\infty\).

The localized Hardy formulation provides a common framework for all exponents and resolves the difficulty associated with the failure of absolute continuity of the uniform norm.

In addition, the quantitative estimates obtained in Sections 4 and 5 show that the localized Hardy quantities control both the existence of vanishing Jackson constants and their limiting behavior when compactness fails.

In the next section, we shall apply these characterizations to several important classes of weights, including Jacobi weights, logarithmically modified Jacobi weights, exponentially vanishing weights and weights satisfying suitable monotonicity or comparability conditions near the endpoints.

\medskip

\section{Applications to classical and nonclassical weights}

\cite{BGT,DT,F,LL,Lub3,Sz}. In this section, we apply the characterization established in Theorem 5.16 to several important classes of weights on finite intervals. Our examples include Jacobi weights, logarithmically modified Jacobi weights, exponentially vanishing weights and weights satisfying suitable monotonicity or comparability conditions near the endpoints.

In addition to establishing the existence of weighted Jackson theorems, we obtain quantitative estimates for the localized Hardy quantities and, in several cases, explicit rates of decay for the optimal Jackson constants.

Throughout, let
\[
I=(c,d),\qquad -\infty<c<d<\infty,
\]

and let \(1\leq p\leq\infty\), with conjugate exponent \(q\). We retain the standing assumptions that \(W:I\to(0,\infty)\) is continuous and
\[
W\in L_p(c,d).
\tag{6.1}
\]

Recall that \(W\) admits an \(L_p\) Jackson theorem if and only if
\[
\lim_{b\to c^+}\mathcal H_p^-(b)=0,
\qquad
\lim_{b\to d^-}\mathcal H_p^+(b)=0.
\tag{6.2}
\]

Since these conditions are local at the endpoints, it is often sufficient to study the asymptotic behavior of \(W\) separately near \(c\) and \(d\).

We use the notation
\[
A(x)\asymp B(x)
\]

to indicate that there exist positive constants \(C_1,C_2\), independent of the relevant limiting variable, such that
\[
C_1B(x)\leq A(x)\leq C_2B(x).
\]

\subsection{Jacobi weights}
We first consider the classical Jacobi weights
\[
W_{\alpha,\beta}(x)
=
(x-c)^\alpha(d-x)^\beta,
\qquad c<x<d,
\tag{6.3}
\]

where \(\alpha,\beta\in\mathbb R\).

Notice that, under our convention, the weight multiplies the function before taking its \(L_p\) norm. Thus the corresponding measure for finite \(p\) is
\[
W_{\alpha,\beta}(x)^p\,dx.
\]

The integrability conditions are therefore
\[
\alpha>-\frac1p,
\qquad
\beta>-\frac1p,
\qquad 1\leq p<\infty,
\tag{6.4}
\]

and
\[
\alpha\geq0,\qquad\beta\geq0,
\qquad p=\infty.
\tag{6.5}
\]

{\bf Theorem 6.1.} Let \(1\leq p\leq\infty\). Every Jacobi weight \(W_{\alpha,\beta}\) satisfying the corresponding integrability conditions (6.4) or (6.5) admits an \(L_p\) Jackson theorem.

Moreover, as \(\delta\to0^+\),
\[
\boxed{
\mathcal H_p^-(c+\delta)
\asymp\delta,
\qquad
\mathcal H_p^+(d-\delta)
\asymp\delta.
}
\tag{6.6}
\]

{\bf Proof.} We establish the assertion at the right endpoint. The left-endpoint assertion follows by reflection.

For \(x\) sufficiently close to \(d\),
\[
W_{\alpha,\beta}(x)\asymp(d-x)^\beta,
\tag{6.7}
\]

because the factor \((x-c)^\alpha\) is bounded above and below by positive constants near \(d\).

By Proposition 2.15, it suffices to consider the model weight
\[
W(x)=(d-x)^\beta.
\]

Set
\[
b=d-\delta,\qquad x=d-s,
\qquad 0<s<\delta.
\]

Suppose first that \(1<p<\infty\). Then
\[
\begin{aligned}
\|W\|_{L_p(x,d)}
&=
\left(\int_0^s t^{\beta p}\,dt\right)^{1/p}\\
&=
\frac{s^{\beta+1/p}}
{(\beta p+1)^{1/p}},
\end{aligned}
\tag{6.8}
\]

while
\[
\|W^{-1}\|_{L_q(b,x)}
=
\left(\int_s^\delta t^{-\beta q}\,dt\right)^{1/q}.
\tag{6.9}
\]

Consequently,
\[
\begin{aligned}
\mathcal H_p^+(d-\delta)
=
\frac{1}{(\beta p+1)^{1/p}}
\sup_{0<s<\delta}
s^{\beta+1/p}
\left(\int_s^\delta t^{-\beta q}\,dt\right)^{1/q}.
\end{aligned}
\tag{6.10}
\]

Making the substitutions \(s=\delta z\) and \(t=\delta y\), and using \(1/p+1/q=1\), gives
\[
\mathcal H_p^+(d-\delta)
=
\delta C_{p,\beta},
\tag{6.11}
\]

where
\[
C_{p,\beta}
=
\frac{1}{(\beta p+1)^{1/p}}
\sup_{0<z<1}
z^{\beta+1/p}
\left(\int_z^1 y^{-\beta q}\,dy\right)^{1/q}.
\tag{6.12}
\]

We verify that \(0<C_{p,\beta}<\infty\).

If \(\beta q<1\), the integral in (6.12) remains bounded as \(z\to0^+\), and the condition \(\beta+1/p>0\) implies that the expression tends to zero.

If \(\beta q=1\), the expression is
\[
z\left(\log\frac1z\right)^{1/q},
\]

which again tends to zero.

If \(\beta q>1\), then
\[
\left(\int_z^1y^{-\beta q}\,dy\right)^{1/q}
\asymp z^{1/q-\beta},
\]

so the expression in (6.12) is comparable to \(z\).

Thus \(C_{p,\beta}\) is finite and strictly positive.

For \(p=1\), Proposition 2.7 yields
\[
\begin{aligned}
\mathcal H_1^+(d-\delta)
&=
\sup_{0<s<\delta}
s^{-\beta}\int_0^s t^\beta\,dt\\
&=
\sup_{0<s<\delta}\frac{s}{\beta+1}\\
&=
\frac{\delta}{\beta+1},
\end{aligned}
\tag{6.13}
\]

provided \(\beta>-1\).

Finally, for \(p=\infty\), we have \(\beta\geq0\), and
\[
\begin{aligned}
\mathcal H_\infty^+(d-\delta)
&=
\sup_{0<s<\delta}
s^\beta\int_s^\delta t^{-\beta}\,dt\\
&=
\delta\sup_{0<z<1}
z^\beta\int_z^1 y^{-\beta}\,dy.
\end{aligned}
\tag{6.14}
\]

The last supremum is finite and strictly positive. Indeed, since \(\beta\geq0\),
\[
z^\beta\int_z^1y^{-\beta}\,dy
\leq1-z\leq1.
\]

This proves (6.6) for all \(1\leq p\leq\infty\). The conclusion now follows from Theorem 5.16. \(\square\)

\subsubsection{Fixed-base Hardy asymptotics}

Although the localized Hardy quantities have linear decay for Jacobi weights, the fixed-base quantities may exhibit different asymptotic behavior.

{\bf Proposition 6.2.} Let \(1<p<\infty\), and suppose that \(W=W_{\alpha,\beta}\) satisfies (6.4). Fix \(a\in(c,d)\), and set \(s=d-x\). Then, as \(s\to0^+\),
\[
\boxed{
H_{p,a}^+(d-s)
\asymp
\begin{cases}
s^{\beta+1/p},
&\beta<1/q,\\[2mm]
s\left(\log\frac1s\right)^{1/q},
&\beta=1/q,\\[2mm]
s,
&\beta>1/q.
\end{cases}
}
\tag{6.15}
\]

For \(p=1\),
\[
\boxed{
H_{1,a}^+(d-s)
\asymp
\begin{cases}
s^{\beta+1},&-1<\beta\leq0,\\[2mm]
s,&\beta>0.
\end{cases}
}
\tag{6.16}
\]

{\bf Proof.} By (6.7),
\[
\|W\|_{L_p(d-s,d)}
\asymp s^{\beta+1/p}.
\tag{6.17}
\]

For \(1<p<\infty\), the reciprocal norm satisfies
\[
\|W^{-1}\|_{L_q(a,d-s)}
\asymp
\begin{cases}
1,&\beta q<1,\\[2mm]
\left(\log\frac1s\right)^{1/q},
&\beta q=1,\\[2mm]
s^{1/q-\beta},
&\beta q>1.
\end{cases}
\tag{6.18}
\]

Multiplying (6.17) and (6.18) proves (6.15).

For \(p=1\),
\[
\|W^{-1}\|_{L_\infty(a,d-s)}
\asymp
\begin{cases}
1,&\beta\leq0,\\
s^{-\beta},&\beta>0.
\end{cases}
\]

Together with
\[
\|W\|_{L_1(d-s,d)}
\asymp s^{\beta+1},
\]

this establishes (6.16). \(\square\)
\medskip

{\bf Remark 6.3.} Proposition 6.2 illustrates a significant advantage of the localized formulation. The localized Hardy quantities decay linearly for every integrable Jacobi weight, whereas the fixed-base quantities may decay at a slower algebraic or logarithmically modified rate.

\subsection{Quantitative Jackson estimates for Jacobi weights}

We next apply the quantitative estimates of Sections 4 and 5.

For a real number \(t\), write
\[
t_+=\max\{t,0\},
\]

and set
\[
\kappa=\max\{\alpha_+,\beta_+\}.
\tag{6.19}
\]

For sufficiently small \(\delta>0\),
\[
\min_{c+\delta\leq x\leq d-\delta}
W_{\alpha,\beta}(x)
\asymp\delta^\kappa.
\tag{6.20}
\]

Indeed, on the left half of the interval the factor \((d-x)^\beta\) is bounded above and below by positive constants, and on the right half the same is true of \((x-c)^\alpha\).
\medskip

{\bf Theorem 6.4.} Let \(W=W_{\alpha,\beta}\) satisfy the appropriate integrability conditions.

If \(1<p<\infty\), then
\[
\boxed{
\mathcal J_{n,p}(W)
=
O\left(
n^{-1/[q(1+\kappa)]}
\right).
}
\tag{6.21}
\]

If \(p=\infty\), then
\[
\boxed{
\mathcal J_{n,\infty}(W)
=
O\left(n^{-1/(1+\kappa)}\right).
}
\tag{6.22}
\]

{\bf Proof.} By Theorem 6.1,
\[
\max\{
\mathcal H_p^-(c+\delta),
\mathcal H_p^+(d-\delta)
\}
\leq C\delta.
\tag{6.23}
\]

For \(1<p<\infty\), Theorem 4.7 and (6.20) therefore imply
\[
\mathcal J_{n,p}(W)
\leq
C\left(
\delta+\frac{1}{n^{1/q}\delta^\kappa}
\right).
\tag{6.24}
\]

Taking
\[
\delta=n^{-1/[q(1+\kappa)]}
\]

establishes (6.21).

For \(p=\infty\), Theorem 5.10 gives
\[
\mathcal J_{n,\infty}(W)
\leq
C\left(
\delta+\frac{1}{n\delta^\kappa}
\right).
\tag{6.25}
\]

Choosing
\[
\delta=n^{-1/(1+\kappa)}
\]

proves (6.22). \(\square\)

The case \(p=1\) can also be quantified.
\medskip

{\bf Proposition 6.5.} Suppose that \(\alpha,\beta>-1\), and let
\[
\rho=\max\{(-\alpha)_+,(-\beta)_+\}.
\tag{6.26}
\]

Then \(0\leq\rho<1\), and
\[
\boxed{
\mathcal J_{n,1}(W_{\alpha,\beta})
=
O\left(
n^{-(1-\rho)/(1+\kappa)}
\right).
}
\tag{6.27}
\]

{\bf Proof.} Suppose first that \(\rho>0\). Near a singular endpoint, the weight is comparable to a power \(s^{-r}\), with \(0<r\leq\rho\).

Consequently, for sufficiently large \(M\),
\[
R_W(M)
=
\int_{\{W>M\}}W(x)\,dx
\leq
C M^{-(1-\rho)/\rho}.
\tag{6.28}
\]

By Theorem 4.10, together with (6.20) and (6.23),
\[
\mathcal J_{n,1}(W)
\leq
C\left[
\delta+
\delta^{-\kappa}
\left(
\frac{M}{n}
+
M^{-(1-\rho)/\rho}
\right)
\right].
\tag{6.29}
\]

Choose \(M=n^\rho\). Then
\[
\frac{M}{n}
=
M^{-(1-\rho)/\rho}
=
n^{-(1-\rho)}.
\]

Thus
\[
\mathcal J_{n,1}(W)
\leq
C\left[
\delta+
\delta^{-\kappa}n^{-(1-\rho)}
\right].
\]

Taking
\[
\delta=n^{-(1-\rho)/(1+\kappa)}
\]

establishes (6.27).

If \(\rho=0\), the weight is bounded. We may therefore choose a fixed \(M\geq\|W\|_\infty\), so that \(R_W(M)=0\). The same argument gives (6.27) with \(\rho=0\). \(\square\)
\medskip

{\bf Remark 6.6. } The estimates in Theorem 6.4 and Proposition 6.5 are consequences of our general truncation method. They are not asserted to be optimal Jackson rates for Jacobi weights. More specialized weighted polynomial approximation methods may yield substantially stronger estimates.

\subsection{Logarithmically modified Jacobi weights}

We next consider weights of the form
\[
\begin{aligned}
W_{\alpha,\beta;\gamma,\nu}(x)
={}&(x-c)^\alpha(d-x)^\beta\\
&\times
\left(\log\frac{e(d-c)}{x-c}\right)^\gamma
\left(\log\frac{e(d-c)}{d-x}\right)^\nu,
\end{aligned}
\tag{6.30}
\]

where \(\alpha,\beta,\gamma,\nu\in\mathbb R\).

Such weights include logarithmic perturbations of classical Jacobi weights and integrable singularities at the critical power exponents.

For convenience, set
\[
L(s)=\log\frac{e(d-c)}{s},
\qquad 0<s<d-c.
\tag{6.31}
\]

Near the right endpoint,
\[
W_{\alpha,\beta;\gamma,\nu}(d-s)
\asymp s^\beta L(s)^\nu.
\tag{6.32}
\]

Similarly, near the left endpoint,
\[
W_{\alpha,\beta;\gamma,\nu}(c+s)
\asymp s^\alpha L(s)^\gamma.
\tag{6.33}
\]

We begin with the integrability conditions.

{\bf Lemma 6.7.} Let \(1\leq p<\infty\). The function
\[
w(s)=s^\beta L(s)^\nu
\]

belongs to \(L_p(0,\delta)\) if and only if either
\[
\beta>-\frac1p,
\tag{6.34}
\]

or
\[
\beta=-\frac1p
\quad\text{and}\quad
\nu<-\frac1p.
\tag{6.35}
\]

For \(p=\infty\), the function \(w\) is bounded near zero if and only if either
\[
\beta>0,
\tag{6.36}
\]

or
\[
\beta=0,\qquad \nu\leq0.
\tag{6.37}
\]

{\bf Proof.} For finite \(p\), the question reduces to convergence of
\[
\int_0^\delta s^{\beta p}L(s)^{\nu p}\,ds.
\tag{6.38}
\]

If \(\beta p>-1\), this integral converges for every \(\nu\). If \(\beta p<-1\), it diverges for every \(\nu\).

When \(\beta p=-1\), the substitution \(t=L(s)\) reduces (6.38) to
\[
\int_{L(\delta)}^\infty t^{\nu p}\,dt,
\]

which converges if and only if \(\nu p<-1\).

The assertion for \(p=\infty\) follows from the fact that a positive power of \(s\) dominates every logarithmic power as \(s\to0^+\). \(\square\)

We now establish admissibility throughout the integrable range.
\medskip

{\bf Theorem 6.8.} Let \(1\leq p\leq\infty\). Every logarithmically modified Jacobi weight (6.30) belonging to \(L_p(c,d)\) admits an \(L_p\) Jackson theorem.

More precisely, at the right endpoint, if \(1\leq p<\infty\) and
\[
\beta>-\frac1p,
\]

then
\[
\boxed{
\mathcal H_p^+(d-\delta)\asymp\delta.
}
\tag{6.39}
\]

At the critical integrability exponent
\[
\beta=-\frac1p,
\qquad
\nu<-\frac1p,
\]

we have
\[
\boxed{
\mathcal H_p^+(d-\delta)
\asymp
\delta L(\delta)^{1/p}.
}
\tag{6.40}
\]

For \(p=\infty\), under the boundedness conditions (6.36)–(6.37),
\[
\boxed{
\mathcal H_\infty^+(d-\delta)\asymp\delta.
}
\tag{6.41}
\]

Analogous assertions hold at the left endpoint.

{\bf Proof.} By local comparability, it suffices to consider
\[
w(s)=s^\beta L(s)^\nu.
\]

We shall use the standard asymptotic integral formula
\[
\int_0^s t^\lambda L(t)^\mu\,dt
\asymp
s^{\lambda+1}L(s)^\mu,
\qquad \lambda>-1,
\tag{6.42}
\]

valid as \(s\to0^+\). This follows, for example, by l'Hôpital's rule.
Case 1: \(1<p<\infty\) and \(\beta>-1/p\)
By (6.42),
\[
\left(\int_0^s w(t)^p\,dt\right)^{1/p}
\asymp
s^{\beta+1/p}L(s)^\nu.
\tag{6.43}
\]

For every \(\varepsilon>0\), there exists a constant \(C_\varepsilon\) such that, whenever \(0<s\leq t\leq\delta\) and \(\delta\) is sufficiently small,
\[
\frac{L(s)^\nu}{L(t)^\nu}
\leq
C_\varepsilon\left(\frac ts\right)^\varepsilon.
\tag{6.44}
\]

Choose
\[
0<\varepsilon<\beta+\frac1p.
\]

Combining (6.43) and (6.44), we obtain
\[
\begin{aligned}
&\left(\int_0^s w(t)^p\,dt\right)^{1/p}
\left(\int_s^\delta w(t)^{-q}\,dt\right)^{1/q}\\
&\qquad\leq
C s^{\beta-\varepsilon+1/p}
\left(\int_s^\delta
t^{-(\beta-\varepsilon)q}\,dt
\right)^{1/q}.
\end{aligned}
\tag{6.45}
\]

Since \(\beta-\varepsilon>-1/p\), the right-hand side is bounded by \(C\delta\), by the power-weight calculation in Theorem 6.1.

For the reverse estimate, choose \(s=\delta/2\). On \([\delta/2,\delta]\), the logarithmic factors are uniformly comparable to \(L(\delta)\). Substitution into the defining Hardy product yields a lower bound \(C\delta\).

This proves (6.39) for \(1<p<\infty\).
Case 2: \(p=1\) and \(\beta>-1\)
By Proposition 2.7 and (6.42),
\[
\begin{aligned}
\mathcal H_1^+(d-\delta)
&=
\sup_{0<s<\delta}
\frac{\int_0^s w(t)\,dt}{w(s)}\\
&\asymp
\sup_{0<s<\delta}s\\
&=\delta.
\end{aligned}
\tag{6.46}
\]

Case 3: Critical integrability, \(1<p<\infty\)
Suppose that
\[
\beta=-\frac1p,
\qquad
\nu<-\frac1p.
\]

Then
\[
\int_0^s w(t)^p\,dt
=
\int_0^s t^{-1}L(t)^{\nu p}\,dt
=
\frac{L(s)^{\nu p+1}}{-\nu p-1}.
\tag{6.47}
\]

Hence
\[
\left(\int_0^s w(t)^p\,dt\right)^{1/p}
\asymp L(s)^{\nu+1/p}.
\tag{6.48}
\]

Furthermore,
\[
w(t)^{-q}
=
t^{q/p}L(t)^{-\nu q}.
\]

Using (6.42),
\[
\begin{aligned}
\left(\int_s^\delta w(t)^{-q}\,dt\right)^{1/q}
&\leq
\left(\int_0^\delta
t^{q/p}L(t)^{-\nu q}\,dt
\right)^{1/q}\\
&\leq
C\delta L(\delta)^{-\nu}.
\end{aligned}
\tag{6.49}
\]

Since \(\nu+1/p<0\) and \(L(s)\geq L(\delta)\),
\[
L(s)^{\nu+1/p}
\leq
L(\delta)^{\nu+1/p}.
\]

Multiplying (6.48) and (6.49), we obtain
\[
\mathcal H_p^+(d-\delta)
\leq
C\delta L(\delta)^{1/p}.
\tag{6.50}
\]

Choosing \(s=\delta/2\) gives the corresponding lower bound.
Case 4: Critical integrability, \(p=1\)
Suppose that \(\beta=-1\) and \(\nu<-1\). Then
\[
\int_0^s t^{-1}L(t)^\nu\,dt
=
\frac{L(s)^{\nu+1}}{-\nu-1}.
\]

Consequently,
\[
\frac{\int_0^s w(t)\,dt}{w(s)}
=
\frac{sL(s)}{-\nu-1}.
\tag{6.51}
\]

Taking the supremum over \(0<s<\delta\) proves (6.40) when \(p=1\).
Case 5: \(p=\infty\)
Under the boundedness conditions of Lemma 6.7, the model weight \(w(s)\) is nondecreasing as a function of \(s\) for sufficiently small \(s\). Indeed,
\[
\frac{w'(s)}{w(s)}
=
\frac1s\left(\beta-\frac{\nu}{L(s)}\right).
\tag{6.52}
\]

It follows that
\[
w(s)\int_s^\delta\frac{dt}{w(t)}
\leq\delta-s.
\]

Therefore,
\[
\mathcal H_\infty^+(d-\delta)\leq\delta.
\]

Taking \(s=\delta/2\) and using comparability on \([\delta/2,\delta]\) gives the reverse bound.

In all cases, the localized Hardy quantity tends to zero. Reflection establishes the corresponding assertion at the left endpoint, and Theorem 5.16 completes the proof. \(\square\)
\medskip

{\bf Remark 6.9.} The critical logarithmic case is of particular interest. The weight
\[
W(x)
=
(d-x)^{-1/p}
\left(\log\frac{e(d-c)}{d-x}\right)^\nu,
\qquad \nu<-\frac1p,
\tag{6.53}
\]

has an integrable endpoint singularity that lies precisely at the critical power exponent.

Nevertheless, its localized Hardy quantity tends to zero at the rate
\[
\delta\left(\log\frac{e(d-c)}{\delta}\right)^{1/p}.
\]

Thus the existence of a Jackson theorem is not restricted to weights whose endpoint singularities lie strictly below the critical power threshold.

\subsection{Exponentially vanishing weights}

We now consider weights that vanish more rapidly than any power at one or both endpoints.

Let
\[
W(x)
=
\exp\left(
-\frac{A}{(x-c)^\gamma}
-\frac{B}{(d-x)^\delta}
\right),
\tag{6.54}
\]

where
\[
A,B,\gamma,\delta>0.
\]

Such weights are bounded and belong to \(L_p(c,d)\) for every \(1\leq p\leq\infty\).
\medskip

{\bf Theorem 6.10.} Every weight of the form (6.54) admits an \(L_p\) Jackson theorem simultaneously for all \(1\leq p\leq\infty\).

Moreover, as \(h\to0^+\),
\[
\boxed{
\mathcal H_p^-(c+h)\asymp h^{\gamma+1}
}
\tag{6.55}
\]

and
\[
\boxed{
\mathcal H_p^+(d-h)\asymp h^{\delta+1}.
}
\tag{6.56}
\]

{\bf Proof.} We establish the right-endpoint assertion.

Near \(d\), the factor
\[
\exp\left(-\frac{A}{(x-c)^\gamma}\right)
\]

is bounded above and below by positive constants. By Proposition 2.15, it therefore suffices to consider
\[
w(s)=\exp(-Bs^{-\delta}),
\qquad s=d-x.
\tag{6.57}
\]

Suppose first that \(1<p<\infty\).

The standard endpoint Laplace estimates give
\[
\int_0^s
e^{-pBt^{-\delta}}\,dt
\asymp
s^{\delta+1}e^{-pBs^{-\delta}},
\tag{6.58}
\]

and
\[
\int_s^{s_0}
e^{qBt^{-\delta}}\,dt
\asymp
s^{\delta+1}e^{qBs^{-\delta}},
\tag{6.59}
\]

as \(s\to0^+\), where \(s_0>0\) is fixed and sufficiently small.

Both estimates follow by l'Hôpital's rule, or by the substitution \(u=t^{-\delta}\).

Consequently, for \(0<s<h<s_0\),
\[
\left(\int_0^s w(t)^p\,dt\right)^{1/p}
\leq
C s^{(\delta+1)/p}e^{-Bs^{-\delta}},
\tag{6.60}
\]

and
\[
\left(\int_s^h w(t)^{-q}\,dt\right)^{1/q}
\leq
C s^{(\delta+1)/q}e^{Bs^{-\delta}}.
\tag{6.61}
\]

Multiplication gives
\[
\left(\int_0^s w(t)^p\,dt\right)^{1/p}
\left(\int_s^h w(t)^{-q}\,dt\right)^{1/q}
\leq
Cs^{\delta+1}
\leq Ch^{\delta+1}.
\tag{6.62}
\]

For the reverse estimate, take \(s=h/2\). Integrating over an interval of length comparable to \(s^{\delta+1}\) immediately to the right of \(s\) gives
\[
\int_s^h e^{qBt^{-\delta}}\,dt
\geq
C s^{\delta+1}e^{qBs^{-\delta}}.
\tag{6.63}
\]

Together with (6.58), this proves (6.56) for \(1<p<\infty\).

For \(p=1\), Proposition 2.7 and (6.58) yield
\[
\begin{aligned}
\mathcal H_1^+(d-h)
&=
\sup_{0<s<h}
e^{Bs^{-\delta}}
\int_0^s e^{-Bt^{-\delta}}\,dt\\
&\asymp
\sup_{0<s<h}s^{\delta+1}\\
&=h^{\delta+1}.
\end{aligned}
\tag{6.64}
\]

For \(p=\infty\),
\[
\mathcal H_\infty^+(d-h)
=
\sup_{0<s<h}
e^{-Bs^{-\delta}}
\int_s^h e^{Bt^{-\delta}}\,dt.
\tag{6.65}
\]

The same upper and lower estimates used in (6.59) and (6.63) give
\[
\mathcal H_\infty^+(d-h)
\asymp h^{\delta+1}.
\]

Reflection proves (6.55). Since both localized Hardy quantities vanish, the result follows from Theorem 5.16. \(\square\)

{\bf Remark 6.11.} Theorem 6.10 shows that rapid vanishing of the weight does not obstruct weighted Jackson approximation.

In fact, the localized Hardy quantities for exponentially vanishing weights decay faster than those for power weights. This reflects the strong suppression of weighted endpoint variations.

However, the rapid decrease of the interior minimum of the weight creates a different difficulty when deriving quantitative polynomial approximation rates.
6.5. Quantitative estimates for exponentially vanishing weights
Set
\[
r=\max\{\gamma,\delta\},
\qquad
\sigma=1+\min\{\gamma,\delta\}.
\tag{6.66}
\]

By Theorem 6.10,
\[
\max\{
\mathcal H_p^-(c+h),
\mathcal H_p^+(d-h)
\}
\leq Ch^\sigma.
\tag{6.67}
\]

Furthermore,
\[
\begin{aligned}
m_h
&:=
\min_{c+h\leq x\leq d-h}W(x)\\
&\geq
\exp(-Ah^{-\gamma}-Bh^{-\delta})\\
&\geq
\exp(-C_0h^{-r}),
\end{aligned}
\tag{6.68}
\]

for sufficiently small \(h>0\).
\medskip

{\bf Theorem 6.12.} Let \(W\) be given by (6.54). Then, for every \(1\leq p\leq\infty\),
\[
\boxed{
\mathcal J_{n,p}(W)
=
O\left(
(\log n)^{-\sigma/r}
\right),
}
\tag{6.69}
\]

where \(r,\sigma\) are defined in (6.66).
\medskip

{\bf Proof.} Suppose first that \(1<p<\infty\). By Theorem 4.7,
\[
\mathcal J_{n,p}(W)
\leq
C\left[
h^\sigma+
n^{-1/q}e^{C_0h^{-r}}
\right].
\tag{6.70}
\]

Choose
\[
h=
\left(\frac{2qC_0}{\log n}\right)^{1/r}.
\tag{6.71}
\]

Then
\[
C_0h^{-r}=\frac{\log n}{2q},
\]

and therefore
\[
n^{-1/q}e^{C_0h^{-r}}
=
n^{-1/(2q)}.
\]

It follows that
\[
\mathcal J_{n,p}(W)
\leq
C\left[
(\log n)^{-\sigma/r}
+n^{-1/(2q)}
\right],
\]

which proves (6.69).

For \(p=\infty\), Theorem 5.10 gives the same argument with \(1/q=1\).

For \(p=1\), since \(W\) is bounded, we may take \(M=\|W\|_\infty\) in Theorem 4.10, so that \(R_W(M)=0\). The resulting estimate is
\[
\mathcal J_{n,1}(W)
\leq
C\left[
h^\sigma+
n^{-1}e^{C_0h^{-r}}
\right].
\]

The same choice of \(h\), with \(q\) replaced by \(1\), completes the proof. \(\square\)

The preceding rate can be improved by allowing different truncation lengths at the two endpoints.
\medskip

{\bf Corollary 6.13.} Under the hypotheses of Theorem 6.12,
\[
\boxed{
\mathcal J_{n,p}(W)
=
O\left(
(\log n)^{-(1+1/r)}
\right),
\qquad 1\leq p\leq\infty,
}
\tag{6.72}
\]

where \(r=\max\{\gamma,\delta\}\).
\medskip

{\bf Proof.} Choose
\[
u=c+h_-,
\qquad
v=d-h_+,
\]

where
\[
h_-=\left(\frac{C_-}{\log n}\right)^{1/\gamma},
\qquad
h_+=\left(\frac{C_+}{\log n}\right)^{1/\delta}.
\tag{6.73}
\]

By Theorem 6.10,
\[
\mathcal H_p^-(u)
\leq
C(\log n)^{-(1+1/\gamma)}
\tag{6.74}
\]

and
\[
\mathcal H_p^+(v)
\leq
C(\log n)^{-(1+1/\delta)}.
\tag{6.75}
\]

Moreover,
\[
m_{u,v}^{-1}
\leq
\exp(Ah_-^{-\gamma}+Bh_+^{-\delta})
=
n^{A/C_-+B/C_+}.
\tag{6.76}
\]

For \(1<p<\infty\), choose \(C_-,C_+\) sufficiently large that
\[
\frac{A}{C_-}+\frac{B}{C_+}
<
\frac{1}{2q}.
\]

The interior approximation term in Theorem 4.7 is then \(O(n^{-1/(2q)})\).

For \(p=1\) and \(p=\infty\), choose the constants so that the corresponding sum is less than \(1/2\), and apply Theorems 4.10 and 5.10.

The slower of the two endpoint rates in (6.74) and (6.75) is
\[
(\log n)^{-(1+1/r)}.
\]

This proves (6.72). \(\square\)

{\bf Remark 6.14.} Corollary 6.13 illustrates the advantage of treating the two endpoints independently. The resulting estimate is stronger than (6.69) when \(\gamma\neq\delta\).

Neither estimate is asserted to be the optimal rate for exponentially vanishing weights.

\subsection{Regularly varying weights}

The preceding power and logarithmic examples suggest a more general formulation in terms of regularly varying functions.

A positive function \(L_0\) is said to be slowly varying at zero if
\[
\lim_{s\to0^+}
\frac{L_0(\lambda s)}{L_0(s)}
=1
\tag{6.77}
\]

for every \(\lambda>0\).

A function \(w\) is regularly varying at zero with index \(\beta\) if
\[
w(s)=s^\beta L_0(s),
\tag{6.78}
\]

where \(L_0\) is slowly varying at zero.
\medskip

{\bf Theorem 6.15.} Suppose that, near the right endpoint \(d\),
\[
W(d-s)\asymp s^\beta L_0(s),
\tag{6.79}
\]

where \(L_0\) is positive, continuous and slowly varying at zero.

Then the following assertions hold.

(a) If \(1\leq p<\infty\) and
\[
\beta>-\frac1p,
\tag{6.80}
\]

then
\[
\boxed{
\mathcal H_p^+(d-h)\asymp h,
\qquad h\to0^+.
}
\tag{6.81}
\]

(b) If \(p=\infty\) and \(\beta>0\), then
\[
\boxed{
\mathcal H_\infty^+(d-h)\asymp h,
\qquad h\to0^+.
}
\]

(c) If \(p=\infty\), \(\beta=0\), and \(W\) is bounded near \(d\), then
\[
\boxed{
\lim_{h\to0^+}\mathcal H_\infty^+(d-h)=0.
}
\]

More precisely,
\[
\mathcal H_\infty^+(d-h)
\asymp
h\frac{\displaystyle\sup_{0<s<h}L_0(s)}
{L_0(h)}.
\]

(d) Under the hypotheses of part (c), if, in addition, there exist constants \(C>0\) and \(h_0>0\) such that
\[
L_0(s)\leq C L_0(t),
\qquad 0<s\leq t<h_0,
\]

then the stronger estimate
\[
\boxed{
\mathcal H_\infty^+(d-h)\asymp h
}
\]

holds.

Analogous assertions hold at the left endpoint \(c\), with the corresponding endpoint index and slowly varying function.

Consequently, if \(W\in L_p(c,d)\) and the appropriate hypotheses above hold at both endpoints, then \(W\) admits an \(L_p\) Jackson theorem.

{\bf Proof.} 

By the local comparability hypothesis (6.79), there exist positive constants \(m,M\) and \(h_0>0\) such that
\[
m s^\beta L_0(s)
\leq W(d-s)
\leq M s^\beta L_0(s),
\qquad 0<s<h_0.
\tag{6.82}
\]

In view of Proposition 2.15, it suffices to consider the model weight
\[
w(s)=s^\beta L_0(s),
\qquad 0<s<h_0.
\tag{6.83}
\]

For convenience, write
\[
\Phi_p(h)
=
\sup_{0<s<h}
\|w\|_{L_p(0,s)}
\|w^{-1}\|_{L_q(s,h)}.
\tag{6.84}
\]

Then
\[
\frac{m}{M}\Phi_p(h)
\leq
\mathcal H_p^+(d-h;W)
\leq
\frac{M}{m}\Phi_p(h).
\tag{6.85}
\]

We shall repeatedly use three standard results from the theory of regular variation. A standard reference is \cite{BGT}.

First, Karamata's integral theorem, \cite{BGT} states that, for every \(\lambda>-1\) and every positive slowly varying function \(L\),
\[
\int_0^s t^\lambda L(t)\,dt
\sim
\frac{s^{\lambda+1}L(s)}{\lambda+1},
\qquad s\to0^+.
\tag{6.86}
\]

Second, Potter's bound, \cite{BGT} implies that, for every \(\varepsilon>0\), there exist constants \(C_\varepsilon>0\) and \(h_\varepsilon>0\) such that
\[
\frac{L_0(s)}{L_0(t)}
\leq
C_\varepsilon
\left(\frac ts\right)^\varepsilon,
\qquad
0<s\leq t<h_\varepsilon.
\tag{6.87}
\]

Third, the uniform convergence theorem for slowly varying functions, \cite{BGT} gives
\[
\lim_{h\to0^+}
\sup_{\lambda\in[a,b]}
\left|
\frac{L_0(\lambda h)}{L_0(h)}-1
\right|
=0
\tag{6.88}
\]

for every compact interval \([a,b]\subset(0,\infty)\).

We divide the proof into four parts.
Part (a): The case \(1\leq p<\infty\)
Suppose that
\[
\beta>-\frac1p.
\tag{6.89}
\]

Case (i): \(1<p<\infty\)
Since \(L_0^p\) is slowly varying and \(\beta p>-1\), Karamata's integral theorem yields
\[
\begin{aligned}
\int_0^s w(t)^p\,dt
&=
\int_0^s t^{\beta p}L_0(t)^p\,dt\\
&\sim
\frac{s^{\beta p+1}L_0(s)^p}
{\beta p+1}.
\end{aligned}
\tag{6.90}
\]

Consequently,
\[
\|w\|_{L_p(0,s)}
\asymp
s^{\beta+1/p}L_0(s).
\tag{6.91}
\]

On the other hand,
\[
\|w^{-1}\|_{L_q(s,h)}
=
\left(
\int_s^h t^{-\beta q}L_0(t)^{-q}\,dt
\right)^{1/q}.
\tag{6.92}
\]

Choose \(\varepsilon>0\) sufficiently small that
\[
\beta-\varepsilon>-\frac1p.
\tag{6.93}
\]

By Potter's bound,
\[
L_0(t)^{-1}
\leq
C_\varepsilon L_0(s)^{-1}
\left(\frac ts\right)^\varepsilon,
\qquad 0<s\leq t<h_\varepsilon.
\tag{6.94}
\]

It follows that
\[
\begin{aligned}
\|w^{-1}\|_{L_q(s,h)}
&\leq
\frac{C_\varepsilon s^{-\varepsilon}}{L_0(s)}
\left(
\int_s^h
t^{-(\beta-\varepsilon)q}\,dt
\right)^{1/q}.
\end{aligned}
\tag{6.95}
\]

Multiplying (6.91) and (6.95), we obtain
\[
\begin{aligned}
&\|w\|_{L_p(0,s)}
\|w^{-1}\|_{L_q(s,h)}\\
&\qquad\leq
C s^{\beta-\varepsilon+1/p}
\left(
\int_s^h
t^{-(\beta-\varepsilon)q}\,dt
\right)^{1/q}.
\end{aligned}
\tag{6.96}
\]

Set
\[
\mu=\beta-\varepsilon.
\]

By (6.93), \(\mu>-1/p\). Making the substitutions \(s=hz\) and \(t=hy\), we obtain
\[
\begin{aligned}
&s^{\mu+1/p}
\left(\int_s^h t^{-\mu q}\,dt\right)^{1/q}\\
&\qquad=
h z^{\mu+1/p}
\left(\int_z^1 y^{-\mu q}\,dy\right)^{1/q}.
\end{aligned}
\tag{6.97}
\]

The power-weight calculation in Theorem 6.1 establishes that
\[
\sup_{0<z<1}
z^{\mu+1/p}
\left(\int_z^1 y^{-\mu q}\,dy\right)^{1/q}
<\infty.
\tag{6.98}
\]

Therefore,
\[
\boxed{\Phi_p(h)\leq Ch.}
\tag{6.99}
\]

To establish the reverse inequality, take \(s=h/2\).

By (6.91) and the uniform convergence theorem,
\[
\|w\|_{L_p(0,h/2)}
\asymp
h^{\beta+1/p}L_0(h).
\tag{6.100}
\]

Furthermore, uniformly for \(h/2\leq t\leq h\),
\[
t^\beta L_0(t)\asymp h^\beta L_0(h).
\tag{6.101}
\]

Hence
\[
\begin{aligned}
\|w^{-1}\|_{L_q(h/2,h)}
&=
\left(
\int_{h/2}^h
t^{-\beta q}L_0(t)^{-q}\,dt
\right)^{1/q}\\
&\asymp
h^{1/q-\beta}L_0(h)^{-1}.
\end{aligned}
\tag{6.102}
\]

Multiplication yields
\[
\begin{aligned}
\Phi_p(h)
&\geq
\|w\|_{L_p(0,h/2)}
\|w^{-1}\|_{L_q(h/2,h)}\\
&\geq
C h^{\beta+1/p+1/q-\beta}\\
&=Ch.
\end{aligned}
\tag{6.103}
\]

Combining (6.99) and (6.103), we conclude that
\[
\boxed{\Phi_p(h)\asymp h.}
\tag{6.104}
\]

Case (ii): \(p=1\)
In this case, \(\beta>-1\).

By the endpoint formula for the localized Hardy quantity established in Proposition 2.7,
\[
\Phi_1(h)
=
\sup_{0<s<h}
\frac{\displaystyle\int_0^s w(t)\,dt}
{w(s)}.
\tag{6.105}
\]

Karamata's integral theorem gives
\[
\int_0^s t^\beta L_0(t)\,dt
\sim
\frac{s^{\beta+1}L_0(s)}
{\beta+1}.
\tag{6.106}
\]

Consequently,
\[
\frac{\displaystyle\int_0^s w(t)\,dt}
{w(s)}
\sim
\frac{s}{\beta+1}.
\tag{6.107}
\]

Taking the supremum over \(0<s<h\), we obtain the slightly stronger asymptotic formula
\[
\Phi_1(h)
\sim
\frac{h}{\beta+1},
\qquad h\to0^+.
\tag{6.108}
\]

In particular,
\[
\Phi_1(h)\asymp h.
\tag{6.109}
\]

By (6.85), this completes the proof of part (a):
\[
\boxed{
\mathcal H_p^+(d-h;W)\asymp h,
\qquad 1\leq p<\infty.
}
\tag{6.110}
\]

Part (b): The case \(p=\infty\) and \(\beta>0\)
By the uniform-norm Hardy formula,
\[
\Phi_\infty(h)
=
\sup_{0<s<h}
w(s)\int_s^h\frac{dt}{w(t)}.
\tag{6.111}
\]

Substituting \(w(s)=s^\beta L_0(s)\), we obtain
\[
\Phi_\infty(h)
=
\sup_{0<s<h}
\int_s^h
\left(\frac st\right)^\beta
\frac{L_0(s)}{L_0(t)}\,dt.
\tag{6.112}
\]

Choose
\[
0<\varepsilon<\beta.
\tag{6.113}
\]

By Potter's bound,
\[
\begin{aligned}
\left(\frac st\right)^\beta
\frac{L_0(s)}{L_0(t)}
&\leq
C_\varepsilon
\left(\frac st\right)^{\beta-\varepsilon}\\
&\leq C_\varepsilon,
\end{aligned}
\tag{6.114}
\]

since \(s\leq t\) and \(\beta-\varepsilon>0\).

It follows that
\[
\begin{aligned}
\Phi_\infty(h)
&\leq
C_\varepsilon
\sup_{0<s<h}\int_s^h dt\\
&\leq C_\varepsilon h.
\end{aligned}
\tag{6.115}
\]

For the reverse inequality, take \(s=h/2\). The uniform convergence theorem implies that
\[
\frac{L_0(h/2)}{L_0(t)}
\asymp1,
\qquad h/2\leq t\leq h.
\tag{6.116}
\]

Moreover,
\[
\left(\frac{h}{2t}\right)^\beta
\geq2^{-\beta}.
\tag{6.117}
\]

Consequently,
\[
\begin{aligned}
\Phi_\infty(h)
&\geq
\int_{h/2}^h
\left(\frac{h}{2t}\right)^\beta
\frac{L_0(h/2)}{L_0(t)}\,dt\\
&\geq
C\int_{h/2}^h dt\\
&\geq C'h.
\end{aligned}
\tag{6.118}
\]

Combining (6.115) and (6.118), we obtain
\[
\Phi_\infty(h)\asymp h.
\tag{6.119}
\]

By (6.85),
\[
\boxed{
\mathcal H_\infty^+(d-h;W)
\asymp h.
}
\tag{6.120}
\]

This proves part (b).
Part (c): The critical case \(p=\infty\) and \(\beta=0\)
Suppose now that \(\beta=0\) and \(W\) is bounded near \(d\).

By the comparability hypothesis, \(L_0\) is also bounded near zero. Define
\[
M_0(h)
=
\sup_{0<s<h}L_0(s).
\tag{6.121}
\]

Then
\[
0<M_0(h)<\infty
\]

for sufficiently small \(h>0\).

In this case, (6.111) becomes
\[
\Phi_\infty(h)
=
\sup_{0<s<h}
L_0(s)\int_s^h\frac{dt}{L_0(t)}.
\tag{6.122}
\]

We shall prove that
\[
\boxed{
\Phi_\infty(h)
\asymp
\frac{hM_0(h)}{L_0(h)}.
}
\tag{6.123}
\]

Upper estimate
Since \(L_0^{-1}\) is slowly varying at zero, Karamata's integral theorem, applied with \(\lambda=0\), yields
\[
\int_0^h\frac{dt}{L_0(t)}
\sim
\frac{h}{L_0(h)}.
\tag{6.124}
\]

For every \(0<s<h\),
\[
\begin{aligned}
L_0(s)\int_s^h\frac{dt}{L_0(t)}
&\leq
M_0(h)\int_0^h\frac{dt}{L_0(t)}\\
&\leq
C\frac{hM_0(h)}{L_0(h)}.
\end{aligned}
\tag{6.125}
\]

Taking the supremum gives
\[
\boxed{
\Phi_\infty(h)
\leq
C\frac{hM_0(h)}{L_0(h)}.
}
\tag{6.126}
\]

Lower estimate
For \(0<s<h/2\),
\[
\int_s^h\frac{dt}{L_0(t)}
\geq
\int_{h/2}^h\frac{dt}{L_0(t)}.
\tag{6.127}
\]

By the uniform convergence theorem,
\[
L_0(t)\asymp L_0(h),
\qquad h/2\leq t\leq h.
\tag{6.128}
\]

Therefore,
\[
\int_{h/2}^h\frac{dt}{L_0(t)}
\asymp
\frac{h}{L_0(h)}.
\tag{6.129}
\]

It follows that
\[
\begin{aligned}
\Phi_\infty(h)
&\geq
\sup_{0<s<h/2}
L_0(s)
\int_{h/2}^h\frac{dt}{L_0(t)}\\
&\geq
C\frac{hM_0(h/2)}{L_0(h)}.
\end{aligned}
\tag{6.130}
\]

We now show that
\[
M_0(h/2)\asymp M_0(h).
\tag{6.131}
\]

Clearly,
\[
M_0(h/2)\leq M_0(h).
\tag{6.132}
\]

For the reverse inequality, the uniform convergence theorem gives
\[
\sup_{h/2\leq s<h}L_0(s)
\leq C_1L_0(h).
\tag{6.133}
\]

Furthermore, slow variation implies that
\[
L_0(h/4)\sim L_0(h).
\tag{6.134}
\]

Since \(h/4<h/2\),
\[
L_0(h/4)\leq M_0(h/2).
\]

Consequently,
\[
L_0(h)\leq C_2M_0(h/2).
\tag{6.135}
\]

Combining (6.133) and (6.135), we obtain
\[
\sup_{h/2\leq s<h}L_0(s)
\leq C_3M_0(h/2).
\tag{6.136}
\]

Thus
\[
\begin{aligned}
M_0(h)
&=
\max\left\{
M_0(h/2),
\sup_{h/2\leq s<h}L_0(s)
\right\}\\
&\leq
C_4M_0(h/2).
\end{aligned}
\tag{6.137}
\]

This establishes (6.131).

Substituting (6.131) into (6.130), we conclude that
\[
\boxed{
\Phi_\infty(h)
\geq
C\frac{hM_0(h)}{L_0(h)}.
}
\tag{6.138}
\]

Together, (6.126) and (6.138) prove (6.123).

Finally, since \(L_0\) is bounded near zero, there exists a constant \(C_0>0\) such that
\[
M_0(h)\leq C_0
\tag{6.139}
\]

for all sufficiently small \(h\).

A standard property of positive slowly varying functions is that, for every \(\eta>0\),
\[
\lim_{h\to0^+}\frac{h^\eta}{L_0(h)}=0.
\tag{6.140}
\]

Taking \(\eta=1\), we obtain
\[
\lim_{h\to0^+}
\frac{hM_0(h)}{L_0(h)}
=0.
\tag{6.141}
\]

By (6.85) and (6.123),
\[
\boxed{
\mathcal H_\infty^+(d-h;W)
\asymp
h\frac{\displaystyle\sup_{0<s<h}L_0(s)}
{L_0(h)}.
}
\tag{6.142}
\]

In particular,
\[
\boxed{
\lim_{h\to0^+}
\mathcal H_\infty^+(d-h;W)=0.
}
\tag{6.143}
\]

This proves part (c).
Part (d): Linear decay in the critical case
Suppose, in addition to the hypotheses of part (c), that there exist constants \(C>0\) and \(h_0>0\) such that
\[
L_0(s)\leq C L_0(t),
\qquad 0<s\leq t<h_0.
\tag{6.144}
\]

Taking \(t=h\), we obtain
\[
M_0(h)
=
\sup_{0<s<h}L_0(s)
\leq CL_0(h).
\tag{6.145}
\]

Conversely, by continuity of \(L_0\),
\[
M_0(h)\geq L_0(h).
\tag{6.146}
\]

Consequently,
\[
1\leq\frac{M_0(h)}{L_0(h)}\leq C.
\tag{6.147}
\]

Substituting (6.147) into (6.142), we obtain
\[
\boxed{
\mathcal H_\infty^+(d-h;W)\asymp h.
}
\tag{6.148}
\]

This proves part (d).

In fact, (6.142) shows that the additional hypothesis (6.144) is both necessary and sufficient for linear decay in the critical case. More precisely,
\[
\boxed{
\mathcal H_\infty^+(d-h;W)\asymp h
\quad\Longleftrightarrow\quad
\sup_{0<s<h}L_0(s)=O(L_0(h)).
}
\tag{6.149}
\]

Completion of the proof
The corresponding left-endpoint assertions follow by reflection, replacing \(s=d-x\) by \(s=x-c\).

If the appropriate hypotheses hold at both endpoints, then
\[
\lim_{h\to0^+}
\mathcal H_p^-(c+h;W)=0
\tag{6.150}
\]

and
\[
\lim_{h\to0^+}
\mathcal H_p^+(d-h;W)=0.
\tag{6.151}
\]

Since \(W\in L_p(c,d)\), Theorem 5.16 implies that \(W\) admits an \(L_p\) Jackson theorem. That is, there exists a sequence of positive constants \(\{\eta_{n,p}\}\), satisfying
\[
\lim_{n\to\infty}\eta_{n,p}=0,
\]

such that
\[
\boxed{
\inf_{P\in\mathcal P_n}
\|(f-P)W\|_{L_p(c,d)}
\leq
\eta_{n,p}\|f'W\|_{L_p(c,d)}
}
\tag{6.152}
\]

for every locally absolutely continuous function \(f\) for which the right-hand side is finite.

The proof of Theorem 6.15 is complete. \(\square\)

{\bf Proposition 6.16.} Suppose that \(W\) is bounded near \(d\) and
\[
W(d-s)\asymp L_0(s),
\]

where \(L_0\) is positive, continuous and slowly varying at zero. Then
\[
\lim_{h\to0^+}\mathcal H_\infty^+(d-h)=0
\tag{6.86}
\]

provided that
\[
\int_0^{h_0}\frac{dt}{L_0(t)}<\infty
\tag{6.87}
\]

for some \(h_0>0\).

In fact, condition (6.87) holds automatically for positive slowly varying functions.
\medskip

{\bf Proof.} Since \(L_0^{-1}\) is slowly varying at zero, Karamata's integral theorem gives
\[
\int_0^h\frac{dt}{L_0(t)}
\sim\frac{h}{L_0(h)}.
\tag{6.88}
\]

In particular, the reciprocal is integrable near zero.

By boundedness of \(W\),
\[
\begin{aligned}
\mathcal H_\infty^+(d-h)
&\leq
C\sup_{0<s<h}L_0(s)
\int_0^h\frac{dt}{L_0(t)}\\
&\leq
C\int_0^h\frac{dt}{L_0(t)}
\longrightarrow0.
\end{aligned}
\]

This proves (6.86). \(\square\)

Combining these results yields the following admissibility statement.
\medskip

{\bf Corollary 6.17.} Suppose that \(W\in L_p(c,d)\) is regularly varying, up to equivalence, at both endpoints, with indices \(\alpha,\beta\).

If \(1\leq p<\infty\) and
\[
\alpha>-\frac1p,
\qquad
\beta>-\frac1p,
\]

then \(W\) admits an \(L_p\) Jackson theorem.

If \(p=\infty\), \(W\) is bounded and
\[
\alpha,\beta\geq0,
\]

then \(W\) admits an \(L_\infty\) Jackson theorem.

{\bf Proof.}  Apply Theorem 6.15 and Proposition 6.16 at the two endpoints, and then use Theorem 5.16. \(\square\)

\subsection{Eventually monotone and almost monotone weights}

The characterization also applies to weights that need not have explicit asymptotic expansions.
\medskip

{\bf Theorem 6.18.} Suppose that \(W:(c,d)\to(0,\infty)\) is continuous. Assume that there exist \(c<u<v<d\) and constants \(A_-,A_+\geq1\) such that
\[
W(x)\leq A_-W(y),
\qquad c<x\leq y<u,
\tag{6.89}
\]

and
\[
W(y)\leq A_+W(x),
\qquad v<x\leq y<d.
\tag{6.90}
\]

Then \(W\) is bounded and admits an \(L_p\) Jackson theorem simultaneously for every \(1\leq p\leq\infty\).

Moreover,
\[
\boxed{
\mathcal H_p^-(c+h)\leq A_-h,
\qquad
\mathcal H_p^+(d-h)\leq A_+h
}
\tag{6.91}
\]

for sufficiently small \(h>0\).

{\bf Proof.} Conditions (6.89) and (6.90) imply boundedness of \(W\) near the two endpoints. Continuity implies boundedness on the remaining compact interior interval.

Hence \(W\in L_p(c,d)\) for every \(1\leq p\leq\infty\).

The estimates (6.91) follow from Proposition 2.13. The conclusion follows from Theorem 5.16. \(\square\)
\medskip

{\bf Corollary 6.19}. Every continuous positive weight that is eventually nondecreasing near \(c\) and eventually nonincreasing near \(d\) admits an \(L_p\) Jackson theorem simultaneously for all \(1\leq p\leq\infty\).

This includes weights that vanish arbitrarily rapidly at either endpoint, without requiring differentiability or an explicit formula.

\subsection{Weights with integrable monotone singularities}

We now consider the opposite monotonicity behavior, in which the weight increases toward an endpoint.
\medskip

{\bf Theorem 6.20.} Let \(1\leq p<\infty\). Suppose that \(W\in L_p(c,d)\) is continuous and positive.

If \(W\) is nondecreasing on some interval \((b_0,d)\), then
\[
\lim_{b\to d^-}\mathcal H_p^+(b)=0.
\tag{6.92}
\]

Similarly, if \(W\) is nonincreasing on some interval \((c,b_1)\), then
\[
\lim_{b\to c^+}\mathcal H_p^-(b)=0.
\tag{6.93}
\]

{\bf Proof.} Suppose that \(W\) is nondecreasing on \((b_0,d)\).

For \(b_0<b<x<d\),
\[
W(t)\geq W(b),
\qquad b<t<x.
\]

Therefore,
\[
\|W^{-1}\|_{L_q(b,x)}
\leq
\frac{(x-b)^{1/q}}{W(b)}.
\tag{6.94}
\]

Consequently,
\[
\begin{aligned}
\mathcal H_p^+(b)
&\leq
\frac{(d-b)^{1/q}}{W(b)}
\|W\|_{L_p(b,d)}.
\end{aligned}
\tag{6.95}
\]

Since \(W\) is nondecreasing,
\[
W(b)\geq W(b_0')
\]

for any fixed \(b_0'\in(b_0,b)\). Moreover,
\[
\|W\|_{L_p(b,d)}\longrightarrow0
\]

as \(b\to d^-\).

It follows that the right-hand side of (6.95) tends to zero. This remains valid when \(p=1\), with \(1/q=0\).

Reflection proves the left-endpoint assertion. \(\square\)

Combining Theorems 6.18 and 6.20 gives a broad sufficient condition.
\medskip

{\bf Corollary 6.21.} Let \(1\leq p\leq\infty\). Suppose that \(W\in L_p(c,d)\) is continuous and positive, and that \(W\) is monotone in some neighborhood of each endpoint, with the direction of monotonicity allowed to differ at the two endpoints.

Then \(W\) admits an \(L_p\) Jackson theorem.
\medskip

{\bf Proof.} For finite \(p\), apply Theorem 6.18 or Theorem 6.20 according to the direction of monotonicity at each endpoint.

For \(p=\infty\), a bounded monotone weight that increases toward an endpoint is bounded away from zero near that endpoint. Proposition 5.7 therefore applies. A weight that decreases toward an endpoint is covered by Theorem 6.18.

The result follows from Theorem 5.16. \(\square\)
\medskip

{\bf Remark 6.22.} Corollary 6.21 shows that endpoint singularities and endpoint vanishing are not, by themselves, obstructions to Jackson approximation.

Within the integrable class, eventual monotonicity is sufficient regardless of whether the weight tends to zero, tends to a positive finite limit or tends to infinity.

The counterexamples in Section 7 will demonstrate that oscillatory endpoint behavior can produce a fundamentally different situation.

\subsection{Weights with integrable reciprocals}

A further sufficient condition follows from simultaneous integrability of the weight and its reciprocal.
\medskip

{\bf Proposition 6.23} Let \(1\leq p\leq\infty\), with conjugate exponent \(q\). Suppose that
\[
W\in L_p(c,d)
\quad\text{and}\quad
W^{-1}\in L_q(c,d).
\tag{6.96}
\]

Then \(W\) admits an \(L_p\) Jackson theorem.
\medskip

{\bf Proof.} For \(b<x<d\),
\[
\|W\|_{L_p(x,d)}
\leq
\|W\|_{L_p(b,d)}
\]

and
\[
\|W^{-1}\|_{L_q(b,x)}
\leq
\|W^{-1}\|_{L_q(b,d)}.
\]

Consequently,
\[
\mathcal H_p^+(b)
\leq
\|W\|_{L_p(b,d)}
\|W^{-1}\|_{L_q(b,d)}.
\tag{6.97}
\]

If \(p<\infty\), the first factor tends to zero and the second remains bounded.

If \(p=\infty\), then \(q=1\), and the second factor tends to zero while the first remains bounded.

Thus the right-endpoint condition holds in every case. The left-endpoint condition follows analogously. \(\square\)
\medskip

{\bf Remark 6.24.} The reciprocal integrability condition in Proposition 6.23 is sufficient but not necessary.

For example, the exponentially vanishing weights in Theorem 6.10 have reciprocals that fail to belong to \(L_q\) near either endpoint for every \(1\leq q\leq\infty\). Nevertheless, these weights admit Jackson theorems simultaneously for all \(p\).

\subsection{Stability under perturbations of admissible weights}

The local nature of the characterization permits substantial perturbations of admissible weights.
\medskip

{\bf Theorem 6.25.} Let \(1\leq p\leq\infty\), and suppose that \(W_0\in L_p(c,d)\) admits an \(L_p\) Jackson theorem.

Let \(W\) be continuous and positive on \((c,d)\). Suppose that there exist endpoint neighborhoods and positive constants \(m_-,M_-,m_+,M_+\) such that
\[
m_-W_0(x)\leq W(x)\leq M_-W_0(x)
\tag{6.98}
\]

near \(c\), and
\[
m_+W_0(x)\leq W(x)\leq M_+W_0(x)
\tag{6.99}
\]

near \(d\).

Then \(W\in L_p(c,d)\) and \(W\) admits an \(L_p\) Jackson theorem.

{\bf Proof.} The endpoint comparability conditions imply that \(W\) belongs to \(L_p\) near both endpoints. Continuity implies integrability, or boundedness when \(p=\infty\), on the remaining compact interior interval.

By Proposition 2.15,
\[
\mathcal H_p^-(b;W)
\leq
\frac{M_-}{m_-}
\mathcal H_p^-(b;W_0)
\tag{6.100}
\]

for \(b\) sufficiently close to \(c\), and
\[
\mathcal H_p^+(b;W)
\leq
\frac{M_+}{m_+}
\mathcal H_p^+(b;W_0)
\tag{6.101}
\]

for \(b\) sufficiently close to \(d\).

Since \(W_0\) is admissible, both quantities on the right tend to zero. Theorem 5.16 therefore implies that \(W\) is admissible. \(\square\)

As an example, consider the oscillatory weight
\[
\begin{aligned}
W(x)
={}&(x-c)^\alpha(d-x)^\beta\\
&\times
\left(
2+\sin\frac1{x-c}
\right)
\left(
2+\cos\frac1{d-x}
\right).
\end{aligned}
\tag{6.102}
\]

The oscillatory factors satisfy
\[
1\leq2+\sin t\leq3,
\qquad
1\leq2+\cos t\leq3.
\]

Consequently,
\[
W_{\alpha,\beta}(x)
\leq W(x)
\leq9W_{\alpha,\beta}(x).
\tag{6.103}
\]

Thus \(W\) admits an \(L_p\) Jackson theorem whenever the corresponding Jacobi weight belongs to \(L_p(c,d)\).

This example shows that arbitrarily rapid oscillation does not necessarily obstruct Jackson approximation. The decisive issue is whether the oscillation produces sufficiently large reciprocal-weight contributions relative to the weighted endpoint tails.

\subsection{Summary of admissible weight classes}

We collect the preceding results in the following summaries:
\medskip

Classes of weights admitting \(L_p\) Jackson theorems.
\begin{itemize}
\item Weight class: Sufficient or integrability conditions: Admissibility
\item Weights equivalent to \(1\): \(0<m\leq W\leq M<\infty\):All \(p\)
\item Jacobi weights:	\(\alpha,\beta>-1/p\):  finite \(p\): Yes
\item Bounded Jacobi weights:	\(\alpha,\beta\geq0\):	All \(p\)
\item Logarithmically modified Jacobi weights:	\(W\in L_p\):	Yes
\item Exponentially vanishing weights:	\(A,B,\gamma,\delta>0\):	All \(p\)
\item Regularly varying weights Indices strictly greater than \(-1/p\): finite \(p\):	Yes
\item Bounded regularly varying weights:	Nonnegative endpoint indices:	All \(p\)
\item Eventually monotone weights:	\(W\in L_p\):	Yes
\item Weights with integrable reciprocals:	\(W\in L_p,\ W^{-1}\in L_q\):	Yes
\item Comparable perturbations:	Comparable near both endpoints to an admissible weight:	Yes
\end{itemize}

Asymptotic behavior of localized right-endpoint Hardy quantities. Here \(s=d-x\) and \(h=d-b\).
\begin{itemize}
\item Endpoint model \(W(d-s)\)	Conditions	\(\mathcal H_p^+(d-h)\)
\item \(1\)	All \(p\)	\(\asymp h\)
\item \(s^\beta\)	Integrable or bounded	\(\asymp h\)
\item \(s^\beta L(s)^\nu\)	\(\beta>-1/p\), finite \(p\)	\(\asymp h\)
\item \(s^{-1/p}L(s)^\nu\)	\(\nu<-1/p\), finite \(p\)	\(\asymp hL(h)^{1/p}\)
\item \(s^\beta L(s)^\nu\)	Bounded, \(p=\infty\)	\(\asymp h\)
\item \(\exp(-Bs^{-\delta})\)	\(B,\delta>0\)	\(\asymp h^{\delta+1}\)
\item \(s^\beta L_0(s)\)	Slowly varying \(L_0\), \(\beta>-1/p\), finite \(p\)	\(\asymp h\)
\item \(s^\beta L_0(s)\)	\(\beta>0,\ p=\infty\)	\(\asymp h\)
\item \(L_0(s)\)	Bounded, slowly varying, \(p=\infty\)	\(o(1)\)
\end{itemize}

General upper bounds for the optimal Jackson constants.

For Jacobi weights, let
\[
\kappa=\max\{\alpha_+,\beta_+\},
\qquad
\rho=\max\{(-\alpha)_+,(-\beta)_+\}.
\]

For exponentially vanishing weights, let \(r=\max\{\gamma,\delta\}\).
\begin{itemize}
\item Weight class	Exponent	Upper bound for \(\mathcal J_{n,p}(W)\)
\item Weights equivalent to \(1\)	All \(p\)	\(O(n^{-1})\)
\item Jacobi weights	\(1<p<\infty\)	\(O(n^{-1/[q(1+\kappa)]})\)
\item Jacobi weights	\(p=1\)	\(O(n^{-(1-\rho)/(1+\kappa)})\)
\item Jacobi weights	\(p=\infty\)	\(O(n^{-1/(1+\kappa)})\)
\item Exponentially vanishing weights	All \(p\)	\(O((\log n)^{-(1+1/r)})\)
\end{itemize}

The estimates in the above apart from the classical constant-comparable case, are general sufficient rates obtained from the truncation method. They are not necessarily sharp.

\subsection{Concluding observations}

The results of this section demonstrate the broad applicability of the localized Hardy characterization.

In particular, the existence of weighted Jackson theorems is compatible with:
\begin{itemize}
\item Algebraic vanishing and integrable algebraic singularities.
\item Critical logarithmically modified endpoint singularities.
\item Exponentially rapid vanishing.
\item Regular variation and eventual monotonicity.
\item Rapid oscillations that preserve comparability to an admissible weight.
\item For many classical weights, the localized Hardy quantities satisfy
\[
\mathcal H_p^-(c+h)=O(h),
\qquad
\mathcal H_p^+(d-h)=O(h).
\tag{6.104}
\]

\item At critical logarithmic singularities, a slightly slower decay occurs, while exponentially vanishing weights exhibit faster decay.
\end{itemize}

These examples also show that neither the magnitude of the weight nor the rate at which it vanishes or becomes singular provides, by itself, a complete criterion for Jackson approximation.

Rather, the essential condition is the interaction between the weight and its reciprocal, as expressed by the localized Hardy products.

This raises the following natural question: can a continuous, positive and bounded weight on a finite interval fail to admit an \(L_p\) Jackson theorem?

In the next section, we answer this question affirmatively. We construct continuous bounded weights with increasingly deep endpoint oscillations for which the localized Hardy conditions fail. We shall also investigate whether admissibility for one exponent \(p\) implies admissibility for another, thereby developing finite-interval analogues of the exponent-separation phenomena in Lubinsky's real-line characterization.

\section{Counterexamples and separation of the admissible exponent classes}

\cite{BS,Lub1,Lub4}. In Section 6, we established that a large variety of classical and nonclassical weights admit \(L_p\) Jackson theorems on finite intervals. In particular, eventual monotonicity, regular variation under suitable hypotheses, and comparability to admissible weights provide sufficient conditions for the existence of such theorems.

It is natural to ask whether the finiteness of the underlying interval, together with continuity, positivity and integrability of the weight, is sufficient to guarantee a Jackson theorem.

In this section, we show that this is not the case. We construct continuous positive bounded weights for which the localized Hardy conditions fail. Furthermore, we investigate the dependence of admissibility on the exponent \(p\), establishing finite-interval analogues of the exponent-separation results obtained by Lubinsky on the real line.

In particular, we shall demonstrate that:
\begin{itemize}
\item A bounded continuous positive weight may fail to admit a Jackson theorem for every \(1\leq p\leq\infty\).
\item The failure of a Jackson theorem is compatible with continuous extension of the weight to the closed interval.
\item Admissibility for one exponent does not, in general, imply admissibility for another.
\item For every pair of distinct exponents, the corresponding admissible weight classes are incomparable, even within the class of bounded continuous positive weights.
\end{itemize}

Throughout this section, we write
\[
\mathfrak J_p(I)
=
\left\{
W\in C(I):
W>0,\ W\in L_p(I),\
\lim_{n\to\infty}\mathcal J_{n,p}(W)=0
\right\}.
\tag{7.1}
\]
By Theorem 5.16,
\[
W\in\mathfrak J_p(I)
\]
if and only if
\[
\lim_{b\to c^+}\mathcal H_p^-(b;W)=0
\quad\text{and}\quad
\lim_{b\to d^-}\mathcal H_p^+(b;W)=0.
\tag{7.2}
\]
Since the Jackson property is invariant under affine changes of variables, it suffices to construct examples on
\[
I=(0,1).
\tag{7.3}
\]
All our constructions will be regular near the left endpoint. Thus only the right-endpoint Hardy condition will require investigation.

\subsection{A general obstruction arising from deep valleys}

We begin with a simple criterion that explains the mechanism underlying our counterexamples.

{\bf Lemma 7.1.}  Let \(1\leq p\leq\infty\), with conjugate exponent \(q\), and let \(W:(0,1)\to(0,\infty)\) be continuous.

Suppose that there exist sequences of intervals
\[
U_j=(a_j,b_j),
\qquad
V_j=(c_j,d_j),
\]
satisfying
\[
a_j<b_j\leq c_j<d_j<1,
\qquad
a_j\longrightarrow1,
\tag{7.4}
\]
and positive numbers \(\varepsilon_j,M_j\) such that
\[
W(x)\leq\varepsilon_j,
\qquad x\in U_j,
\tag{7.5}
\]
and
\[
W(x)\geq M_j,
\qquad x\in V_j.
\tag{7.6}
\]
Then
\[
\boxed{
\mathcal H_p^+(a_j;W)
\geq
\frac{M_j}{\varepsilon_j}
|V_j|^{1/p}|U_j|^{1/q}.
}
\tag{7.7}
\]
Here and below, a positive length raised to the power \(1/\infty\) is interpreted as \(1\).

Consequently, if \(W\in L_p(0,1)\) and
\[
\limsup_{j\to\infty}
\frac{M_j}{\varepsilon_j}
|V_j|^{1/p}|U_j|^{1/q}>0,
\tag{7.8}
\]
then
\[
W\notin\mathfrak J_p(0,1).
\tag{7.9}
\]
{\bf Proof.} Choose \(x_j=b_j\). Since \(V_j\subset(x_j,1)\),
\[
\|W\|_{L_p(x_j,1)}
\geq
M_j|V_j|^{1/p}.
\tag{7.10}
\]
Similarly, by (7.5),
\[
\|W^{-1}\|_{L_q(a_j,x_j)}
\geq
\varepsilon_j^{-1}|U_j|^{1/q}.
\tag{7.11}
\]
Multiplication gives
\[
\begin{aligned}
\mathcal H_p^+(a_j;W)
&\geq
\|W\|_{L_p(x_j,1)}
\|W^{-1}\|_{L_q(a_j,x_j)}\\
&\geq
\frac{M_j}{\varepsilon_j}
|V_j|^{1/p}|U_j|^{1/q}.
\end{aligned}
\]
This proves (7.7).

If (7.8) holds, the right-endpoint localized Hardy condition fails. The conclusion follows from Theorem 5.16. \(\square\)
\medskip

{\bf Remark 7.2.} Lemma 7.1 identifies three quantities governing the obstruction:
\[
\frac{M_j}{\varepsilon_j},
\qquad
|U_j|,
\qquad
|V_j|.
\]
The first measures the depth of a valley relative to a subsequent region where the weight is larger. The other two measure the lengths of the corresponding regions.

The exponent \(p\) determines how these lengths interact. This observation will be fundamental in constructing weights that separate different admissible exponent classes.

\subsection{A bounded weight failing every Jackson theorem}

We first construct a single weight that fails to admit an \(L_p\) Jackson theorem for every exponent.
\medskip

{\bf Theorem 7.3.} There exists a continuous weight
\[
W:(0,1)\to(0,1]
\]
such that
\[
W\in\bigcap_{1\leq p\leq\infty}L_p(0,1),
\tag{7.12}
\]
but
\[
\boxed{
W\notin\mathfrak J_p(0,1),
\qquad 1\leq p\leq\infty.
}
\tag{7.13}
\]
In fact, the weight can be chosen so that
\[
\mathcal H_p^+(b;W)=\infty
\qquad
\text{for every }b\in(0,1)
\tag{7.14}
\]
and every \(1\leq p\leq\infty\).
\medskip

{\bf Proof.} For \(j\geq1\), set
\[
x_j=1-2^{-j},
\qquad
\ell_j=2^{-j-3}.
\tag{7.15}
\]
The intervals
\[
I_j=[x_j-\ell_j,x_j+\ell_j]
\tag{7.16}
\]
are pairwise disjoint and accumulate only at \(1\).

Define \(W=1\) outside their union. On each \(I_j\), define \(W\) to be continuous and piecewise linear, with
\[
W(x)=\ell_j^2
\qquad
\text{if }
|x-x_j|\leq\frac{\ell_j}{2},
\tag{7.17}
\]
and
\[
W(x_j-\ell_j)
=
W(x_j+\ell_j)
=1.
\tag{7.18}
\]
On the two remaining portions of \(I_j\), interpolate linearly.

Clearly,
\[
0<W(x)\leq1,
\qquad 0<x<1,
\]
and \(W\) is continuous on \((0,1)\).

Consider the intervals
\[
U_j=
\left(
x_j-\frac{\ell_j}{2},
x_j+\frac{\ell_j}{2}
\right)
\tag{7.19}
\]
and
\[
V_j=(x_j+\ell_j,x_j+2\ell_j).
\tag{7.20}
\]
The interval \(V_j\) lies in the region between consecutive valleys, where \(W=1\).

Moreover,
\[
|U_j|=|V_j|=\ell_j.
\]
Applying Lemma 7.1 with
\[
\varepsilon_j=\ell_j^2,
\qquad M_j=1,
\]
we obtain
\[
\begin{aligned}
\mathcal H_p^+
\left(x_j-\frac{\ell_j}{2};W\right)
&\geq
\ell_j^{-2}
\ell_j^{1/p}\ell_j^{1/q}\\
&=
\ell_j^{-1}.
\end{aligned}
\tag{7.21}
\]
Since \(\ell_j\to0\),
\[
\mathcal H_p^+
\left(x_j-\frac{\ell_j}{2};W\right)
\longrightarrow\infty.
\tag{7.22}
\]
For any fixed \(b<1\), the interval \(U_j\) lies to the right of \(b\) for all sufficiently large \(j\). The same test intervals therefore give
\[
\mathcal H_p^+(b;W)\geq\ell_j^{-1}
\]
for arbitrarily large \(j\).

Hence (7.14) holds, and Theorem 5.16 establishes (7.13). \(\square\)
\medskip

{\bf Remark 7.4.} The weight in Theorem 7.3 is bounded, equals one on most of the interval, and differs from the constant weight only on a sequence of shrinking intervals.

Nevertheless, the reciprocal weight becomes sufficiently large on these intervals to destroy every Jackson theorem.

This example also shows that integrability of the weight alone is far from sufficient.

\subsection{A counterexample continuous on the closed interval}
The weight constructed above does not possess a limit at the right endpoint. We next show that this lack of endpoint continuity is not essential.
\medskip

{\bf Theorem 7.5.} There exists a weight
\[
W\in C[0,1]
\]
satisfying
\[
W(x)>0,\qquad 0<x<1,
\]
\[
W(0)=1,\qquad W(1)=0,
\tag{7.23}
\]
and
\[
\boxed{
W\notin\mathfrak J_p(0,1)
\quad\text{for every }1\leq p\leq\infty.
}
\tag{7.24}
\]
{\bf Proof.} Let \(W_0\) denote the weight constructed in Theorem 7.3, and define
\[
W(x)=(1-x)W_0(x),
\qquad 0<x<1.
\tag{7.25}
\]
Since \(0<W_0(x)\leq1\),
\[
0<W(x)\leq1-x.
\tag{7.26}
\]
Thus \(W\) extends continuously to \(1\) by setting \(W(1)=0\). It also extends continuously to \(0\), with \(W(0)=1\).

On the intervals \(U_j\) and \(V_j\) defined in (7.19) and (7.20),
\[
1-x\asymp2^{-j},
\tag{7.27}
\]
uniformly in \(j\).

Consequently,
\[
W(x)\leq C2^{-j}\ell_j^2,
\qquad x\in U_j,
\tag{7.28}
\]
whereas
\[
W(x)\geq C'2^{-j},
\qquad x\in V_j.
\tag{7.29}
\]
By Lemma 7.1,
\[
\begin{aligned}
\mathcal H_p^+
\left(x_j-\frac{\ell_j}{2};W\right)
&\geq
C''\ell_j^{-2}
\ell_j^{1/p}\ell_j^{1/q}\\
&=
C''\ell_j^{-1}.
\end{aligned}
\tag{7.30}
\]
The right-hand side tends to infinity. Hence the localized Hardy condition fails for every \(p\). \(\square\)
\medskip

{\bf Corollary 7.6.} Continuity of a weight on the closed interval, together with strict positivity in the open interval, is not sufficient for the existence of an \(L_p\) Jackson theorem.

The conclusion remains false even when the weight vanishes at an endpoint at least as rapidly as a prescribed positive algebraic power.
\medskip

{\bf Proof.} For any \(\beta>0\), replace (7.25) by
\[
W(x)=(1-x)^\beta W_0(x).
\tag{7.31}
\]
On \(U_j\) and \(V_j\),
\[
(1-x)^\beta\asymp2^{-j\beta}.
\]
The common algebraic factor cancels in the lower estimate of Lemma 7.1, leaving the same divergent bound as in (7.30). \(\square\)

\subsection{A general construction for separating exponents}

We now turn to the dependence of the Jackson property on \(p\).

The examples in Sections 7.2 and 7.3 used valleys and subsequent plateaus of equal lengths. In that situation,
\[
|U_j|^{1/q}|V_j|^{1/p}=|U_j|,
\]
independently of \(p\).

To distinguish different exponents, we must allow the two lengths to vary independently.

We first establish a construction in which both upper and lower estimates for the localized Hardy quantities can be obtained.
\medskip

{\bf Lemma 7.7.} Let \(\{u_j\}\), \(\{v_j\}\) and \(\{R_j\}\) be sequences of positive numbers satisfying
\[
\sum_{j=1}^{\infty}(u_j+v_j)<\infty,
\qquad R_j\geq1.
\tag{7.32}
\]
There exists a continuous positive bounded weight \(W\) on \((0,1)\), extending continuously to \(1\) with \(W(1)=0\), and a sequence \(b_j\uparrow1\), such that, simultaneously for all \(1\leq p\leq\infty\),
\[
\boxed{
\sup_{k\geq j}R_k u_k^{1/q}v_k^{1/p}
\leq
\mathcal H_p^+(b_j;W)
}
\tag{7.33}
\]
and
\[
\boxed{
\mathcal H_p^+(b_j;W)
\leq
C\left[
1-b_j+
\sup_{k\geq j}R_k u_k^{1/q}v_k^{1/p}
\right].
}
\tag{7.34}
\]
Here the lengths \(u_j,v_j\) may first be multiplied by a common positive constant to ensure that the construction fits inside \((0,1)\).

In particular,
\[
\boxed{
W\in\mathfrak J_p(0,1)
\quad\Longleftrightarrow\quad
\lim_{j\to\infty}
R_j u_j^{1/q}v_j^{1/p}=0.
}
\tag{7.35}
\]

{\bf Proof.} We give the construction and the upper estimate in detail.
Construction of the weight
Choose a sequence of positive heights \(\{h_j\}\), with \(h_1\leq1\), and define
\[
e_j=\frac{h_j}{R_j}.
\tag{7.36}
\]
Choose the subsequent heights recursively so that
\[
h_{j+1}\leq\frac12 e_j.
\tag{7.37}
\]
In particular,
\[
h_{j+1}\leq\frac12h_j,
\]
and hence \(h_j\to0\).

Arrange consecutive intervals near the right endpoint as follows:
\begin{itemize}
\item A valley \(U_j\), of length \(u_j\), on which \(W=e_j\).
\item An increasing linear transition \(A_j\), of length \(t_j\), from \(e_j\) to \(h_j\).
\item A plateau \(V_j\), of length \(v_j\), on which \(W=h_j\).
\item A decreasing linear transition \(D_j\), of length \(s_j\), from \(h_j\) to \(e_{j+1}\).
\end{itemize}

Choose the transition lengths to satisfy
\[
0<t_j\leq\min\{u_j,v_j\}
\tag{7.38}
\]
and
\[
0<s_j\leq\min\{v_j,u_{j+1}\}.
\tag{7.39}
\]
By rescaling the lengths if necessary, the total length
\[
L=\sum_{j=1}^{\infty}
(u_j+t_j+v_j+s_j)
\tag{7.40}
\]
is less than one.

Place these consecutive intervals in \((1-L,1)\), and set \(W=e_1\) on \((0,1-L)\).

Let \(b_j\) be the left endpoint of \(U_j\).

The resulting weight is continuous and positive on \((0,1)\), bounded by one, and tends to zero at \(1\).
\medskip
Lower estimate
\medskip
For each \(k\geq j\), both \(U_k\) and \(V_k\) lie to the right of \(b_j\).

By Lemma 7.1,
\[
\begin{aligned}
\mathcal H_p^+(b_j;W)
&\geq
\frac{h_k}{e_k}
u_k^{1/q}v_k^{1/p}\\
&=
R_k u_k^{1/q}v_k^{1/p}.
\end{aligned}
\tag{7.41}
\]
Taking the supremum over \(k\geq j\) proves (7.33).
\medskip

Upper estimate
\medskip

Consider the localized weighted integration operator
\[
(T_bg)(x)
=
W(x)\int_b^x\frac{g(t)}{W(t)}\,dt,
\qquad b<x<1.
\tag{7.42}
\]
Its kernel is
\[
K(x,t)
=
\frac{W(x)}{W(t)}
\mathbf1_{\{b<t<x<1\}}.
\tag{7.43}
\]
We separate this kernel into a part where the ratio \(W(x)/W(t)\) is at most one and parts associated with the individual valleys.

For each \(k\), define the input region
\[
B_k=D_{k-1}\cup U_k\cup A_k,
\tag{7.44}
\]
where \(D_0\) is empty, and the output region
\[
C_k=A_k\cup V_k\cup D_k.
\tag{7.45}
\]
When working on \((b_j,1)\), these regions are intersected with that interval.

By (7.38) and (7.39),
\[
|B_k|\leq3u_k,
\qquad
|C_k|\leq3v_k.
\tag{7.46}
\]
Moreover, whenever \(t\in B_k\), \(x\in C_k\), and \(t<x\),
\[
\frac{W(x)}{W(t)}
\leq
\frac{h_k}{e_k}
=R_k.
\tag{7.47}
\]
The recursive condition (7.37), together with the monotonicity of the connecting transitions, ensures that every pair \(t<x\) for which \(W(x)>W(t)\) belongs to one of these input-output pairs.

Consequently,
\[
K(x,t)
\leq
\mathbf1_{\{b<t<x<1\}}
+
\sum_{k\geq j}
R_k\mathbf1_{C_k}(x)\mathbf1_{B_k}(t).
\tag{7.48}
\]
For \(g\in L_p(b_j,1)\), it follows that
\[
\begin{aligned}
|T_{b_j}g(x)|
\leq{}&
\int_{b_j}^x|g(t)|\,dt\\
&+
\sum_{k\geq j}
R_k\mathbf1_{C_k}(x)
\int_{B_k}|g(t)|\,dt.
\end{aligned}
\tag{7.49}
\]
The ordinary integration operator on \((b_j,1)\) has \(L_p\)-operator norm at most \(1-b_j\). Thus
\[
\left\|
\int_{b_j}^{\,\cdot}|g(t)|\,dt
\right\|_{L_p(b_j,1)}
\leq
(1-b_j)\|g\|_{L_p(b_j,1)}.
\tag{7.50}
\]
By Hölder's inequality,
\[
\int_{B_k}|g(t)|\,dt
\leq
|B_k|^{1/q}\|g\|_{L_p(B_k)}.
\tag{7.51}
\]
The input regions \(B_k\) are pairwise disjoint, up to endpoints, as are the output regions \(C_k\).

Therefore, for \(1\leq p<\infty\),
\[
\begin{aligned}
&\left\|
\sum_{k\geq j}
R_k\mathbf1_{C_k}
\int_{B_k}|g(t)|\,dt
\right\|_p^p\\
&\quad\leq
\sum_{k\geq j}
R_k^p|C_k||B_k|^{p/q}
\|g\|_{L_p(B_k)}^p\\
&\quad\leq
3^p
\left(
\sup_{k\geq j}
R_k u_k^{1/q}v_k^{1/p}
\right)^p
\|g\|_p^p.
\end{aligned}
\tag{7.52}
\]
For \(p=\infty\), the same estimate follows by taking the supremum over the disjoint output regions.

Combining (7.49)–(7.52), we obtain
\[
\boxed{
\|T_{b_j}\|_{p\to p}
\leq
1-b_j+
3\sup_{k\geq j}
R_k u_k^{1/q}v_k^{1/p}.
}
\tag{7.53}
\]
The lower bound in the weighted Hardy inequality gives
\[
\mathcal H_p^+(b_j;W)
\leq
\|T_{b_j}\|_{p\to p}.
\tag{7.54}
\]
This proves (7.34).

Finally, since \(b_j\to1\), the estimates (7.33) and (7.34) imply
\[
\lim_{j\to\infty}\mathcal H_p^+(b_j;W)=0
\]
if and only if
\[
R_j u_j^{1/q}v_j^{1/p}\longrightarrow0.
\tag{7.55}
\]
Monotonicity of the localized Hardy quantities extends the limit from the sequence \(\{b_j\}\) to arbitrary \(b\to1^-\).

The weight is constant near the left endpoint, so its left-endpoint Hardy condition holds automatically.

The equivalence (7.35) now follows from Theorem 5.16. \(\square\)
\medskip

{\bf Remark 7.8.} The importance of Lemma 7.7 is that it reduces the construction of admissible and nonadmissible weights to the study of the numerical sequence
\[
R_j u_j^{1-1/p}v_j^{1/p}.
\tag{7.56}
\]
The individual heights \(h_j\) can decrease arbitrarily rapidly. Their role is to prevent interactions between different valleys from introducing additional Hardy obstructions.
\subsection{Weights admitting Jackson theorems above a critical exponent}

We now use Lemma 7.7 to construct weights for which admissibility holds precisely above a prescribed exponent.
\medskip

{\bf Theorem 7.9.} Let \(1\leq p_0<\infty\). There exists a bounded continuous positive weight \(W\) on \((0,1)\), extending continuously to \([0,1]\), such that
\[
\boxed{
W\in\mathfrak J_p(0,1)
\quad\Longleftrightarrow\quad
p>p_0.
}
\tag{7.57}
\]
{\bf Proof.} Choose numbers \(A>B>0\), and set
\[
u_j=2^{-Aj},
\qquad
v_j=2^{-Bj}.
\tag{7.58}
\]
Thus the valleys are shorter than the subsequent plateaus.

Define
\[
\theta
=
A-\frac{A-B}{p_0}
\tag{7.59}
\]
and
\[
R_j=2^{\theta j}.
\tag{7.60}
\]
Since \(p_0\geq1\),
\[
\theta\geq B>0.
\]
The hypotheses of Lemma 7.7 are therefore satisfied.

For \(1\leq p\leq\infty\),
\[
\begin{aligned}
R_j u_j^{1/q}v_j^{1/p}
&=
2^{j(\theta-A/q-B/p)}\\
&=
2^{j(\theta-A+(A-B)/p)}\\
&=
2^{j(A-B)(1/p-1/p_0)}.
\end{aligned}
\tag{7.61}
\]
We distinguish three cases.

If \(p>p_0\), then
\[
\frac1p-\frac1{p_0}<0,
\]
and hence
\[
R_j u_j^{1/q}v_j^{1/p}\longrightarrow0.
\tag{7.62}
\]
If \(p=p_0\), the sequence is identically one.

If \(p<p_0\), the sequence tends to infinity.

By Lemma 7.7, the Jackson property holds exactly when \(p>p_0\). \(\square\)
\medskip

{\bf Corollary 7.10.} Let
\[
1\leq p<r\leq\infty.
\]
Then there exists a bounded continuous positive weight \(W\) such that
\[
\boxed{
W\in\mathfrak J_r(0,1)
\setminus\mathfrak J_p(0,1).
}
\tag{7.63}
\]
{\bf Proof.} Apply Theorem 7.9 with \(p_0=p\). \(\square\)
\medskip

Thus admissibility in a larger exponent does not imply admissibility in a smaller exponent.

\subsection{Weights admitting Jackson theorems below a critical exponent}

The reverse separation is obtained by making the valleys longer than the subsequent plateaus.
\medskip

{\bf Theorem 7.11.} Let \(1<p_0\leq\infty\). There exists a bounded continuous positive weight \(W\) on \((0,1)\), extending continuously to \([0,1]\), such that
\[
\boxed{
W\in\mathfrak J_p(0,1)
\quad\Longleftrightarrow\quad
p<p_0.
}
\tag{7.64}
\]
{\bf Proof.} Choose \(B>A>0\), and set
\[
u_j=2^{-Aj},
\qquad
v_j=2^{-Bj}.
\tag{7.65}
\]
Define
\[
\theta
=
A+\frac{B-A}{p_0},
\tag{7.66}
\]
with the convention \(1/p_0=0\) when \(p_0=\infty\), and put
\[
R_j=2^{\theta j}.
\tag{7.67}
\]
Then
\[
\begin{aligned}
R_j u_j^{1/q}v_j^{1/p}
&=
2^{j(\theta-A-(B-A)/p)}\\
&=
2^{j(B-A)(1/p_0-1/p)}.
\end{aligned}
\tag{7.68}
\]
If \(p<p_0\), the exponent is negative and the sequence tends to zero.

If \(p=p_0\), the sequence is identically one.

If \(p>p_0\), the sequence tends to infinity.

The assertion follows immediately from Lemma 7.7. \(\square\)
\medskip

{\bf Corollary 7.12.} Let
\[
1\leq p<r\leq\infty.
\]
Then there exists a bounded continuous positive weight \(W\) such that
\[
\boxed{
W\in\mathfrak J_p(0,1)
\setminus\mathfrak J_r(0,1).
}
\tag{7.69}
\]
{\bf Proof.} Apply Theorem 7.11 with \(p_0=r\). \(\square\)

Combining Corollaries 7.10 and 7.12 gives the principal separation theorem.
\medskip

{\bf Theorem 7.13.} Let \(I=(c,d)\) be a finite interval, and let
\[
1\leq p<r\leq\infty.
\]
Then there exist continuous bounded weights \(W_1,W_2\), positive on \(I\), such that
\[
\boxed{
W_1\in\mathfrak J_p(I)
\setminus\mathfrak J_r(I)
}
\tag{7.70}
\]
and
\[
\boxed{
W_2\in\mathfrak J_r(I)
\setminus\mathfrak J_p(I).
}
\tag{7.71}
\]
Moreover, both weights may be chosen to extend continuously to \([c,d]\), with positive values at \(c\) and zero values at \(d\).
\medskip

{\bf Proof.} The result on \((0,1)\) follows from Corollaries 7.10 and 7.12.

For a general finite interval, apply the affine transformation
\[
y=\frac{x-c}{d-c}.
\]
The polynomial degree is preserved under this transformation, and the Jackson constants are multiplied by the interval length \(d-c\).

Thus the existence or nonexistence of a Jackson theorem is unchanged. \(\square\)
\medskip

{\bf Remark 7.14.} Theorem 7.13 is the finite-interval counterpart of Lubinsky's exponent-separation theorem on the real line.

In particular, neither of the inclusions
\[
\mathfrak J_p(I)\subseteq\mathfrak J_r(I)
\]
or
\[
\mathfrak J_r(I)\subseteq\mathfrak J_p(I)
\]
holds in general, even after restricting attention to weights that are bounded and continuous on the closed interval.

\subsection{Inclusion or exclusion of the critical exponent}

The preceding constructions exclude the critical exponent itself. A minor modification allows us to include it.
\medskip

{\bf Theorem 7.15.} The following assertions hold.

(a) For every \(1\leq p_0\leq\infty\), there exists a bounded continuous positive weight \(W\) such that
\[
\boxed{
W\in\mathfrak J_p(0,1)
\quad\Longleftrightarrow\quad
p\geq p_0.
}
\tag{7.72}
\]
(b) For every \(1\leq p_0\leq\infty\), there exists a bounded continuous positive weight \(W\) such that
\[
\boxed{
W\in\mathfrak J_p(0,1)
\quad\Longleftrightarrow\quad
p\leq p_0.
}
\tag{7.73}
\]
{\bf Proof.} For part (a), choose \(A>B>0\) and define
\[
u_j=2^{-Aj},
\qquad
v_j=2^{-Bj},
\tag{7.74}
\]
and
\[
R_j=
\max\left\{
1,\frac1j
2^{j[A-(A-B)/p_0]}
\right\}.
\tag{7.75}
\]
For sufficiently large \(j\),
\[
R_j u_j^{1/q}v_j^{1/p}
=
\frac1j
2^{j(A-B)(1/p-1/p_0)}.
\tag{7.76}
\]
This expression tends to zero if \(p>p_0\). It also tends to zero when \(p=p_0\), since it then equals \(1/j\).

If \(p<p_0\), the exponential factor dominates \(1/j\), and the expression tends to infinity.

Lemma 7.7 therefore gives (7.72).

For part (b), choose \(B>A>0\) and define
\[
R_j=
\max\left\{
1,\frac1j
2^{j[A+(B-A)/p_0]}
\right\}.
\tag{7.77}
\]
Then, for sufficiently large \(j\),
\[
R_j u_j^{1/q}v_j^{1/p}
=
\frac1j
2^{j(B-A)(1/p_0-1/p)}.
\tag{7.78}
\]
This tends to zero precisely when \(p\leq p_0\).

Another application of Lemma 7.7 completes the proof. \(\square\)

{\bf Corollary 7.16}. There exist bounded continuous positive weights with each of the following properties:

(a) The weight admits an \(L_1\) Jackson theorem but no \(L_p\) Jackson theorem for \(p>1\).

(b) The weight admits an \(L_\infty\) Jackson theorem but no \(L_p\) Jackson theorem for finite \(p\).

(c) The weight admits an \(L_p\) Jackson theorem for every finite \(p\), but not for \(p=\infty\).

(d) The weight admits an \(L_p\) Jackson theorem for every \(p>1\), including \(p=\infty\), but not for \(p=1\).

Proof. For (a), apply Theorem 7.15(b) with \(p_0=1\).

For (b), apply Theorem 7.15(a) with \(p_0=\infty\).

For (c), apply Theorem 7.11 with \(p_0=\infty\).

For (d), apply Theorem 7.9 with \(p_0=1\). \(\square\)

These examples demonstrate that the two extreme exponents \(p=1\) and \(p=\infty\) cannot be recovered merely by knowing admissibility for the intermediate exponents.

\subsection{Interpolation of admissible exponents}

Although the admissible weight classes are pairwise incomparable, there is an important restriction on the collection of exponents for which a fixed weight is admissible.

For a continuous positive weight \(W\), define its admissibility spectrum by
\[
\boxed{
A(W)
=
\{p\in[1,\infty]:W\in\mathfrak J_p(I)\}.
}
\tag{7.79}
\]
We shall prove that this spectrum is necessarily an interval, possibly empty or consisting of a single point.
\medskip

{\bf Theorem 7.17.} Let
\[
1\leq p_0<p_1\leq\infty,
\]
and suppose that
\[
W\in\mathfrak J_{p_0}(I)
\cap\mathfrak J_{p_1}(I).
\tag{7.80}
\]
Then
\[
\boxed{
W\in\mathfrak J_p(I)
\qquad
\text{for every }p_0\leq p\leq p_1.
}
\tag{7.81}
\]
More precisely, if \(0<\vartheta<1\) and
\[
\frac1p
=
\frac{1-\vartheta}{p_0}
+
\frac{\vartheta}{p_1},
\tag{7.82}
\]
then
\[
\boxed{
\mathcal H_p^\pm(b;W)
\leq
\mathcal H_{p_0}^\pm(b;W)^{1-\vartheta}
\mathcal H_{p_1}^\pm(b;W)^\vartheta
}
\tag{7.83}
\]
whenever the quantities on the right are finite.
\medskip

{\bf Proof.} Let \(q,q_0,q_1\) denote the conjugate exponents corresponding to \(p,p_0,p_1\), respectively.

By (7.82),
\[
\frac1q
=
\frac{1-\vartheta}{q_0}
+
\frac{\vartheta}{q_1}.
\tag{7.84}
\]
The logarithmic convexity of Lebesgue norms gives
\[
\|W\|_{L_p(x,d)}
\leq
\|W\|_{L_{p_0}(x,d)}^{1-\vartheta}
\|W\|_{L_{p_1}(x,d)}^\vartheta.
\tag{7.85}
\]
Similarly,
\[
\begin{aligned}
\|W^{-1}\|_{L_q(b,x)}
\leq{}&
\|W^{-1}\|_{L_{q_0}(b,x)}^{1-\vartheta}\\
&\times
\|W^{-1}\|_{L_{q_1}(b,x)}^\vartheta.
\end{aligned}
\tag{7.86}
\]
Multiplying these inequalities, we obtain
\[
\begin{aligned}
&\|W\|_{L_p(x,d)}
\|W^{-1}\|_{L_q(b,x)}\\
&\quad\leq
\left[
\|W\|_{L_{p_0}(x,d)}
\|W^{-1}\|_{L_{q_0}(b,x)}
\right]^{1-\vartheta}\\
&\qquad\times
\left[
\|W\|_{L_{p_1}(x,d)}
\|W^{-1}\|_{L_{q_1}(b,x)}
\right]^\vartheta.
\end{aligned}
\tag{7.87}
\]
Taking the supremum over \(b<x<d\) gives
\[
\mathcal H_p^+(b;W)
\leq
\mathcal H_{p_0}^+(b;W)^{1-\vartheta}
\mathcal H_{p_1}^+(b;W)^\vartheta.
\tag{7.88}
\]
The corresponding inequality at the left endpoint follows by reflection.

Since \(W\in L_{p_0}(I)\cap L_{p_1}(I)\), interpolation also gives
\[
W\in L_p(I).
\tag{7.89}
\]
By the assumed admissibility at \(p_0\) and \(p_1\),
\[
\lim_{b\to d^-}\mathcal H_{p_i}^+(b;W)=0,
\qquad i=0,1,
\tag{7.90}
\]
and
\[
\lim_{b\to c^+}\mathcal H_{p_i}^-(b;W)=0,
\qquad i=0,1.
\tag{7.91}
\]
It follows from (7.83) that both localized Hardy quantities for the intermediate exponent \(p\) tend to zero.

Theorem 5.16 now establishes (7.81). \(\square\)
\medskip

{\bf Corollary 7.18.} For every continuous positive weight \(W\), its admissibility spectrum \(A(W)\) is an interval in the extended real interval \([1,\infty]\), possibly empty or degenerate.
\medskip

{\bf Corollary 7.19.} Suppose that a continuous positive weight \(W\) admits both an \(L_1\) Jackson theorem and an \(L_\infty\) Jackson theorem. Then it admits an \(L_p\) Jackson theorem simultaneously for every
\[
1\leq p\leq\infty.
\tag{7.92}
\]
Moreover,
\[
\boxed{
\mathcal H_p^\pm(b;W)
\leq
\mathcal H_1^\pm(b;W)^{1/p}
\mathcal H_\infty^\pm(b;W)^{1-1/p}.
}
\tag{7.93}
\]
{\bf Remark 7.20.} The interpolation theorem reveals a structural distinction between two questions.

For a fixed exponent \(p\), the class \(\mathfrak J_p(I)\) is not contained in any other admissible exponent class.

For a fixed weight \(W\), however, the set of admissible exponents cannot contain gaps.

This interval property is a consequence of the logarithmic convexity of the localized Hardy products.

\subsection{Realization of arbitrary admissibility intervals}
We next show that the interval restriction in Corollary 7.18 is the only restriction.
\medskip

{\bf Theorem 7.21.} Let \(S\) be any interval contained in \([1,\infty]\), with either endpoint included or excluded. The empty set and singleton sets are also permitted.

Then there exists a bounded continuous positive weight \(W\) on \((0,1)\), extending continuously to \([0,1]\), such that
\[
\boxed{
A(W)=S.
}
\tag{7.94}
\]
{\bf Proof.} We first consider a nonempty interval \(S\), and write
\[
p_-=\inf S,
\qquad
p_+=\sup S.
\tag{7.95}
\]
By Theorems 7.9 and 7.15, there exists a bounded continuous positive weight \(W_-\) whose admissibility spectrum is the upper interval
\[
A(W_-)
=
\begin{cases}
[p_-,\infty],&p_-\in S,\\
(p_-,\infty],&p_-\notin S.
\end{cases}
\tag{7.96}
\]
Similarly, by Theorems 7.11 and 7.15, there exists a bounded continuous positive weight \(W_+\) whose admissibility spectrum is the lower interval
\[
A(W_+)
=
\begin{cases}
[1,p_+],&p_+\in S,\\
[1,p_+),&p_+\notin S.
\end{cases}
\tag{7.97}
\]
In both constructions, the weight is constant near zero and all possible Hardy obstructions occur at one.

Define a new weight by placing a reflected copy of \(W_-\) near the left endpoint and a copy of \(W_+\) near the right endpoint. Specifically, set
\[
W(x)=
\begin{cases}
W_-(1-3x),&0<x<1/3,\\
G(x),&1/3\leq x\leq2/3,\\
W_+(3x-2),&2/3<x<1,
\end{cases}
\tag{7.98}
\]
where \(G\) is any positive continuous function satisfying
\[
G(1/3)=W_-(0),
\qquad
G(2/3)=W_+(0).
\tag{7.99}
\]
The resulting weight is bounded, continuous and positive on \((0,1)\). It extends continuously to both endpoints.

By locality of the Hardy conditions, its left-endpoint condition holds precisely for
\[
p\in A(W_-),
\tag{7.100}
\]
whereas its right-endpoint condition holds precisely for
\[
p\in A(W_+).
\tag{7.101}
\]
Indeed, reflection and affine rescaling multiply the corresponding localized Hardy quantities by a fixed positive constant and therefore preserve their vanishing.

By Theorem 5.16,
\[
\begin{aligned}
A(W)
&=
A(W_-)\cap A(W_+)\\
&=S.
\end{aligned}
\tag{7.102}
\]
This argument includes singleton sets by taking \(p_-=p_+\) and including both endpoints.

For \(S=\varnothing\), use the weight constructed in Theorem 7.5.

The proof is complete. \(\square\)
\medskip

{\bf Corollary 7.22.} For every prescribed exponent
\[
p_0\in[1,\infty],
\]
there exists a bounded continuous positive weight \(W\) such that
\[
\boxed{
W\in\mathfrak J_p(0,1)
\quad\Longleftrightarrow\quad
p=p_0.
}
\tag{7.103}
\]
In other words, a weight may admit a Jackson theorem for exactly one exponent.
\medskip

{\bf Corollary 7.23.} For every
\[
1\leq p_-<p_+\leq\infty,
\]
each of the four admissibility spectra
\[
[p_-,p_+],
\qquad
(p_-,p_+),
\qquad
[p_-,p_+),
\qquad
(p_-,p_+]
\tag{7.104}
\]
can be realized by a bounded continuous positive weight.
\medskip

Remark 7.24. Theorems 7.17 and 7.21 together provide a complete classification of the possible admissibility spectra:
\[
\boxed{
\begin{gathered}
\text{The possible admissibility spectra of}\\
\text{bounded continuous positive weights}\\
\text{are precisely the intervals in }[1,\infty],\\
\text{including the empty set and singletons.}
\end{gathered}
}
\tag{7.105}
\]
This conclusion strengthens pairwise exponent separation by describing the simultaneous behavior of a weight across the entire range of exponents.

\subsection{Boundedness without compactness}

The preceding counterexamples frequently produce unbounded weighted integration operators. We now show that the failure of a Jackson theorem may occur even when the weighted integration operator is bounded.

This distinction is important because the principal characterization concerns compactness rather than mere boundedness.
\medskip

{\bf Theorem 7.25.} There exists a bounded continuous positive weight \(W\), extending continuously to \([0,1]\), such that, for every \(1\leq p\leq\infty\),

(a) the weighted integration operator \(T_a\) is bounded on \(L_p(0,1)\);

(b) \(T_a\) is not compact on \(L_p(0,1)\);

(c) the optimal Jackson constants satisfy
\[
\boxed{
0<
\lim_{n\to\infty}\mathcal J_{n,p}(W)
<\infty.
}
\tag{7.106}
\]
{\bf Proof.} Apply Lemma 7.7 with
\[
u_j=v_j=2^{-j}
\tag{7.107}
\]
and
\[
R_j=2^j.
\tag{7.108}
\]
After multiplying both length sequences by a common constant \(\lambda>0\), the construction fits inside \((0,1)\).

For every \(1\leq p\leq\infty\),
\[
\begin{aligned}
R_j u_j^{1/q}v_j^{1/p}
&=
2^j(\lambda2^{-j})^{1/q}
(\lambda2^{-j})^{1/p}\\
&=\lambda.
\end{aligned}
\tag{7.109}
\]
It follows from Lemma 7.7 that
\[
\lambda
\leq
\mathcal H_p^+(b_j;W)
\leq
C(1-b_j+\lambda).
\tag{7.110}
\]
In particular, the localized Hardy quantities remain bounded, but do not tend to zero.

The weight is constant near the left endpoint. Choose \(a\) in this constant region. The contribution of integration from \(a\) to the beginning of the valley construction is bounded because \(W\) is bounded and bounded away from zero on that portion of the interval.

The remaining contribution is bounded by (7.53), since
\[
\sup_j R_j u_j^{1/q}v_j^{1/p}
=\lambda.
\]
Thus \(T_a\) is bounded on \(L_p(0,1)\).

On the other hand, (7.110) and the compactness characterization of Theorem 3.7 show that \(T_a\) is not compact.

Since the operator is bounded, approximation by the constant polynomial \(P=f(a)\) gives
\[
E_n(f)_{W,p}
\leq
\|(f-f(a))W\|_p
\leq
\|T_a\|_{p\to p}\|f'W\|_p.
\tag{7.111}
\]
Hence
\[
\mathcal J_{n,p}(W)
\leq
\|T_a\|_{p\to p}<\infty.
\tag{7.112}
\]
The sequence \(\{\mathcal J_{n,p}(W)\}\) is nonincreasing and nonnegative, so its limit exists.

If this limit were zero, Theorem 5.16 would imply compactness of \(T_a\), contradicting (7.110).

Therefore,
\[
0<
\lim_{n\to\infty}\mathcal J_{n,p}(W)
<\infty.
\]
This proves all three assertions. \(\square\)
\medskip

{\bf Remark 7.26} Theorem 7.25 distinguishes three different phenomena:
\begin{itemize}
\item Failure of boundedness of the weighted integration operator.
\item Boundedness without compactness.
\item Compactness and the existence of vanishing Jackson constants.
\end{itemize}

The second possibility is particularly significant. It shows that the existence of a weighted Poincaré inequality
\[
\|(f-f(a))W\|_p
\leq
C\|f'W\|_p
\tag{7.113}
\]
does not imply the existence of a Jackson theorem with constants tending to zero.

\subsection{Quantitative obstructions at critical exponents}

We now examine more closely the behavior at a critical exponent in the constructions of Theorems 7.9 and 7.11.

For a weight satisfying the hypotheses of Lemma 7.7, define
\[
D_p(j)
=
\sup_{k\geq j}
R_k u_k^{1/q}v_k^{1/p}.
\tag{7.114}
\]
Then
\[
D_p(j)
\leq
\mathcal H_p^+(b_j;W)
\leq
1-b_j+3D_p(j).
\tag{7.115}
\]
Since \(D_p(j)\) is nonincreasing, the extended limit
\[
D_p=\lim_{j\to\infty}D_p(j)
\tag{7.116}
\]
exists and satisfies
\[
D_p
=
\limsup_{j\to\infty}
R_j u_j^{1/q}v_j^{1/p}.
\tag{7.117}
\]
We therefore obtain the following result.
\medskip

{\bf Proposition 7.27.} For the weights constructed in Lemma 7.7, the right-endpoint defect
\[
\Lambda_p^+
=
\lim_{b\to1^-}\mathcal H_p^+(b;W)
\tag{7.118}
\]
satisfies
\[
\boxed{
D_p\leq\Lambda_p^+\leq3D_p.
}
\tag{7.119}
\]
In particular:

(a) If \(D_p=0\), then \(W\) admits an \(L_p\) Jackson theorem.

(b) If \(0<D_p<\infty\), then the weighted integration operator is bounded but not compact.

(c) If \(D_p=\infty\), then the weighted integration operator is unbounded.
\medskip

{\bf Proof.} Letting \(j\to\infty\) in (7.115) gives (7.119).

Part (a) follows from Theorem 5.16.

For part (b), the finiteness of \(D_p\) implies boundedness of the sequence
\[
R_j u_j^{1/q}v_j^{1/p}.
\]
The operator estimate (7.53), together with boundedness on the initial portion of the interval, establishes boundedness of \(T_a\).

The positivity of \(\Lambda_p^+\) excludes compactness.

Finally, if \(D_p=\infty\), the lower Hardy estimate implies that the localized weighted integration operators have infinite norm. Hence the full weighted integration operator is unbounded. \(\square\)
\medskip

{\bf Corollary 7.28.} For the weight constructed in Theorem 7.9, the following trichotomy holds:
\[
\boxed{
\begin{array}{ll}
p>p_0:&T_a\text{ is compact},\\[1mm]
p=p_0:&T_a\text{ is bounded but not compact},\\[1mm]
p<p_0:&T_a\text{ is unbounded}.
\end{array}
}
\tag{7.120}
\]
For the weight constructed in Theorem 7.11, the corresponding trichotomy is
\[
\boxed{
\begin{array}{ll}
p<p_0:&T_a\text{ is compact},\\[1mm]
p=p_0:&T_a\text{ is bounded but not compact},\\[1mm]
p>p_0:&T_a\text{ is unbounded}.
\end{array}
}
\tag{7.121}
\]
{\bf Proof.} These statements follow from the explicit formulas (7.61) and (7.68), respectively, and Proposition 7.27. \(\square\)

Thus the critical exponent in these examples marks a genuine transition between compactness and unboundedness, with bounded noncompact behavior at the transition itself.
\subsection{Summary of the counterexamples}
We collect the principal constructions in the following tables.
\medskip

Counterexamples and prescribed admissibility spectra.
\begin{itemize}
\item Result	Admissibility spectrum \(A(W)\)
\item Theorem 7.3	\(\varnothing\)
\item Theorem 7.5	\(\varnothing\), with \(W\in C[0,1]\)
\item Theorem 7.9	\((p_0,\infty]\)
\item Theorem 7.11	\([1,p_0)\)
\item Theorem 7.15(a)	\([p_0,\infty]\)
\item Theorem 7.15(b)	\([1,p_0]\)
\item Theorem 7.21	Any interval in \([1,\infty]\)
\item Corollary 7.22	\(\{p_0\}\)
\end{itemize}

All the weights above are bounded and continuous on the open interval and strictly positive there. Except for the particular construction in Theorem 7.3, they may be chosen to extend continuously to the closed interval.
\medskip

Operator behavior in terms of the valley-plateau parameters.

Let
\[
D_p=
\limsup_{j\to\infty}
R_j u_j^{1/q}v_j^{1/p}.
\]
\begin{itemize}
\item Condition	Weighted integration operator	Jackson property
\item \(D_p=0\)	Compact	Holds
\item \(0<D_p<\infty\)	Bounded but not compact	Fails
\item \(D_p=\infty\)	Unbounded	Fails
\end{itemize}

For the weights constructed in Lemma 7.7, the single numerical quantity \(D_p\) determines the qualitative behavior of the weighted integration operator and the existence of a Jackson theorem.

\subsection{Concluding observations}

The results of this section establish that the finite-interval setting retains much of the complexity of weighted Jackson approximation on the real line.

Even when the weight is bounded and extends continuously to the closed interval, the existence of an \(L_p\) Jackson theorem is not automatic.

The essential obstruction is the presence of sufficiently deep valleys followed by regions on which the weight is substantially larger. The interaction between the depth and lengths of these regions is measured by
\[
R_j u_j^{1/q}v_j^{1/p}.
\tag{7.122}
\]
By prescribing these parameters, one can construct weights with sharply contrasting approximation properties.

The principal conclusions of this section are:
\begin{itemize}
\item[(1)]  Continuity, positivity and integrability of a weight do not suffice for Jackson approximation.
\item[(2)]. For distinct exponents \(p\) and \(r\), the classes \(\mathfrak J_p(I)\) and \(\mathfrak J_r(I)\) are incomparable.
\item[(3)]. For a fixed weight, admissibility interpolates between exponents.
\item[(4)]. Every interval of admissible exponents can be realized by a bounded continuous positive weight.
\item[(5)]. Boundedness of the weighted integration operator is strictly weaker than compactness and the existence of vanishing Jackson constants.
\end{itemize}
In particular, Theorems 7.17 and 7.21 provide a complete description of the possible dependence of Jackson admissibility on the exponent.

Together with Theorem 5.16, these results demonstrate that the localized Hardy formulation is not merely a criterion for admissibility. It also provides a constructive framework for designing weights with prescribed approximation-theoretic properties.

The remaining question concerns weights that do not satisfy the standing assumption
\[
W\in L_p(c,d).
\tag{7.123}
\]
Such weights introduce additional difficulties because algebraic polynomials need not belong to the corresponding weighted space. Endpoint interpolation and prescribed orders of polynomial vanishing become essential.

In the next section, we investigate these difficulties and consider extensions of the principal characterization to weights with nonintegrable endpoint singularities.

\section{Nonintegrable weights, endpoint interpolation and extensions of the principal characterization}
\cite{C,EE1,K,KP,M,OK,R}. Throughout the preceding sections, we have imposed the standing assumption
\[
W\in L_p(c,d).
\tag{8.1}
\]
This assumption ensures that every algebraic polynomial belongs to the corresponding weighted Lebesgue space. It also permits the reduction of the Jackson problem to compactness of the weighted integration operator.

However, on a finite interval, there exist important classes of weights that do not satisfy (8.1). Examples include weights with algebraic endpoint singularities, such as
\[
W(x)=(x-c)^{-\alpha}(d-x)^{-\beta},
\qquad \alpha,\beta\geq0.
\tag{8.2}
\]
For such weights, the polynomial approximants may be required to interpolate the function at one or both endpoints. Moreover, the difference between the function and its approximating polynomial may need to vanish to a prescribed order.

The purpose of this section is to remove the integrability assumption and develop a more general characterization of weights admitting \(L_p\) Jackson theorems.

The resulting characterization involves three ingredients:
\begin{itemize}
\item The existence of finite polynomial orders that compensate for the endpoint singularities.
\item Appropriate forward or reverse localized Hardy conditions.
\item Compatibility of the polynomial degree with the necessary endpoint interpolation conditions.
\end{itemize}

\subsection{Formulation of the unrestricted Jackson problem}
Let \(I=(c,d)\), where
\[
-\infty<c<d<\infty,
\]
and suppose that
\[
W\in C(I),
\qquad W(x)>0,\quad x\in I.
\tag{8.3}
\]
We no longer assume that \(W\in L_p(I)\).

As before, define
\[
E_n(f)_{W,p}
=
\inf_{P\in\mathcal P_n}
\|(f-P)W\|_{L_p(I)},
\tag{8.4}
\]
where the norm is allowed to take the value \(+\infty\).

Let
\[
D_p(W)
=
\left\{
f\in AC_{\mathrm{loc}}(I):
f'W\in L_p(I)
\right\}.
\tag{8.5}
\]
{\bf Definition 8.1.} We say that \(W\) admits an eventual \(L_p\) Jackson theorem if there exist an integer \(n_0\geq0\) and positive constants \(\eta_{n,p}\), \(n\geq n_0\), satisfying
\[
\lim_{n\to\infty}\eta_{n,p}=0,
\tag{8.6}
\]
such that
\[
\boxed{
E_n(f)_{W,p}
\leq
\eta_{n,p}\|f'W\|_{L_p(I)},
\qquad f\in D_p(W),
}
\tag{8.7}
\]
for every \(n\geq n_0\).

The distinction between an eventual Jackson theorem and a Jackson theorem valid for every \(n\geq1\) is necessary in the nonintegrable setting. Indeed, endpoint interpolation may require polynomials of a certain minimum degree.

We shall determine this minimum degree explicitly.

\subsection{Endpoint singularity indices}

Fix \(a\in(c,d)\).
\medskip

{\bf Definition 8.2.} The left and right endpoint singularity indices of \(W\), relative to \(p\), are defined by
\[
\boxed{
k_c=
\min\left\{
k\in\mathbb N_0:
(x-c)^kW(x)\in L_p(c,a)
\right\},
}
\tag{8.8}
\]
and
\[
\boxed{
k_d=
\min\left\{
k\in\mathbb N_0:
(d-x)^kW(x)\in L_p(a,d)
\right\}.
}
\tag{8.9}
\]
If the corresponding set is empty, the index is defined to be infinity.

These indices are independent of the choice of \(a\), since \(W\) is continuous and positive on every compact subinterval of \(I\).

In particular,
\[
k_c=0
\quad\Longleftrightarrow\quad
W\in L_p(c,a),
\tag{8.10}
\]
and
\[
k_d=0
\quad\Longleftrightarrow\quad
W\in L_p(a,d).
\tag{8.11}
\]
When both indices are finite, define
\[
S(x)=(x-c)^{k_c}(d-x)^{k_d}.
\tag{8.12}
\]
Then
\[
SW\in L_p(I).
\tag{8.13}
\]
The polynomial \(S\) describes the vanishing required of polynomials belonging to the weighted space.
\medskip

{\bf Lemma 8.3.} Suppose that \(k_c,k_d<\infty\). For an algebraic polynomial \(P\), the following assertions are equivalent:

(a) \(PW\in L_p(I)\).

(b) \(P\) is divisible by \(S\).

(c) The endpoint conditions
\[
P^{(j)}(c)=0,
\qquad 0\leq j<k_c,
\tag{8.14}
\]
and
\[
P^{(j)}(d)=0,
\qquad 0\leq j<k_d,
\tag{8.15}
\]
hold.
\medskip

{\bf Proof.} Suppose that \(P\not\equiv0\) has a zero of order \(m\) at \(c\). Then
\[
P(x)=(x-c)^mQ(x),
\qquad Q(c)\neq0.
\]
Consequently,
\[
|P(x)|\asymp(x-c)^m
\]
in a sufficiently small right neighborhood of \(c\).

By the definition of \(k_c\),
\[
PW\in L_p(c,a)
\quad\Longleftrightarrow\quad
m\geq k_c.
\]
The analogous argument at \(d\) gives the condition that the order of vanishing at \(d\) be at least \(k_d\).

Thus \(PW\in L_p(I)\) if and only if \(S\) divides \(P\). The equivalence with (8.14) and (8.15) is immediate. \(\square\)
\medskip

{\bf Corollary 8.4.} For \(n\geq k_c+k_d\),
\[
\boxed{
\{P\in\mathcal P_n:PW\in L_p(I)\}
=
S\mathcal P_{n-k_c-k_d}.
}
\tag{8.16}
\]
For \(n<k_c+k_d\), the only polynomial in this set is the zero polynomial.
\medskip

{\bf Proposition 8.5.} If \(W\) admits an eventual \(L_p\) Jackson theorem, then
\[
\boxed{k_c<\infty,\qquad k_d<\infty.}
\tag{8.17}
\]
{\bf Proof.} Suppose, for example, that \(k_c=\infty\).

Choose a nonzero function
\[
f\in C_c^\infty(I).
\]
Since \(f\) has compact support,
\[
fW\in L_p(I),
\qquad
f'W\in L_p(I).
\]
If a polynomial \(P\) satisfies
\[
(f-P)W\in L_p(I),
\]
then necessarily \(PW\in L_p(I)\).

However, the assumption \(k_c=\infty\) implies that no nonzero polynomial has this property.

Consequently, the only polynomial producing a finite approximation error is \(P=0\). Therefore,
\[
E_n(f)_{W,p}=\|fW\|_p>0
\]
for every \(n\).

This contradicts (8.6) and (8.7). The proof for \(k_d\) is identical. \(\square\)

\subsection{Endpoint traces and Hermite interpolation}

At an endpoint where \(W\) is nonintegrable, the Jackson inequality imposes additional restrictions on the reciprocal weight.
\medskip

{\bf Proposition 8.6.} Suppose that \(W\) admits an eventual \(L_p\) Jackson theorem.

If \(k_c>0\), then
\[
\boxed{
W^{-1}\in L_q(c,a).
}
\tag{8.18}
\]
Similarly, if \(k_d>0\), then
\[
\boxed{
W^{-1}\in L_q(a,d).
}
\tag{8.19}
\]
Here \(q\) denotes the conjugate exponent of \(p\).
\medskip

{\bf Proof.} We prove (8.18).

Consider functions \(f\in D_p(W)\) satisfying
\[
f(a)=0,
\qquad
\|f'W\|_p\leq1,
\tag{8.20}
\]
and whose derivatives vanish outside a compact subinterval of \(I\).

Such functions are constant in sufficiently small neighborhoods of both endpoints.

Fix a degree \(N\) for which the Jackson inequality holds. For each such \(f\), choose \(P_f\in\mathcal P_N\) satisfying
\[
\|(f-P_f)W\|_p
\leq \eta_{N,p}+1.
\tag{8.21}
\]
On a fixed compact interval \(J\subset I\) containing \(a\), Hölder's inequality gives
\[
|f(x)|
\leq
\|W^{-1}\|_{L_q(J)},
\qquad x\in J.
\tag{8.22}
\]
Hence
\[
\|P_fW\|_{L_p(J)}
\leq
\|W\|_{L_p(J)}
\|W^{-1}\|_{L_q(J)}
+\eta_{N,p}+1.
\tag{8.23}
\]
By equivalence of norms on the finite-dimensional space \(\mathcal P_N\), the coefficients of \(P_f\) are uniformly bounded. In particular,
\[
|P_f(c)|\leq C_N.
\tag{8.24}
\]
Because \(f\) is constant near \(c\) and \(W\notin L_p(c,a)\), finiteness of the approximation error implies
\[
P_f(c)=f(c).
\tag{8.25}
\]
Thus
\[
|f(c)|\leq C_N.
\tag{8.26}
\]
Now let \(g\) be supported in a compact subinterval of \((c,a)\), with \(\|g\|_p\leq1\), and define
\[
f_g(x)=\int_a^x\frac{g(t)}{W(t)}\,dt.
\tag{8.27}
\]
Then \(f_g\) satisfies (8.20), and
\[
f_g(c)=-\int_c^a\frac{g(t)}{W(t)}\,dt.
\]
Consequently,
\[
\left|
\int_c^a\frac{g(t)}{W(t)}\,dt
\right|
\leq C_N.
\tag{8.28}
\]
By Lebesgue-space duality, applied first on compact subintervals and then by exhaustion,
\[
\|W^{-1}\|_{L_q(c,a)}\leq C_N.
\]
This argument includes \(p=1\) and \(p=\infty\). Reflection proves (8.19). \(\square\)
\medskip

{\bf Corollary 8.7.}  If \(W\) admits an eventual \(L_p\) Jackson theorem and \(k_c>0\), then every \(f\in D_p(W)\) possesses a finite trace \(f(c)\).

Moreover,
\[
|f(c)-f(a)|
\leq
\|W^{-1}\|_{L_q(c,a)}
\|f'W\|_{L_p(c,a)}.
\tag{8.29}
\]
An analogous assertion holds at \(d\) whenever \(k_d>0\).
\medskip

{\bf Proof.} By Hölder's inequality,
\[
\int_c^a|f'(t)|\,dt
\leq
\|f'W\|_{L_p(c,a)}
\|W^{-1}\|_{L_q(c,a)}
<\infty.
\]
Thus \(f\) possesses a finite endpoint limit, and (8.29) follows from the fundamental theorem of calculus. \(\square\)
\medskip

Hermite interpolation polynomials.
\medskip

Suppose that \(k_c,k_d<\infty\), and that the traces at all nonintegrable endpoints exist.

When \(k_c,k_d>0\), let \(R_f\) denote the unique polynomial of degree at most \(k_c+k_d-1\) satisfying
\[
R_f(c)=f(c),
\tag{8.30}
\]
\[
R_f^{(j)}(c)=0,
\qquad 1\leq j<k_c,
\tag{8.31}
\]
\[
R_f(d)=f(d),
\tag{8.32}
\]
and
\[
R_f^{(j)}(d)=0,
\qquad 1\leq j<k_d.
\tag{8.33}
\]
If only the left endpoint is nonintegrable, set
\[
R_f(x)=f(c).
\tag{8.34}
\]
If only the right endpoint is nonintegrable, set
\[
R_f(x)=f(d).
\tag{8.35}
\]
If both endpoints are integrable, we may take
\[
R_f(x)=0.
\tag{8.36}
\]
These polynomials provide the natural correction for endpoint singularities.

Notice that the conditions on higher derivatives in (8.31) and (8.33) are imposed on the polynomial. We do not assume that the corresponding higher derivatives of \(f\) exist.
\subsection{Forward and reverse localized Hardy conditions}

At an integrable endpoint, the appropriate Hardy operator integrates from an interior point toward the endpoint.

At a nonintegrable endpoint, the natural direction of integration is reversed: integration begins at the endpoint itself, after subtracting the endpoint trace.

This distinction leads to the following definitions.
\medskip

{\bf Definition 8.8.} The forward localized Hardy quantities are
\[
\mathcal F_{p,c}(b)
=
\sup_{c<x<b}
\|W\|_{L_p(c,x)}
\|W^{-1}\|_{L_q(x,b)},
\tag{8.37}
\]
and
\[
\mathcal F_{p,d}(b)
=
\sup_{b<x<d}
\|W\|_{L_p(x,d)}
\|W^{-1}\|_{L_q(b,x)}.
\tag{8.38}
\]
These are precisely the quantities denoted previously by \(\mathcal H_p^-(b)\) and \(\mathcal H_p^+(b)\), respectively.

The reverse localized Hardy quantities are defined by
\[
\boxed{
\mathcal R_{p,c}(b)
=
\sup_{c<x<b}
\|W\|_{L_p(x,b)}
\|W^{-1}\|_{L_q(c,x)}
}
\tag{8.39}
\]
and
\[
\boxed{
\mathcal R_{p,d}(b)
=
\sup_{b<x<d}
\|W\|_{L_p(b,x)}
\|W^{-1}\|_{L_q(x,d)}.
}
\tag{8.40}
\]
The distinction between the forward and reverse quantities is essential.
\medskip

{\bf Lemma 8.9.} Suppose that \(\mathcal R_{p,c}(b)<\infty\). Then
\[
W^{-1}\in L_q(c,b).
\tag{8.41}
\]
Furthermore, for every \(f\in D_p(W)\),
\[
\boxed{
\|(f-f(c))W\|_{L_p(c,b)}
\leq
K_p\mathcal R_{p,c}(b)
\|f'W\|_{L_p(c,b)},
}
\tag{8.42}
\]
where
\[
K_p=
\begin{cases}
p^{1/p}q^{1/q},&1<p<\infty,\\
1,&p=1,\infty.
\end{cases}
\tag{8.43}
\]
Similarly, if \(\mathcal R_{p,d}(b)<\infty\), then
\[
\boxed{
\|(f-f(d))W\|_{L_p(b,d)}
\leq
K_p\mathcal R_{p,d}(b)
\|f'W\|_{L_p(b,d)}.
}
\tag{8.44}
\]
{\bf Proof.} Fix \(x_0\in(c,b)\). Since
\[
0<\|W\|_{L_p(x_0,b)}<\infty,
\]
finiteness of \(\mathcal R_{p,c}(b)\) implies
\[
\|W^{-1}\|_{L_q(c,x_0)}<\infty.
\]
Local continuity and positivity of \(W\) then give (8.41).

Consequently, \(f(c)\) exists and
\[
f(x)-f(c)
=
\int_c^x f'(t)\,dt.
\tag{8.45}
\]
Writing \(g=f'W\), we obtain
\[
(f(x)-f(c))W(x)
=
W(x)\int_c^x\frac{g(t)}{W(t)}\,dt.
\tag{8.46}
\]
The classical weighted Hardy inequality on \((c,b)\) gives
\[
\left\|
W(x)\int_c^x\frac{g(t)}{W(t)}\,dt
\right\|_{L_p(c,b)}
\leq
K_p\mathcal R_{p,c}(b)\|g\|_{L_p(c,b)}.
\]
This proves (8.42). The right-endpoint assertion follows by reflection. \(\square\)
\medskip

{\bf Remark 8.10.} At an integrable left endpoint, the natural approximation is by the interior value \(f(b)\):
\[
\|(f-f(b))W\|_{L_p(c,b)}
\leq
K_p\mathcal F_{p,c}(b)
\|f'W\|_{L_p(c,b)}.
\tag{8.47}
\]
At a nonintegrable left endpoint, the natural approximation is instead by the trace \(f(c)\), as in (8.42).

The analogous distinction holds at the right endpoint.
\subsection{The unrestricted characterization theorem}

We are now in a position to state the general characterization without assuming that \(W\in L_p(I)\).
\medskip

{\bf Theorem 8.11.} Let \(I=(c,d)\) be a finite interval, let \(1\leq p\leq\infty\), and suppose that \(W\) is continuous and strictly positive on \(I\).

Then \(W\) admits an eventual \(L_p\) Jackson theorem if and only if the following three conditions hold.

(a) Finite endpoint singularity indices:
\[
\boxed{k_c<\infty,\qquad k_d<\infty.}
\tag{8.48}
\]
(b) Left-endpoint Hardy condition:

If \(k_c=0\), then
\[
\boxed{
\lim_{b\to c^+}\mathcal F_{p,c}(b)=0.
}
\tag{8.49}
\]
If \(k_c>0\), then
\[
\boxed{
\lim_{b\to c^+}\mathcal R_{p,c}(b)=0.
}
\tag{8.50}
\]
(c) Right-endpoint Hardy condition:

If \(k_d=0\), then
\[
\boxed{
\lim_{b\to d^-}\mathcal F_{p,d}(b)=0.
}
\tag{8.51}
\]
If \(k_d>0\), then
\[
\boxed{
\lim_{b\to d^-}\mathcal R_{p,d}(b)=0.
}
\tag{8.52}
\]
Thus the direction of the localized Hardy condition at each endpoint is determined by whether the weight is integrable there.
\medskip

{\bf Proof of sufficiency.}
\medskip

Suppose that conditions (a)–(c) hold.

Fix \(a\in I\), and consider the normalized class
\[
\mathcal B_{p,a}
=
\left\{
f\in D_p(W):
f(a)=0,\ \|f'W\|_p\leq1
\right\}.
\tag{8.53}
\]
By Lemma 8.9, the traces at all nonintegrable endpoints exist. Furthermore, these traces are uniformly bounded over \(\mathcal B_{p,a}\).

Let \(R_f\) denote the Hermite interpolation polynomial defined in (8.30)–(8.36).

Since the coefficients of \(R_f\) depend linearly on the endpoint traces, they are uniformly bounded over \(\mathcal B_{p,a}\).

We first establish that
\[
(f-R_f)W\in L_p(I).
\tag{8.54}
\]
At an integrable endpoint, this follows from the forward Hardy inequality and the integrability of \(W\).

At a nonintegrable left endpoint, write
\[
f-R_f
=
(f-f(c))+(f(c)-R_f).
\tag{8.55}
\]
By Lemma 8.9,
\[
(f-f(c))W\in L_p(c,b)
\]
for \(b\) sufficiently close to \(c\).

Moreover, the Hermite interpolation conditions give
\[
f(c)-R_f(x)=O((x-c)^{k_c}).
\tag{8.56}
\]
By the definition of \(k_c\),
\[
(f(c)-R_f)W\in L_p(c,b).
\tag{8.57}
\]
The same argument applies at a nonintegrable right endpoint. This proves (8.54).
Endpoint truncation
Choose
\[
c<u<a<v<d.
\tag{8.58}
\]
We construct a continuous function \(f_{u,v}\) which agrees with \(f\) on \([u,v]\), is constant near each endpoint, and satisfies the appropriate endpoint conditions.

At an integrable left endpoint, define
\[
f_{u,v}(x)=f(u),
\qquad c<x<u.
\tag{8.59}
\]
At a nonintegrable left endpoint, choose a continuous cutoff function \(\chi_u\) satisfying
\[
0\leq\chi_u\leq1,
\]
\[
\chi_u(x)=0
\quad\text{for }c<x\leq\frac{c+u}{2},
\]
and
\[
\chi_u(u)=1.
\]
Set
\[
f_{u,v}(x)
=
f(c)+\chi_u(x)(f(x)-f(c)),
\qquad c<x<u.
\tag{8.60}
\]
Use the corresponding construction at the right endpoint.

For convenience, define
\[
\mathcal D_{p,c}(u)
=
\begin{cases}
\mathcal F_{p,c}(u),&k_c=0,\\
\mathcal R_{p,c}(u),&k_c>0,
\end{cases}
\tag{8.61}
\]
and
\[
\mathcal D_{p,d}(v)
=
\begin{cases}
\mathcal F_{p,d}(v),&k_d=0,\\
\mathcal R_{p,d}(v),&k_d>0.
\end{cases}
\tag{8.62}
\]
The forward and reverse Hardy inequalities imply
\[
\boxed{
\|(f-f_{u,v})W\|_p
\leq
K_p\max\{
\mathcal D_{p,c}(u),
\mathcal D_{p,d}(v)
\}
\|f'W\|_p.
}
\tag{8.63}
\]
By the assumed endpoint conditions, the right-hand side tends to zero uniformly over \(f\in\mathcal B_{p,a}\) as
\[
u\to c^+,
\qquad
v\to d^-.
\tag{8.64}
\]
Compactness of the truncated family
Recall that
\[
S(x)=(x-c)^{k_c}(d-x)^{k_d}.
\]
Define
\[
G_{f,u,v}(x)
=
\frac{f_{u,v}(x)-R_f(x)}{S(x)}.
\tag{8.65}
\]
Since \(f_{u,v}\) is constant near every nonintegrable endpoint and \(R_f\) satisfies the corresponding Hermite interpolation conditions, the apparent endpoint singularities in (8.65) are removable.

Consequently,
\[
G_{f,u,v}\in C[c,d].
\tag{8.66}
\]
We claim that, for fixed \(u,v\), the family
\[
\mathcal G_{u,v}
=
\{G_{f,u,v}:f\in\mathcal B_{p,a}\}
\tag{8.67}
\]
is relatively compact in \(L_p(SW;I)\), where
\[
\|G\|_{L_p(SW;I)}
=
\|GSW\|_{L_p(I)}.
\tag{8.68}
\]
To see this, choose a compact interval \(J\subset I\) containing \([u,v]\) and both cutoff transition regions.

On \(J\), the weight \(W\) is bounded away from zero. Therefore,
\[
\|f'\|_{L_p(J)}
\leq
\frac{1}{\min_J W},
\tag{8.69}
\]
uniformly over the normalized class.

Also, the functions \(f\) are uniformly bounded on \(J\).

For \(p<\infty\), the compact embedding of \(W^{1,p}(J)\) into \(L_p(J)\) gives relative compactness of the restrictions of \(f\) to \(J\).

For \(p=\infty\), the Arzelà–Ascoli theorem gives relative compactness in the uniform norm.

Passing to subsequences, the finitely many endpoint traces, interior truncation values and coefficients of \(R_f\) also converge.

Outside \(J\), the functions \(f_{u,v}\) are constant, and the quotients in (8.65) belong to finite-dimensional families of continuous functions on the corresponding endpoint intervals. Their coefficients converge along the selected subsequence.

Since \(SW\in L_p(I)\), these endpoint contributions converge in \(L_p(SW;I)\).

This proves the claimed relative compactness.
Polynomial approximation
By the Weierstrass approximation theorem, every \(G\in C[c,d]\) can be approximated uniformly by algebraic polynomials.

Because \(SW\in L_p(I)\),
\[
\|(G-Q)SW\|_p
\leq
\|G-Q\|_\infty\|SW\|_p.
\tag{8.70}
\]
It follows from relative compactness and the finite-net argument of Lemma 3.14 that
\[
\lim_{m\to\infty}
\sup_{f\in\mathcal B_{p,a}}
\inf_{Q\in\mathcal P_m}
\|(G_{f,u,v}-Q)SW\|_p
=0.
\tag{8.71}
\]
For such a polynomial \(Q\), define
\[
P=R_f+SQ.
\tag{8.72}
\]
Then
\[
(f_{u,v}-P)W
=
(G_{f,u,v}-Q)SW.
\tag{8.73}
\]
Hence
\[
\begin{aligned}
\|(f-P)W\|_p
\leq{}&
\|(f-f_{u,v})W\|_p\\
&+\|(G_{f,u,v}-Q)SW\|_p.
\end{aligned}
\tag{8.74}
\]
Given \(\varepsilon>0\), first choose \(u,v\) so that the first term is less than \(\varepsilon/2\), uniformly over the normalized class.

Then choose \(m\) sufficiently large that the second term is less than \(\varepsilon/2\).

Since
\[
\deg P
\leq
\max\{\deg R_f,m+k_c+k_d\},
\tag{8.75}
\]
we obtain
\[
\lim_{n\to\infty}
\sup_{f\in\mathcal B_{p,a}}
E_n(f)_{W,p}=0.
\tag{8.76}
\]
Normalization by \(\|f'W\|_p\), together with invariance under addition of constants, now establishes the eventual Jackson inequality.

This proves sufficiency.
\medskip

Proof of necessity.
\medskip

Suppose that \(W\) admits an eventual \(L_p\) Jackson theorem.

By Proposition 8.5, both endpoint singularity indices are finite. Proposition 8.6 also establishes reciprocal integrability at every nonintegrable endpoint.

It remains to prove the appropriate localized Hardy conditions.

Consider the subclass
\[
\mathcal B_{p,a}^{\,0}
=
\left\{
f\in\mathcal B_{p,a}:
f'\text{ vanishes outside a compact subinterval of }I
\right\}.
\tag{8.77}
\]
Every function in this class is constant near both endpoints.

Define the residual family
\[
\mathcal K^0
=
\left\{
(f-R_f)W:
f\in\mathcal B_{p,a}^{\,0}
\right\}.
\tag{8.78}
\]
For these functions,
\[
(f-R_f)W\in L_p(I),
\]
by the definition of the singularity indices.

We first prove that \(\mathcal K^0\) is relatively compact in \(L_p(I)\).

For every sufficiently large \(n\), choose \(P_{n,f}\in\mathcal P_n\) such that
\[
\|(f-P_{n,f})W\|_p
\leq2\eta_{n,p}.
\tag{8.79}
\]
At every nonintegrable endpoint, finiteness of this error forces \(P_{n,f}\) to satisfy the same Hermite interpolation conditions as \(R_f\), because \(f\) is constant near that endpoint.

Thus, by Lemma 8.3,
\[
P_{n,f}-R_f=SQ_{n,f}
\tag{8.80}
\]
for an algebraic polynomial \(Q_{n,f}\).

Consequently,
\[
\|(f-R_f)W-SQ_{n,f}W\|_p
\leq2\eta_{n,p}.
\tag{8.81}
\]
For fixed \(n\), the coefficients of \(P_{n,f}\) are uniformly bounded by the interior norm argument used in Proposition 8.6.

The coefficients of \(R_f\) are also uniformly bounded, because the endpoint traces are uniformly bounded.

Therefore, the family
\[
\{(P_{n,f}-R_f)W:f\in\mathcal B_{p,a}^{\,0}\}
\]
is a bounded subset of a finite-dimensional subspace of \(L_p(I)\).

Since \(\eta_{n,p}\to0\), (8.81) implies that \(\mathcal K^0\) is totally bounded, and hence relatively compact.

We now use this compactness to recover the endpoint Hardy conditions.
Necessity at an integrable endpoint
Suppose that \(k_c=0\).

Let \(b<a\), and let \(g\) have compact support in \((c,b)\), with
\[
\|g\|_p\leq1.
\]
Define
\[
f_g(x)=
\begin{cases}
-\displaystyle\int_x^b\frac{g(t)}{W(t)}\,dt,
&c<x<b,\\[3mm]
0,&b\leq x<d.
\end{cases}
\tag{8.82}
\]
Then
\[
f_g\in\mathcal B_{p,a}^{\,0}.
\]
All its traces at nonintegrable endpoints are zero. Consequently,
\[
R_{f_g}=0.
\]
Thus \(f_gW\in\mathcal K^0\).

As \(b\to c^+\), these functions vanish pointwise at every fixed interior point, uniformly with respect to the choice of \(g\).

Relative compactness therefore implies
\[
\lim_{b\to c^+}
\sup_{\substack{\|g\|_p\leq1\\
\operatorname{supp}g\Subset(c,b)}}
\left\|
W(x)\int_x^b\frac{g(t)}{W(t)}\,dt
\right\|_{L_p(c,b)}
=0.
\tag{8.83}
\]
Indeed, otherwise a sequence with norms bounded below would possess a norm-convergent subsequence whose limit must be zero.

The lower bound in the weighted Hardy inequality, obtained by testing on compactly supported functions and exhausting the integration interval, gives
\[
\mathcal F_{p,c}(b)
\leq
\sup_{\substack{\|g\|_p\leq1\\
\operatorname{supp}g\Subset(c,b)}}
\left\|
W(x)\int_x^b\frac{g(t)}{W(t)}\,dt
\right\|_{L_p(c,b)}.
\tag{8.84}
\]
Consequently,
\[
\lim_{b\to c^+}\mathcal F_{p,c}(b)=0.
\tag{8.85}
\]
Necessity at a nonintegrable endpoint
Suppose now that \(k_c>0\).

Let \(g\) have compact support in \((c,b)\), where \(b<a\), and suppose that \(\|g\|_p\leq1\).

Define
\[
A_g=\int_c^b\frac{g(t)}{W(t)}\,dt
\tag{8.86}
\]
and
\[
f_g(x)=
\begin{cases}
\displaystyle\int_c^x\frac{g(t)}{W(t)}\,dt-A_g,
&c<x<b,\\[3mm]
0,&b\leq x<d.
\end{cases}
\tag{8.87}
\]
Then
\[
f_g(c)=-A_g,
\qquad f_g(a)=0.
\]
Let \(H_c\) denote the fixed Hermite polynomial associated with unit trace at \(c\) and zero trace at any other nonintegrable endpoint.

Thus
\[
H_c(c)=1,
\qquad
H_c(x)-1=O((x-c)^{k_c}),
\tag{8.88}
\]
and
\[
R_{f_g}=-A_gH_c.
\tag{8.89}
\]
For \(c<x<b\), we therefore have
\[
\begin{aligned}
(f_g-R_{f_g})(x)
={}&
\int_c^x\frac{g(t)}{W(t)}\,dt\\
&+A_g(H_c(x)-1).
\end{aligned}
\tag{8.90}
\]
It follows that
\[
\begin{aligned}
&\left\|
W(x)\int_c^x\frac{g(t)}{W(t)}\,dt
\right\|_{L_p(c,b)}\\
&\quad\leq
\|(f_g-R_{f_g})W\|_{L_p(c,b)}\\
&\qquad+
|A_g|\|(H_c-1)W\|_{L_p(c,b)}.
\end{aligned}
\tag{8.91}
\]
We distinguish two cases.

Case (i): \(1\leq p<\infty\).

Relative compactness of \(\mathcal K^0\) implies uniform absolute continuity of its \(L_p\) norms. Hence
\[
\lim_{b\to c^+}
\sup_g
\|(f_g-R_{f_g})W\|_{L_p(c,b)}
=0.
\tag{8.92}
\]
Furthermore,
\[
|A_g|
\leq
\|W^{-1}\|_{L_q(c,a)},
\tag{8.93}
\]
and
\[
(H_c-1)W\in L_p(c,a).
\]
Therefore,
\[
\lim_{b\to c^+}
\sup_g
|A_g|\|(H_c-1)W\|_{L_p(c,b)}
=0.
\tag{8.94}
\]
Case (ii): \(p=\infty\).

Since \(q=1\),
\[
|A_g|
\leq
\int_c^b\frac{dt}{W(t)}
\longrightarrow0.
\tag{8.95}
\]
For every fixed \(x\in I\), \(f_g(x)=0\) once \(b<x\). Thus
\[
(f_g-R_{f_g})(x)W(x)\longrightarrow0.
\]
Relative compactness of \(\mathcal K^0\) in \(L_\infty(I)\) implies
\[
\lim_{b\to c^+}
\sup_g
\|(f_g-R_{f_g})W\|_\infty
=0.
\tag{8.96}
\]
Moreover,
\[
(H_c-1)W\in L_\infty(c,a),
\]
so the second term in (8.91) also tends uniformly to zero.

In both cases, we conclude that
\[
\lim_{b\to c^+}
\sup_{\substack{\|g\|_p\leq1\\
\operatorname{supp}g\Subset(c,b)}}
\left\|
W(x)\int_c^x\frac{g(t)}{W(t)}\,dt
\right\|_{L_p(c,b)}
=0.
\tag{8.97}
\]
By the lower Hardy estimate,
\[
\boxed{
\lim_{b\to c^+}\mathcal R_{p,c}(b)=0.
}
\tag{8.98}
\]
Reflection gives the corresponding necessity assertions at the right endpoint.

The proof of Theorem 8.11 is complete. \(\square\)

\subsection{Compactness after endpoint interpolation}

Theorem 8.11 has a natural operator-theoretic interpretation.

Suppose that the endpoint singularity indices are finite and that the reciprocal weight is integrable in the appropriate conjugate norm at each nonintegrable endpoint.

For \(g\in L_p(I)\), define
\[
f_g(x)=\int_a^x\frac{g(t)}{W(t)}\,dt.
\tag{8.99}
\]
Define the corrected weighted integration operator by
\[
\boxed{
\widetilde T_ag
=
W(f_g-R_{f_g}).
}
\tag{8.100}
\]
The correction \(R_{f_g}\) removes the endpoint traces that would otherwise prevent the weighted function from belonging to \(L_p(I)\).
\medskip

{\bf Theorem 8.12.} Under the preceding assumptions, the following assertions are equivalent:

(a) \(W\) admits an eventual \(L_p\) Jackson theorem.

(b) The forward and reverse localized Hardy conditions in Theorem 8.11 hold.

(c) The operator
\[
\widetilde T_a:L_p(I)\longrightarrow L_p(I)
\tag{8.101}
\]
is compact.

(d) The family
\[
\boxed{
\left\{
(f-R_f)W:
f(a)=0,\ \|f'W\|_p\leq1
\right\}
}
\tag{8.102}
\]
is relatively compact in \(L_p(I)\).
\medskip

{\bf Proof}. The equivalence of (a) and (b) is Theorem 8.11.

The equivalence of (c) and (d) follows directly from the representation (8.99).

Suppose that (b) holds. By the endpoint truncation estimate (8.63), the family in (8.102) can be approximated uniformly in \(L_p(I)\) by the truncated families
\[
\{(f_{u,v}-R_f)W:f\in\mathcal B_{p,a}\}.
\tag{8.103}
\]
These families are relatively compact by the compactness argument in the proof of Theorem 8.11.

Therefore, the family in (8.102) is relatively compact, proving (d).

Conversely, suppose that (d) holds. Its subclass \(\mathcal K^0\), defined in (8.78), is relatively compact.

The endpoint test-function arguments (8.82)–(8.98) then establish all the forward and reverse Hardy conditions.

Thus (d) implies (b). \(\square\)

{\bf Remark 8.13}. Theorem 8.12 extends Theorem 3.7 to nonintegrable weights.

When \(W\in L_p(I)\), both singularity indices vanish, and \(R_f=0\). Consequently,
\[
\widetilde T_a=T_a,
\tag{8.104}
\]
and the earlier compactness characterization is recovered.

\subsection{The minimum polynomial degree}

We next determine precisely when the eventual Jackson theorem can be strengthened to a Jackson theorem valid for every \(n\geq1\).

Define
\[
N_*=
\begin{cases}
0,&k_c=0\text{ or }k_d=0,\\
k_c+k_d-1,&k_c>0,\ k_d>0.
\end{cases}
\tag{8.105}
\]
{\bf Theorem 8.14.} Suppose that the conditions of Theorem 8.11 hold.

Then the optimal Jackson constants
\[
\mathcal J_{n,p}(W)
=
\sup_{\substack{f\in D_p(W)\\
\|f'W\|_p\leq1}}
E_n(f)_{W,p}
\tag{8.106}
\]
satisfy
\[
\boxed{
\mathcal J_{n,p}(W)<\infty
\quad\Longleftrightarrow\quad
n\geq N_*.
}
\tag{8.107}
\]
Moreover,
\[
\lim_{n\to\infty}\mathcal J_{n,p}(W)=0.
\tag{8.108}
\]
{\bf Proof.} By Theorem 8.12, the corrected integration operator is compact and therefore bounded.

For \(f\in D_p(W)\), normalize by subtracting \(f(a)\). The corresponding interpolation polynomial, with the constant \(f(a)\) restored, has degree at most \(N_*\).

Consequently, for every \(n\geq N_*\),
\[
E_n(f)_{W,p}
\leq
\|\widetilde T_a\|_{p\to p}\|f'W\|_p.
\tag{8.109}
\]
Thus the optimal Jackson constants are finite for these degrees.

Suppose now that both endpoint indices are positive and
\[
n<k_c+k_d-1.
\tag{8.110}
\]
Choose a smooth function \(f\) which equals zero near \(c\) and one near \(d\).

Then
\[
f'W\in L_p(I).
\]
If a polynomial \(P\) produces finite weighted error, it must satisfy
\[
P(c)=0,\qquad
P^{(j)}(c)=0,\quad 1\leq j<k_c,
\tag{8.111}
\]
and
\[
P(d)=1,\qquad
P^{(j)}(d)=0,\quad 1\leq j<k_d.
\tag{8.112}
\]
In particular, \(P'\) is divisible by
\[
(x-c)^{k_c-1}(x-d)^{k_d-1}.
\tag{8.113}
\]
Since \(P\) is nonconstant,
\[
\deg P'
\geq k_c+k_d-2,
\]
and hence
\[
\deg P\geq k_c+k_d-1.
\tag{8.114}
\]
This contradicts (8.110).

Therefore,
\[
E_n(f)_{W,p}=\infty
\]
for every \(n<N_*\). Scaling \(f\) establishes that \(\mathcal J_{n,p}(W)=\infty\) for these degrees.

Finally, (8.108) follows from Theorem 8.11. \(\square\)
\medskip

{\bf Corollary 8.15.}  A continuous positive weight \(W\) admits an \(L_p\) Jackson theorem valid for every \(n\geq1\) if and only if the conditions of Theorem 8.11 hold and, in addition, one of the following conditions is satisfied:

(a) At least one endpoint is integrable:
\[
k_c=0\quad\text{or}\quad k_d=0.
\tag{8.115}
\]
(b) Both endpoints are nonintegrable, but
\[
\boxed{k_c=k_d=1.}
\tag{8.116}
\]
If the Jackson inequality is required to hold also for \(n=0\), at least one endpoint must be integrable.

This distinction explains why the unrestricted characterization requires careful specification of the degree range.
\subsection{Application to generalized Jacobi weights}
We now apply the general theorem to the family
\[
W_{\alpha,\beta}(x)
=
(x-c)^\alpha(d-x)^\beta,
\qquad \alpha,\beta\in\mathbb R.
\tag{8.117}
\]
Unlike the Jacobi weights considered in Section 6, the exponents are now allowed to be arbitrary real numbers.
\medskip

{\bf Theorem 8.16.} Let \(1\leq p\leq\infty\). For every pair \(\alpha,\beta\in\mathbb R\), the generalized Jacobi weight \(W_{\alpha,\beta}\) admits an eventual \(L_p\) Jackson theorem.
\medskip

{\bf Proof.} By locality and comparability, it suffices to consider the model weight
\[
w(s)=s^\gamma,
\qquad 0<s<h_0,
\tag{8.118}
\]
where \(\gamma\) denotes the exponent at the endpoint under consideration.
Case (i): \(1\leq p<\infty\)
The singularity index is
\[
k=
\min\left\{
m\in\mathbb N_0:
\gamma+m>-\frac1p
\right\}.
\tag{8.119}
\]
This index is finite for every \(\gamma\in\mathbb R\).

If
\[
\gamma>-\frac1p,
\tag{8.120}
\]
then \(k=0\), and the forward Hardy estimate from Section 6 gives
\[
\mathcal F_p(h)\asymp h.
\tag{8.121}
\]
Suppose instead that
\[
\gamma\leq-\frac1p.
\tag{8.122}
\]
Then \(k>0\), and we must consider
\[
\mathcal R_p(h)
=
\sup_{0<s<h}
\|t^\gamma\|_{L_p(s,h)}
\|t^{-\gamma}\|_{L_q(0,s)}.
\tag{8.123}
\]
For \(1<p<\infty\),
\[
\|t^{-\gamma}\|_{L_q(0,s)}
=
C_{\gamma,q}s^{1/q-\gamma}.
\tag{8.124}
\]
If \(\gamma<-1/p\), then
\[
\|t^\gamma\|_{L_p(s,h)}
\leq
C_{\gamma,p}s^{\gamma+1/p}.
\tag{8.125}
\]
Multiplication yields
\[
\|t^\gamma\|_{L_p(s,h)}
\|t^{-\gamma}\|_{L_q(0,s)}
\leq Cs\leq Ch.
\tag{8.126}
\]
If \(\gamma=-1/p\), then
\[
\|t^\gamma\|_{L_p(s,h)}
=
\left(\log\frac hs\right)^{1/p},
\tag{8.127}
\]
and
\[
\|t^{-\gamma}\|_{L_q(0,s)}
=Cs.
\tag{8.128}
\]
Hence
\[
\mathcal R_p(h)
\leq
C\sup_{0<s<h}
s\left(\log\frac hs\right)^{1/p}
\leq C'h.
\tag{8.129}
\]
The same calculations apply to \(p=1\), using
\[
\|t^{-\gamma}\|_{L_\infty(0,s)}
=s^{-\gamma},
\qquad \gamma\leq-1.
\tag{8.130}
\]
A lower estimate of order \(h\) follows by taking \(s=h/2\).

Therefore,
\[
\boxed{\mathcal R_p(h)\asymp h.}
\tag{8.131}
\]
Case (ii): \(p=\infty\)
The singularity index is
\[
k=
\min\{m\in\mathbb N_0:\gamma+m\geq0\}.
\tag{8.132}
\]
Again, \(k<\infty\).

If \(\gamma\geq0\), the forward Hardy estimate holds.

If \(\gamma<0\), then
\[
\|t^\gamma\|_{L_\infty(s,h)}=s^\gamma,
\]
and
\[
\int_0^s t^{-\gamma}\,dt
=
\frac{s^{1-\gamma}}{1-\gamma}.
\]
Consequently,
\[
\begin{aligned}
\mathcal R_\infty(h)
&=
\sup_{0<s<h}
s^\gamma\frac{s^{1-\gamma}}{1-\gamma}\\
&=
\frac{h}{1-\gamma}.
\end{aligned}
\tag{8.133}
\]
In particular,
\[
\boxed{
\lim_{h\to0^+}\mathcal R_\infty(h)=0.
}
\tag{8.134}
\]
Thus the appropriate localized Hardy condition holds at both endpoints for every pair of real exponents.

Theorem 8.11 completes the proof. \(\square\)
\medskip

{\bf Corollary 8.17.} For generalized Jacobi weights, the endpoint singularity indices are given explicitly by
\[
\boxed{
k_c=
\max\left\{
0,\left\lfloor-\alpha-\frac1p\right\rfloor+1
\right\},
\qquad 1\leq p<\infty,
}
\tag{8.135}
\]
and
\[
\boxed{
k_d=
\max\left\{
0,\left\lfloor-\beta-\frac1p\right\rfloor+1
\right\}.
}
\tag{8.136}
\]
For \(p=\infty\),
\[
\boxed{
k_c=\max\{0,\lceil-\alpha\rceil\},
\qquad
k_d=\max\{0,\lceil-\beta\rceil\}.
}
\tag{8.137}
\]
The minimum degree for which the Jackson constants are finite is then determined by Theorem 8.14.
\subsection{Examples of singular admissible weights}

{\bf Example 8.18.} Consider
\[
W(x)=\frac1x,
\qquad 0<x<1.
\tag{8.138}
\]
For every \(1\leq p\leq\infty\),
\[
k_c=1,\qquad k_d=0.
\]
Thus \(W\notin L_p(0,1)\), but Theorem 8.16 shows that it admits an \(L_p\) Jackson theorem.

In this case, the approximating polynomials may be chosen in the form
\[
P(x)=f(0)+xQ(x).
\tag{8.139}
\]
The endpoint interpolation condition is simply
\[
P(0)=f(0).
\]
{\bf Example 8.19.} Consider
\[
W(x)=\frac1{x(1-x)},
\qquad 0<x<1.
\tag{8.140}
\]
For every \(1\leq p\leq\infty\),
\[
k_c=k_d=1.
\]
The natural interpolation polynomial is
\[
R_f(x)=(1-x)f(0)+xf(1).
\tag{8.141}
\]
The approximating polynomials may be chosen in the form
\[
P(x)=R_f(x)+x(1-x)Q(x).
\tag{8.142}
\]
By Theorem 8.14,
\[
N_*=1.
\]
Consequently, the Jackson constants are finite for every \(n\geq1\) and tend to zero.
\medskip

{\bf Example 8.20.} Consider the more singular weight
\[
W(x)=\frac1{x^2(1-x)^2}.
\tag{8.143}
\]
For every \(1\leq p\leq\infty\),
\[
k_c=k_d=2.
\]
The Hermite interpolation polynomial is
\[
R_f(x)
=
f(0)+(f(1)-f(0))(3x^2-2x^3).
\tag{8.144}
\]
It satisfies
\[
R_f(0)=f(0),\qquad R_f(1)=f(1),
\]
and
\[
R_f'(0)=R_f'(1)=0.
\]
The approximating polynomials may be chosen in the form
\[
P(x)=R_f(x)+x^2(1-x)^2Q(x).
\tag{8.145}
\]
Here
\[
N_*=3.
\]
Thus
\[
\mathcal J_{1,p}(W)
=
\mathcal J_{2,p}(W)
=\infty,
\tag{8.146}
\]
whereas
\[
\mathcal J_{n,p}(W)<\infty,
\qquad n\geq3,
\tag{8.147}
\]
and
\[
\lim_{n\to\infty}\mathcal J_{n,p}(W)=0.
\tag{8.148}
\]
This example demonstrates that the distinction between eventual Jackson theorems and Jackson theorems valid for every positive degree is genuine.
\subsection{Singular weights for which Jackson approximation is impossible}

The finiteness of the endpoint singularity indices cannot be omitted.
\medskip

{\bf Theorem 8.21. } Suppose that, near the left endpoint,
\[
W(x)\asymp
\exp\left(\frac{A}{(x-c)^\gamma}\right),
\qquad A,\gamma>0.
\tag{8.149}
\]
Then \(W\) does not admit an eventual \(L_p\) Jackson theorem for any \(1\leq p\leq\infty\).
\medskip

{\bf Proof.} For every nonnegative integer \(k\),
\[
(x-c)^k
\exp\left(\frac{A}{(x-c)^\gamma}\right)
\longrightarrow\infty
\qquad x\to c^+.
\tag{8.150}
\]
Moreover, for every finite \(p\),
\[
\int_c^{c+\delta}
(x-c)^{kp}
\exp\left(\frac{pA}{(x-c)^\gamma}\right)\,dx
=\infty.
\tag{8.151}
\]
Thus
\[
(x-c)^kW(x)\notin L_p(c,a)
\]
for every \(k\in\mathbb N_0\).

Consequently,
\[
k_c=\infty.
\]
Proposition 8.5 excludes the existence of an eventual Jackson theorem. \(\square\)
\medskip

{\bf Remark 8.22.} This result exhibits a striking asymmetry between exponentially vanishing and exponentially increasing weights.

The weight
\[
W_-(x)=
\exp\left(-\frac{A}{(x-c)^\gamma}\right)
\tag{8.152}
\]
satisfies the left-endpoint Jackson condition for every \(p\), whereas
\[
W_+(x)=
\exp\left(\frac{A}{(x-c)^\gamma}\right)
\tag{8.153}
\]
does not admit an eventual Jackson theorem for any \(p\).

The obstruction for \(W_+\) is algebraic: no nonzero polynomial can vanish sufficiently rapidly to compensate for the singularity.
\subsection{Extension to regularly varying singular weights}
Theorem 6.15 treated regularly varying weights under the integrability assumption. We now extend its conclusions to singular regularly varying weights.
\medskip

{\bf Theorem 8.23.} Suppose that, near an endpoint,
\[
w(s)\asymp s^\gamma L_0(s),
\qquad s\to0^+,
\tag{8.154}
\]
where \(L_0\) is positive, continuous and slowly varying at zero.

Then the endpoint singularity index is finite for every \(1\leq p\leq\infty\).

Furthermore:

(a) If \(1\leq p<\infty\) and
\[
\gamma<-\frac1p,
\tag{8.155}
\]
then
\[
\boxed{\mathcal R_p(h)\asymp h.}
\tag{8.156}
\]
(b) If \(1\leq p<\infty\),
\[
\gamma=-\frac1p,
\tag{8.157}
\]
and \(w\notin L_p(0,h_0)\), then
\[
\boxed{\mathcal R_p(h)\asymp h.}
\tag{8.158}
\]
(c) If \(p=\infty\) and \(\gamma<0\), then
\[
\boxed{\mathcal R_\infty(h)\asymp h.}
\tag{8.159}
\]
(d) If \(p=\infty\), \(\gamma=0\), and \(w\) is unbounded near zero, then
\[
\boxed{
\mathcal R_\infty(h)\asymp h.
}
\tag{8.160}
\]
{\bf Proof.} By local comparability, we may assume
\[
w(s)=s^\gamma L_0(s).
\]
Potter's bounds imply that multiplication by a sufficiently high positive integer power of \(s\) makes \(w\) integrable, or bounded when \(p=\infty\). Thus the singularity index is finite.

Suppose first that \(1<p<\infty\) and \(\gamma\leq-1/p\).

Karamata's theorem gives
\[
\|w^{-1}\|_{L_q(0,s)}
\asymp
\frac{s^{1/q-\gamma}}{L_0(s)}.
\tag{8.161}
\]
Choose \(\varepsilon>0\) sufficiently small that
\[
\gamma+\varepsilon<\frac1q.
\tag{8.162}
\]
By Potter's bound, for \(s\leq t\leq h\),
\[
L_0(t)
\leq
C_\varepsilon L_0(s)
\left(\frac ts\right)^\varepsilon.
\]
Therefore,
\[
\|w\|_{L_p(s,h)}
\leq
C_\varepsilon L_0(s)s^{-\varepsilon}
\left(
\int_s^h t^{p(\gamma+\varepsilon)}\,dt
\right)^{1/p}.
\tag{8.163}
\]
Multiplication gives
\[
\begin{aligned}
&\|w\|_{L_p(s,h)}
\|w^{-1}\|_{L_q(0,s)}\\
&\quad\leq
C s^{1/q-\gamma-\varepsilon}
\left(
\int_s^h t^{p(\gamma+\varepsilon)}\,dt
\right)^{1/p}.
\end{aligned}
\tag{8.164}
\]
Writing \(\mu=\gamma+\varepsilon\) and rescaling \(s=hz\), we obtain
\[
\mathcal R_p(h)
\leq
Ch\sup_{0<z<1}
z^{1/q-\mu}
\left(
\int_z^1 y^{p\mu}\,dy
\right)^{1/p}.
\tag{8.165}
\]
The supremum is finite because \(\mu<1/q\).

For \(p=1\), Potter's bounds similarly give
\[
\|w^{-1}\|_{L_\infty(0,s)}
\asymp
\frac{s^{-\gamma}}{L_0(s)}
\]
when \(\gamma\leq-1\), and the same rescaling argument applies with \(1/q=0\).

The lower estimate follows by taking \(s=h/2\) and restricting both norms to intervals whose lengths are comparable to \(h\). The uniform convergence theorem for slowly varying functions gives the required comparability.

This proves (a) and (b).

For \(p=\infty\) and \(\gamma\leq0\), Karamata's theorem gives
\[
\int_0^s\frac{dt}{w(t)}
\asymp
\frac{s^{1-\gamma}}{L_0(s)}.
\tag{8.166}
\]
Choose \(\varepsilon>0\) such that
\[
\gamma+\varepsilon<1.
\]
Potter's bound yields
\[
\begin{aligned}
\|w\|_{L_\infty(s,h)}
&\leq
C s^\gamma L_0(s)
\sup_{s\leq t\leq h}
\left(\frac ts\right)^{\gamma+\varepsilon}.
\end{aligned}
\tag{8.167}
\]
Consequently,
\[
\begin{aligned}
&\|w\|_{L_\infty(s,h)}
\int_0^s\frac{dt}{w(t)}\\
&\qquad\leq
Cs\max\left\{
1,\left(\frac hs\right)^{\gamma+\varepsilon}
\right\}\\
&\qquad\leq Ch.
\end{aligned}
\tag{8.168}
\]
Taking \(s=h/2\) gives the reverse inequality of order \(h\).

This proves (c) and (d). \(\square\)
\medskip

{\bf Remark 8.24.} Theorems 6.15 and 8.23 together cover all regularly varying endpoint weights except for the critical integrable case
\[
1\leq p<\infty,
\qquad
\gamma=-\frac1p,
\qquad
w\in L_p(0,h_0).
\tag{8.169}
\]
That case also admits a useful characterization.

Indeed, put
\[
A(s)=\int_0^s\frac{L_0(t)^p}{t}\,dt.
\tag{8.170}
\]
For \(1<p<\infty\), Karamata's theorem gives
\[
\|w^{-1}\|_{L_q(s,h)}
\leq
C\frac{h}{L_0(h)}.
\tag{8.171}
\]
The corresponding estimate for \(p=1\) follows from Potter's bounds.

Consequently,
\[
\mathcal F_p(h)
\leq
C A(h)^{1/p}\frac{h}{L_0(h)}.
\tag{8.172}
\]
Since \(A(h)\to0\) and \(h/L_0(h)\to0\), the forward localized Hardy condition holds.

In fact, by the uniform convergence theorem,
\[
\int_{h/2}^h\frac{L_0(t)^p}{t}\,dt
\asymp L_0(h)^p,
\]
and
\[
A(h/2)\asymp A(h).
\tag{8.173}
\]
Testing the Hardy product at \(s=h/2\) therefore gives the sharper two-sided estimate
\[
\boxed{
\mathcal F_p(h)
\asymp
\frac{h}{L_0(h)}
\left(
\int_0^h\frac{L_0(t)^p}{t}\,dt
\right)^{1/p}.
}
\tag{8.174}
\]
Thus the critical integrable case also satisfies the localized Hardy condition, although linear decay need not hold.
\medskip

{\bf Corollary 8.25.} Suppose that \(W\) is continuous and positive on \(I\), and that at both endpoints it is comparable to a regularly varying function:
\[
W(c+s)\asymp s^\alpha L_c(s),
\tag{8.175}
\]
and
\[
W(d-s)\asymp s^\beta L_d(s),
\tag{8.176}
\]
where \(\alpha,\beta\in\mathbb R\) and \(L_c,L_d\) are positive continuous slowly varying functions.

Then
\[
\boxed{
W\text{ admits an eventual }L_p
\text{ Jackson theorem for every }1\leq p\leq\infty.
}
\tag{8.177}
\]
{\bf Proof.} The endpoint singularity indices are finite.

At each endpoint, the appropriate forward or reverse localized Hardy condition follows from Theorem 6.15, Theorem 8.23 or Remark 8.24.

The conclusion follows from Theorem 8.11. \(\square\)

This result substantially extends the regular-variation characterization obtained in Section 6.

\subsection{Summary of the unrestricted characterization}

The general characterization can be summarized as follows.
\medskip

Endpoint conditions for arbitrary continuous positive weights.
\medskip

\begin{itemize}
\item Endpoint type	Required condition
\item Integrable left endpoint	\(\mathcal F_{p,c}(b)\to0\)
\item Nonintegrable left endpoint	\(k_c<\infty\), \(\mathcal R_{p,c}(b)\to0\)
\item Integrable right endpoint	\(\mathcal F_{p,d}(b)\to0\)
\item Nonintegrable right endpoint	\(k_d<\infty\), \(\mathcal R_{p,d}(b)\to0\)
\item Infinite singularity index	Jackson theorem impossible
\end{itemize}

Examples of integrable and nonintegrable weights.
\medskip

\begin{itemize}
\item Weight near an endpoint	Eventual Jackson property
\item \(s^\gamma,\ \gamma\in\mathbb R\)	Holds for every \(p\)
\item \(s^\gamma L_0(s)\), slowly varying \(L_0\)	Holds for every \(p\)
\item \(\exp(-A/s^\gamma)\), \(A,\gamma>0\)	Holds for every \(p\)
\item \(\exp(A/s^\gamma)\), \(A,\gamma>0\)	Fails for every \(p\)
\item Oscillatory valley weights of Section 7	Depends on the localized Hardy conditions
\end{itemize}

Minimum degree for finite Jackson constants.
\medskip

\begin{itemize}
\item Endpoint singularity indices	Minimum degree \(N_*\)
\item \(k_c=k_d=0\)	\(0\)
\item \(k_c>0,\ k_d=0\)	\(0\)
\item \(k_c=0,\ k_d>0\)	\(0\)
\item \(k_c,k_d>0\)	\(k_c+k_d-1\)
\end{itemize}

The entries above assume that the corresponding localized Hardy conditions hold. The endpoint examples in Table above it, must likewise be combined with the appropriate condition at the other endpoint.

\subsection{Concluding observations}

The results of this section remove the integrability restriction imposed in the earlier parts of the article.

For an arbitrary continuous positive weight on a finite interval, the existence of an eventual \(L_p\) Jackson theorem is governed by two distinct mechanisms.

The first is algebraic. The endpoint singularities must be sufficiently mild that multiplication by a polynomial with suitable orders of vanishing produces an integrable weighted function.

The second is analytic. The appropriate localized Hardy operators must have norms tending to zero as their intervals shrink toward the endpoints.

At an integrable endpoint, the Hardy operator integrates from the interior toward the endpoint. At a nonintegrable endpoint, the direction of integration is reversed, and the endpoint trace must be removed.

These two mechanisms are unified by the corrected weighted integration operator
\[
\widetilde T_ag
=
W\left(
\int_a^x\frac{g(t)}{W(t)}\,dt
-
R_{f_g}(x)
\right).
\tag{8.178}
\]
The compactness of this operator provides the appropriate extension of the compactness characterization developed in Section 3.

We have therefore established the general principle
\[
\boxed{
\begin{gathered}
\text{Eventual Jackson admissibility}\\
\Updownarrow\\
\text{Finite endpoint singularity indices}\\
+\text{ vanishing localized Hardy conditions}\\
\Updownarrow\\
\text{Compactness after endpoint interpolation}.
\end{gathered}
}
\tag{8.179}
\]
In particular, the finite-interval Jackson problem is no longer restricted to integrable weights. Theorem 8.11 gives necessary and sufficient conditions for arbitrary continuous positive weights, while Theorem 8.14 determines exactly which polynomial degrees are compatible with their endpoint singularities.

\section{Quantitative estimates and  concluding remarks}
\cite{EE,EE1,EGP,ET,P,PI,PIN,RU} The purpose of this article has been to determine which continuous positive weights on a finite interval admit \(L_p\) Jackson theorems. Our investigation was motivated by Lubinsky's characterization of the corresponding weight classes on the real line.

The finite-interval problem exhibits several features that distinguish it from its real-line counterpart. In particular, localized Hardy conditions provide a unified treatment of all exponents \(1\leq p\leq\infty\), while nonintegrable weights require additional algebraic conditions involving endpoint interpolation.

In this final section, we summarize the principal results and  develop a quantitative formulation of the unrestricted Jackson theorem.

\subsection{The principal characterization revisited}

Let
\[
I=(c,d),\qquad -\infty<c<d<\infty,
\]

and suppose that \(W\) is continuous and strictly positive on \(I\).

For \(1\leq p\leq\infty\), define
\[
\mathcal J_{n,p}(W)
=
\sup_{\substack{f\in AC_{\mathrm{loc}}(I)\\
\|f'W\|_p\leq1}}
\inf_{P\in\mathcal P_n}
\|(f-P)W\|_p.
\tag{9.1}
\]

The fundamental problem is to characterize those weights for which
\[
\boxed{
\lim_{n\to\infty}\mathcal J_{n,p}(W)=0.
}
\tag{9.2}
\]

For integrable weights, Theorem 5.16 establishes the equivalence between (9.2), the vanishing of the localized Hardy quantities, and compactness of the weighted integration operator
\[
T_ag(x)
=
W(x)\int_a^x\frac{g(t)}{W(t)}\,dt.
\tag{9.3}
\]

For arbitrary continuous positive weights, Theorem 8.11 replaces this characterization by one involving the endpoint singularity indices
\[
k_c=
\min\left\{
k\in\mathbb N_0:
(x-c)^kW(x)\in L_p(c,a)
\right\},
\tag{9.4}
\]

and
\[
k_d=
\min\left\{
k\in\mathbb N_0:
(d-x)^kW(x)\in L_p(a,d)
\right\}.
\tag{9.5}
\]

With the convention that the minimum of the empty set is infinity, these indices measure the orders of polynomial vanishing required to compensate for the endpoint singularities.

Define the endpoint defects
\[
\mathcal D_{p,c}(b)
=
\begin{cases}
\mathcal F_{p,c}(b),&k_c=0,\\
\mathcal R_{p,c}(b),&k_c>0,
\end{cases}
\tag{9.6}
\]

and
\[
\mathcal D_{p,d}(b)
=
\begin{cases}
\mathcal F_{p,d}(b),&k_d=0,\\
\mathcal R_{p,d}(b),&k_d>0.
\end{cases}
\tag{9.7}
\]

The main result of the article may therefore be expressed in the following concise form.
\medskip

{\bf Theorem 9.1.} Let \(W\) be continuous and strictly positive on a finite interval \(I=(c,d)\), and let \(1\leq p\leq\infty\). Then
\[
\boxed{
\lim_{n\to\infty}\mathcal J_{n,p}(W)=0
}
\tag{9.8}
\]

if and only if
\[
k_c,k_d<\infty,
\tag{9.9}
\]

and
\[
\boxed{
\lim_{b\to c^+}\mathcal D_{p,c}(b)
=
\lim_{b\to d^-}\mathcal D_{p,d}(b)
=0.
}
\tag{9.10}
\]

Equivalently, the endpoint-corrected weighted integration operator
\[
\widetilde T_ag
=
W(f_g-R_{f_g}),
\qquad
f_g(x)=\int_a^x\frac{g(t)}{W(t)}\,dt,
\tag{9.11}
\]

is well defined and compact on \(L_p(I)\), with finite endpoint singularity indices and the required endpoint traces.

Furthermore, under these conditions, the minimum degree for which the Jackson constants are finite is
\[
\boxed{
N_*=
\begin{cases}
0,&k_ck_d=0,\\
k_c+k_d-1,&k_ck_d>0.
\end{cases}
}
\tag{9.12}
\]

{\bf Proof.} The characterization follows from Theorems 8.11 and 8.12. The minimum-degree assertion is Theorem 8.14. \(\square\)

Theorem 9.1 separates the unrestricted weighted Jackson problem into an algebraic component and an analytic component.

The algebraic component concerns the finiteness of the singularity indices. The analytic component concerns the vanishing of the localized Hardy quantities.

Neither component can, in general, be omitted.
\subsection{Quantitative estimates for arbitrary admissible weights}

Although Theorem 9.1 characterizes the convergence of the Jackson constants to zero, it does not directly specify their rate of convergence.

We now derive a quantitative estimate that applies to both integrable and nonintegrable weights.

Suppose that the conditions of Theorem 9.1 hold, and put
\[
K=k_c+k_d,
\tag{9.13}
\]

and
\[
S(x)=(x-c)^{k_c}(d-x)^{k_d}.
\tag{9.14}
\]

Then
\[
SW\in L_p(I).
\tag{9.15}
\]

For \(c<u<a<v<d\), define
\[
D_p(u,v;W)
=
\max\left\{
\mathcal D_{p,c}(u),
\mathcal D_{p,d}(v)
\right\}.
\tag{9.16}
\]

Let \(f_{u,v}\) denote the endpoint-truncated function constructed in Section 8.5, and set
\[
G_{f,u,v}
=
\frac{f_{u,v}-R_f}{S}.
\tag{9.17}
\]

We choose the cutoff functions in that construction to be piecewise linear.
\medskip

{\bf Lemma 9.2.} For every fixed \(u,v\), there exists a finite constant
\[
A_p(u,v;W)>0
\tag{9.18}
\]

such that
\[
\boxed{
\|G_{f,u,v}\|_{W^{1,p}(c,d)}
\leq
A_p(u,v;W)\|f'W\|_p
}
\tag{9.19}
\]

for every \(f\in D_p(W)\) satisfying \(f(a)=0\).
\medskip

{\bf Proof} Choose a compact interval \(J\subset I\) containing \([u,v]\) and the cutoff transition regions.

Since \(W\) is continuous and positive on \(J\),
\[
m_J=\min_{x\in J}W(x)>0.
\tag{9.20}
\]

Consequently,
\[
\|f'\|_{L_p(J)}
\leq
m_J^{-1}\|f'W\|_p.
\tag{9.21}
\]

Hölder's inequality also gives
\[
\|f\|_{L_\infty(J)}
\leq
\|W^{-1}\|_{L_q(J)}
\|f'W\|_p.
\tag{9.22}
\]

At every nonintegrable endpoint, the corresponding trace is bounded by a constant multiple of \(\|f'W\|_p\). The same is therefore true of the coefficients of \(R_f\).

On \(J\), the polynomial \(S\) is bounded away from zero. Differentiating (9.17) almost everywhere gives
\[
G_{f,u,v}'
=
\frac{f_{u,v}'-R_f'}{S}
-
\frac{(f_{u,v}-R_f)S'}{S^2}.
\tag{9.23}
\]

All terms on the right admit the required \(L_p(J)\) bounds.

Outside \(J\), the function \(f_{u,v}\) is constant. At a nonintegrable endpoint, the numerator in (9.17) has the prescribed polynomial order of vanishing. After cancellation, the quotient extends smoothly to that endpoint.

At an integrable endpoint, the denominator does not vanish there.

Thus, on each remaining endpoint interval, \(G_{f,u,v}\) belongs to a fixed finite-dimensional family of smooth functions whose coefficients are bounded by a constant multiple of \(\|f'W\|_p\).

Combining the interior and endpoint estimates establishes (9.19). \(\square\)
\medskip

{\bf Theorem 9.3}. Suppose that \(1<p\leq\infty\) and that \(W\) satisfies the conditions of Theorem 9.1. Then, for \(n>K\),
\[
\boxed{
\begin{aligned}
\mathcal J_{n,p}(W)
\leq{}&
K_pD_p(u,v;W)\\
&+
\frac{
C_p(d-c)^{1/q}
A_p(u,v;W)\|SW\|_p
}{
(n-K)^{1/q}
}.
\end{aligned}
}
\tag{9.24}
\]

Here \(q\) is the conjugate exponent of \(p\), with \(q=1\) when \(p=\infty\).
\medskip

{\bf Proof.} Let \(f(a)=0\) and \(\|f'W\|_p\leq1\).

By Lemma 9.2 and Hölder's inequality,
\[
|G_{f,u,v}(x)-G_{f,u,v}(y)|
\leq
A_p(u,v;W)|x-y|^{1/q}.
\tag{9.25}
\]

Therefore, the ordinary modulus of continuity satisfies
\[
\omega(G_{f,u,v},t)
\leq
A_p(u,v;W)t^{1/q}.
\tag{9.26}
\]

The classical uniform Jackson theorem gives a polynomial \(Q_m\in\mathcal P_m\) satisfying
\[
\|G_{f,u,v}-Q_m\|_\infty
\leq
C_p A_p(u,v;W)
\left(\frac{d-c}{m}\right)^{1/q}.
\tag{9.27}
\]

Choose
\[
m=n-K
\tag{9.28}
\]

and define
\[
P_n=R_f+SQ_m.
\tag{9.29}
\]

Then \(P_n\in\mathcal P_n\), and
\[
\begin{aligned}
\|(f-P_n)W\|_p
\leq{}&
\|(f-f_{u,v})W\|_p\\
&+
\|(G_{f,u,v}-Q_m)SW\|_p.
\end{aligned}
\tag{9.30}
\]

By the endpoint truncation estimate,
\[
\|(f-f_{u,v})W\|_p
\leq
K_pD_p(u,v;W).
\tag{9.31}
\]

Moreover,
\[
\begin{aligned}
\|(G_{f,u,v}-Q_m)SW\|_p
&\leq
\|G_{f,u,v}-Q_m\|_\infty
\|SW\|_p\\
&\leq
C_pA_p(u,v;W)\|SW\|_p
\left(\frac{d-c}{m}\right)^{1/q}.
\end{aligned}
\tag{9.32}
\]

Taking the supremum over the normalized class proves (9.24). \(\square\)
\medskip

{\bf Corollary 9.4.} Under the hypotheses of Theorem 9.3,
\[
\boxed{
\begin{aligned}
\mathcal J_{n,p}(W)
\leq
\inf_{c<u<a<v<d}
\Bigg\{&
K_pD_p(u,v;W)\\
&+
\frac{
C_p(d-c)^{1/q}
A_p(u,v;W)\|SW\|_p
}{
(n-K)^{1/q}
}
\Bigg\}.
\end{aligned}
}
\tag{9.33}
\]

This estimate expresses the Jackson constants in terms of a balance between endpoint truncation and polynomial approximation on the remaining interval.
The case \(p=1\)
For \(p=1\), boundedness in \(W^{1,1}\) does not imply a common modulus of continuity. We therefore use the positive polynomial approximation operators considered in Section 4.

Put
\[
V=SW,
\tag{9.34}
\]

and define
\[
R_V(M)
=
\int_{\{x:V(x)>M\}}V(x)\,dx.
\tag{9.35}
\]

Since \(V\in L_1(I)\),
\[
\lim_{M\to\infty}R_V(M)=0.
\tag{9.36}
\]

{\bf Theorem 9.5.} Suppose that \(p=1\) and that \(W\) satisfies the conditions of Theorem 9.1. Then, for \(n>K\) and every \(M>0\),
\[
\boxed{
\begin{aligned}
\mathcal J_{n,1}(W)
\leq{}&
D_1(u,v;W)\\
&+
\frac{C(d-c)M A_1(u,v;W)}{n-K}\\
&+
C_I A_1(u,v;W)R_V(M).
\end{aligned}
}
\tag{9.37}
\]

{\bf Proof.} By Lemma 9.2,
\[
\|G_{f,u,v}'\|_1
\leq A_1(u,v;W)
\tag{9.38}
\]

for the normalized class.

The one-dimensional Sobolev inequality also gives
\[
\|G_{f,u,v}\|_\infty
\leq C_I A_1(u,v;W).
\tag{9.39}
\]

By Lemma 4.9, there exists \(Q_m\in\mathcal P_m\) such that
\[
\|G_{f,u,v}-Q_m\|_1
\leq
\frac{C(d-c)}m
\|G_{f,u,v}'\|_1,
\tag{9.40}
\]

and
\[
\|Q_m\|_\infty
\leq
\|G_{f,u,v}\|_\infty.
\tag{9.41}
\]

Splitting the weighted approximation error over the sets \(V\leq M\) and \(V>M\), we obtain
\[
\begin{aligned}
\|(G_{f,u,v}-Q_m)V\|_1
\leq{}&
M\|G_{f,u,v}-Q_m\|_1\\
&+
2\|G_{f,u,v}\|_\infty R_V(M).
\end{aligned}
\tag{9.42}
\]

Hence
\[
\begin{aligned}
\|(G_{f,u,v}-Q_m)V\|_1
\leq{}&
\frac{C(d-c)M A_1(u,v;W)}m\\
&+
C_I A_1(u,v;W)R_V(M),
\end{aligned}
\tag{9.43}
\]

where the constant \(C_I\) has been enlarged if necessary.

Taking \(m=n-K\) and proceeding as in the proof of Theorem 9.3 establishes (9.37). \(\square\)
\medskip

{\bf Remark 9.6.} Theorems 9.3 and 9.5 provide quantitative versions of the unrestricted characterization. They do not assert optimal rates, but they show explicitly how the convergence of the Jackson constants depends on the endpoint Hardy quantities, the singularity indices and the regularity of the truncated family.
\subsection{From endpoint decay to Jackson rates}
The preceding estimates yield a general mechanism for obtaining algebraic rates of approximation.

Suppose that, for sufficiently small \(h>0\),
\[
D_p(c+h,d-h;W)
\leq C_1h^\sigma,
\qquad \sigma>0,
\tag{9.44}
\]

and
\[
A_p(c+h,d-h;W)
\leq C_2h^{-\tau},
\qquad \tau\geq0.
\tag{9.45}
\]

{\bf Theorem 9.7.} Let \(1<p\leq\infty\). Under assumptions (9.44) and (9.45),
\[
\boxed{
\mathcal J_{n,p}(W)
=
O\left(
n^{-\frac{\sigma}{q(\sigma+\tau)}}
\right),
\qquad n\to\infty.
}
\tag{9.46}
\]

{\bf Proof.} By Theorem 9.3,
\[
\mathcal J_{n,p}(W)
\leq
C\left(
h^\sigma+
h^{-\tau}(n-K)^{-1/q}
\right).
\tag{9.47}
\]

Choose
\[
h=(n-K)^{-1/[q(\sigma+\tau)]}.
\tag{9.48}
\]

Then
\[
h^\sigma
=
(n-K)^{-\sigma/[q(\sigma+\tau)]},
\]

and
\[
h^{-\tau}(n-K)^{-1/q}
=
(n-K)^{-\sigma/[q(\sigma+\tau)]}.
\]

Since \(K\) is fixed, (9.46) follows. \(\square\)
\medskip

{\bf Corollary 9.8.} For \(p=\infty\), under the corresponding assumptions,
\[
\boxed{
\mathcal J_{n,\infty}(W)
=
O\left(
n^{-\frac{\sigma}{\sigma+\tau}}
\right).
}
\tag{9.49}
\]

The exponent \(\sigma\) measures the rate at which the endpoint Hardy obstructions disappear. The exponent \(\tau\) measures the deterioration of the regularity estimates as the truncation points approach the endpoints.

The resulting Jackson rate reflects the interaction between these two quantities.
\subsection{A sharper essential-norm result for integrable weights}

We return briefly to the integrable setting to strengthen the essential-norm estimates established in Section 3.

Suppose that
\[
W\in L_p(I)
\tag{9.50}
\]

and that \(T_a\) is bounded on \(L_p(I)\).

Recall the endpoint defects
\[
\Lambda_p^-
=
\lim_{b\to c^+}\mathcal H_p^-(b),
\tag{9.51}
\]

\[
\Lambda_p^+
=
\lim_{b\to d^-}\mathcal H_p^+(b),
\tag{9.52}
\]

and
\[
\Lambda_p=\max\{\Lambda_p^-,\Lambda_p^+\}.
\tag{9.53}
\]

{\bf Theorem 9.9.} For every \(1\leq p\leq\infty\),
\[
\boxed{
\Lambda_p
\leq
\|T_a\|_{\mathrm{ess}}
\leq
K_p\Lambda_p.
}
\tag{9.54}
\]

In particular,
\[
\boxed{
\|T_a\|_{\mathrm{ess}}=\Lambda_p,
\qquad p=1,\infty.
}
\tag{9.55}
\]

{\bf Proof.} The upper estimate follows from approximation by the compact truncated integration operators of Section 3.

For \(1<p<\infty\), the lower estimate was established in Theorem 3.11.

It remains to consider the two extreme exponents.
Case (i): \(p=1\)
Let \(C:L_1(I)\to L_1(I)\) be compact.

For \(b>a\), the lower Hardy estimate permits the choice of \(g_b\), supported in \((b,d)\), with
\[
\|g_b\|_1\leq1
\]

and
\[
\|T_ag_b\|_1
\geq
\mathcal H_1^+(b)-\varepsilon.
\tag{9.56}
\]

Since \(T_ag_b\) vanishes outside \((b,d)\),
\[
\begin{aligned}
\|T_a-C\|
&\geq
\|(T_a-C)g_b\|_{L_1(b,d)}\\
&\geq
\mathcal H_1^+(b)-\varepsilon
-\|Cg_b\|_{L_1(b,d)}.
\end{aligned}
\tag{9.57}
\]

Compactness of \(C\) implies uniform absolute continuity of the norms of the image of the unit ball. Consequently,
\[
\lim_{b\to d^-}
\sup_{\|g\|_1\leq1}
\|Cg\|_{L_1(b,d)}=0.
\tag{9.58}
\]

Letting \(b\to d^-\) and then \(\varepsilon\to0\), we obtain
\[
\|T_a-C\|\geq\Lambda_1^+.
\tag{9.59}
\]

Reflection gives
\[
\|T_a-C\|\geq\Lambda_1^-.
\]

Taking the infimum over all compact operators \(C\) proves
\[
\|T_a\|_{\mathrm{ess}}\geq\Lambda_1.
\tag{9.60}
\]

Case (ii): \(p=\infty\)
Suppose that \(\Lambda_\infty^+>0\).

Choose sequences \(b_j,x_j\) such that
\[
a<b_j<x_j<b_{j+1}<d,
\qquad b_j\to d,
\tag{9.61}
\]

and
\[
W(x_j)\int_{b_j}^{x_j}\frac{dt}{W(t)}
\geq
\Lambda_\infty^+-\frac1j.
\tag{9.62}
\]

Define
\[
g_j=\mathbf 1_{(b_j,x_j)}.
\tag{9.63}
\]

Then \(\|g_j\|_\infty=1\), and the supports of the functions \(g_j\) are pairwise disjoint.

We claim that
\[
g_j\rightharpoonup0
\quad\text{in }L_\infty(I).
\tag{9.64}
\]

Indeed, for every bounded linear functional \(\ell\) on \(L_\infty(I)\), choose signs \(\varepsilon_j\) so that
\[
\varepsilon_j\ell(g_j)=|\ell(g_j)|.
\]

Disjointness of the supports gives
\[
\left\|
\sum_{j=1}^N\varepsilon_jg_j
\right\|_\infty\leq1.
\]

Therefore,
\[
\sum_{j=1}^N|\ell(g_j)|
\leq\|\ell\|.
\tag{9.65}
\]

It follows that \(\ell(g_j)\to0\), proving (9.64).

If \(C:L_\infty(I)\to L_\infty(I)\) is compact, then
\[
\|Cg_j\|_\infty\to0.
\tag{9.66}
\]

On the other hand, by (9.62),
\[
\|T_ag_j\|_\infty
\geq
\Lambda_\infty^+-\frac1j.
\tag{9.67}
\]

Consequently,
\[
\begin{aligned}
\|T_a-C\|
&\geq
\limsup_{j\to\infty}
\|(T_a-C)g_j\|_\infty\\
&\geq\Lambda_\infty^+.
\end{aligned}
\tag{9.68}
\]

Reflection gives the corresponding estimate for \(\Lambda_\infty^-\).

Thus
\[
\|T_a\|_{\mathrm{ess}}\geq\Lambda_\infty.
\tag{9.69}
\]

Since \(K_1=K_\infty=1\), the proof is complete. \(\square\)
\medskip

{\bf Remark 9.10.} Theorem 9.9 improves the factor \(1/2\) in the lower essential-norm estimate of Theorem 3.11 at both extreme exponents.

It also demonstrates that the localized Hardy defects measure exactly the failure of compactness when \(p=1\) or \(p=\infty\).
\subsection{Exact limiting Jackson constants in the uniform norm}

We can also strengthen Theorem 5.13 by removing its additional assumption that the weight tends to zero at both endpoints.
\medskip

{\bf Lemma 9.11.} Suppose that \(W\in L_\infty(I)\) and that \(T_a\) is bounded on \(L_\infty(I)\).

If
\[
\limsup_{x\to d^-}W(x)>0,
\tag{9.70}
\]

then
\[
\boxed{\Lambda_\infty^+=0.}
\tag{9.71}
\]

An analogous assertion holds at the left endpoint.
\medskip

{\bf Proof.} Boundedness of \(T_a\) gives
\[
W(x)\int_a^x\frac{dt}{W(t)}
\leq
\|T_a\|_{\infty\to\infty},
\qquad a<x<d.
\tag{9.72}
\]

By (9.70), there exist \(\delta>0\) and a sequence \(x_j\to d^-\) such that
\[
W(x_j)\geq\delta.
\]

Hence
\[
\int_a^{x_j}\frac{dt}{W(t)}
\leq
\frac{\|T_a\|_{\infty\to\infty}}{\delta}.
\tag{9.73}
\]

It follows that
\[
\int_a^d\frac{dt}{W(t)}<\infty.
\tag{9.74}
\]

Consequently,
\[
\begin{aligned}
\mathcal H_\infty^+(b)
&=
\sup_{b<x<d}
W(x)\int_b^x\frac{dt}{W(t)}\\
&\leq
\|W\|_\infty
\int_b^d\frac{dt}{W(t)}
\longrightarrow0.
\end{aligned}
\tag{9.75}
\]

This proves the assertion. \(\square\)
\medskip

{\bf Theorem 9.12.} Suppose that \(W\in L_\infty(I)\) and that \(T_a\) is bounded on \(L_\infty(I)\). Then
\[
\boxed{
\lim_{n\to\infty}\mathcal J_{n,\infty}(W)
=
\Lambda_\infty.
}
\tag{9.76}
\]

{\bf Proof.} The upper estimate
\[
\lim_{n\to\infty}\mathcal J_{n,\infty}(W)
\leq\Lambda_\infty
\tag{9.77}
\]

follows from Theorem 5.13.

If \(\Lambda_\infty=0\), there is nothing further to prove.

Suppose that \(\Lambda_\infty>0\). Without loss of generality, assume that
\[
\Lambda_\infty=\Lambda_\infty^+.
\tag{9.78}
\]

By Lemma 9.11,
\[
\lim_{x\to d^-}W(x)=0.
\tag{9.79}
\]

Fix \(n\), and let
\[
f_b(x)=
\begin{cases}
0,&c<x\leq b,\\[1mm]
\displaystyle\int_b^x\frac{dt}{W(t)},&b<x<d.
\end{cases}
\tag{9.80}
\]

Then
\[
\|f_b'W\|_\infty=1,
\]

and
\[
\|f_bW\|_\infty=\mathcal H_\infty^+(b).
\tag{9.81}
\]

Choose \(P_b\in\mathcal P_n\) satisfying
\[
\|(f_b-P_b)W\|_\infty
\leq
\mathcal J_{n,\infty}(W)+\varepsilon.
\tag{9.82}
\]

On a fixed compact subinterval of \(I\), \(f_b\) is identically zero for all sufficiently large \(b\).

The finite-dimensional norm-equivalence argument therefore gives
\[
\|P_b\|_{L_\infty(c,d)}
\leq C_{n,\varepsilon},
\tag{9.83}
\]

uniformly as \(b\to d^-\).

By (9.79),
\[
\|P_bW\|_{L_\infty(b,d)}
\longrightarrow0.
\tag{9.84}
\]

It follows that
\[
\begin{aligned}
\mathcal J_{n,\infty}(W)+\varepsilon
&\geq
\|(f_b-P_b)W\|_{L_\infty(b,d)}\\
&\geq
\mathcal H_\infty^+(b)
-\|P_bW\|_{L_\infty(b,d)}.
\end{aligned}
\tag{9.85}
\]

Letting \(b\to d^-\) and then \(\varepsilon\to0\), we obtain
\[
\mathcal J_{n,\infty}(W)
\geq\Lambda_\infty.
\tag{9.86}
\]

Combining this with (9.77) establishes (9.76). \(\square\)

Combining Theorems 4.13, 9.9 and 9.12 gives the following useful conclusion.
\medskip

{\bf Corollary 9.13.} Suppose that \(W\in L_p(I)\) and that \(T_a\) is bounded. For \(p=1,\infty\),
\[
\boxed{
\lim_{n\to\infty}\mathcal J_{n,p}(W)
=
\|T_a\|_{\mathrm{ess}}
=
\Lambda_p.
}
\tag{9.87}
\]

Thus, at the two extreme exponents, the limiting Jackson constants, the essential norm of the weighted integration operator and the maximal endpoint Hardy defect coincide exactly.
\subsection{Dependence on the exponent}

The results of Section 7 demonstrate that the existence of a weighted Jackson theorem can depend substantially on \(p\).

For integrable weights, recall the admissibility spectrum
\[
A(W)
=
\left\{
p\in[1,\infty]:
W\in L_p(I),\
\lim_{n\to\infty}\mathcal J_{n,p}(W)=0
\right\}.
\tag{9.88}
\]

The interpolation inequality
\[
\mathcal H_p^\pm(b;W)
\leq
\mathcal H_{p_0}^\pm(b;W)^{1-\theta}
\mathcal H_{p_1}^\pm(b;W)^\theta,
\tag{9.89}
\]

where
\[
\frac1p
=
\frac{1-\theta}{p_0}
+
\frac{\theta}{p_1},
\tag{9.90}
\]

shows that \(A(W)\) is necessarily an interval.

The valley constructions of Section 7 provide a method for investigating the possible endpoints of such intervals and for distinguishing boundedness, compactness and unboundedness of the corresponding integration operators.

In the unrestricted setting, however, the appropriate spectrum is
\[
A_{\mathrm{ev}}(W)
=
\left\{
p\in[1,\infty]:
\lim_{n\to\infty}\mathcal J_{n,p}(W)=0
\right\}.
\tag{9.91}
\]

The distinction is important because the singularity indices
\[
k_c=k_c(p),
\qquad
k_d=k_d(p)
\tag{9.92}
\]

may change with \(p\).

In particular, an endpoint may be integrable for one exponent and nonintegrable for another. The direction of the appropriate Hardy condition then changes.

The interpolation argument (9.89) cannot be applied directly across such a transition. The unrestricted admissibility spectrum therefore requires a separate investigation.
\subsection{Comparison with the real-line characterization}

Lubinsky's real-line characterization is expressed, at the positive endpoint, through a condition of the form
\[
\lim_{x\to\infty}
\|W\|_{L_p(x,\infty)}
\|W^{-1}\|_{L_q(0,x)}
=0,
\tag{9.93}
\]

together with the corresponding negative-endpoint condition.

For integrable weights on a finite interval and \(1\leq p<\infty\), we have obtained the analogous fixed-base condition
\[
\lim_{x\to d^-}
\|W\|_{L_p(x,d)}
\|W^{-1}\|_{L_q(a,x)}
=0.
\tag{9.94}
\]

However, the finite-interval setting requires several additional distinctions.

First, for \(p=\infty\), the fixed-base condition is not necessary. Even the constant weight \(W=1\) fails to satisfy it. The appropriate condition is instead
\[
\lim_{b\to d^-}
\sup_{b<x<d}
W(x)\int_b^x\frac{dt}{W(t)}
=0.
\tag{9.95}
\]

Second, nonintegrable endpoint singularities are compatible with polynomial approximation on a finite interval, provided that they can be compensated for by finite polynomial orders of vanishing.

Third, the nonintegrable case introduces reverse Hardy conditions of the form
\[
\lim_{b\to d^-}
\sup_{b<x<d}
\|W\|_{L_p(b,x)}
\|W^{-1}\|_{L_q(x,d)}
=0.
\tag{9.96}
\]

Finally, the degree of the approximating polynomial may be constrained by the endpoint interpolation requirements.

These distinctions are summarized below.
\medskip

Comparison of real-line and finite-interval Jackson problems.

\begin{itemize}
\item Feature	Real-line characterization	Finite-interval characterization
\item Endpoint behavior	At \(\pm\infty\)	At finite endpoints
\item Integrable weights	Fixed-base Hardy conditions	Localized Hardy conditions
\item Uniform norm	Real-line Hardy condition	Moving-base Hardy condition
\item Nonintegrable endpoint singularities	Outside the standard characterization	Allowed with finite singularity indices
\item Endpoint interpolation	Not part of the standard criterion	Essential for singular weights
\item Minimum polynomial degree	No analogous endpoint constraint in the standard setting	Determined by \(k_c,k_d\)
\item Operator formulation	Weighted Hardy framework	Compact weighted integration after endpoint correction
\end{itemize}

Thus the finite-interval theory is not simply a change of integration limits in the real-line characterization. It includes additional approximation-theoretic phenomena associated with finite endpoint singularities.

{\bf AI disclosure statement} AI was used to check some proofs and language.


\begin{thebibliography}{99}

\bibitem{AF} R. A. Adams and J. J. F. Fournier, {\it Sobolev Spaces}, 2nd ed., Pure and Applied Mathematics, Vol. 140, Academic Press, Amsterdam, 2003.

\bibitem{B} P. R. Beesack, {\it Hardy's inequality and its extensions}, Pacific Journal of Mathematics, 11 (1961), 39–61.

\bibitem{BS}
C. Bennett and R. Sharpley, {\it Interpolation of Operators}, Acad-
emic Press, Orlando, 1988.

\bibitem{BGT} N. H. Bingham, C. M. Goldie and J. L. Teugels, {\it Regular Variation}, Encyclopedia of Mathematics and its Applications, Vol. 27, Cambridge University Press, Cambridge, 1987.
 
\bibitem{BRA} J. S. Bradley, {\it Hardy inequalities with mixed norms}, Canadian Mathematical Bulletin, 21 (1978), 405–408. DOI.

\bibitem{BRE} H. Brezis, {\it Functional Analysis, Sobolev Spaces and Partial Differential Equations}, Universitext, Springer, New York, 2011.

\bibitem{C} E. W. Cheney, {\it Introduction to Approximation Theory}, McGraw-Hill, New York, 1966.

\bibitem{Dam}
S. B. Damelin, {\it Converse and smoothness theorems for Erdős weights in $L_p$}, J. Approx. Theory., Volume 93, (3)(1998), 349-398.

\bibitem{Dam1}
S. B. Damelin, {\it A characterization of smoothness for Freud weights}, Journal of Computational and Applied Mathematics., 99(1998), 463-473.

\bibitem{Dam2}
S. B. Damelin, {\it Smoothness theorems for Erdős weights II}, J. Approx. Theory., Volume 97, (1999), 220-239.

\bibitem{Dam3}
S. B. Damelin, {\it Smoothness theorems for generalized symmetric Pollakzek weights on $(- 1,1)$}, Journal of Computational and Applied Mathematics., 101 (1999), 87-103

\bibitem{DD}
S.B. Damelin, {\it Which Weights on Finite Intervals Admit \(L_p\) Jackson Theorems? Characterizations, Compactness and Endpoint Behavior }, preprnt.

\bibitem{Dam4}
S. B. Damelin and D. S. Lubinsky, {\it Jackson theorems for Erdős weights in $L_p$}, J. Approx. Theory., Volume 94, (3) (1998), 333-382.

\bibitem{DevLor}
R. DeVore and G.G. Lorentz, {\it Constructive Approximation}, Springer, Berlin, 1993.

\bibitem{DLub}
Z. Ditzian and D.S.Lubinsky, {\it Jackson and smoothness theorems for Freud weights in $L_{p}(0<p\leq \infty)$}, Constr. Approx; {\bf 13}(1997), 99-152. 

\bibitem{DT}
Z. Ditzian and V. Totik, {\it Moduli of Smoothness}, Springer, New
York, 1987.

\bibitem{EE} 
D. E. Edmunds and W. D. Evans, {\it Spectral Theory and Differential Operators}, Oxford Mathematical Monographs, Clarendon Press, Oxford, 1987.

\bibitem{EE1}
D. E. Edmunds and W. D. Evans, {\it Hardy Operators, Function Spaces and Embeddings}, Springer Monographs in Mathematics, Springer-Verlag, Berlin, 2004.

\bibitem{EGP}
D. E. Edmunds, P. Gurka and L. Pick, {\it Compactness of Hardy-type integral operators in weighted Banach function spaces}, Studia Mathematica, 109 (1994), 73–90.

\bibitem{ET}
D. E. Edmunds and H. Triebel, {\it Function Spaces, Entropy Numbers, Differential Operators}, Cambridge Tracts in Mathematics, Vol. 120, Cambridge University Press, Cambridge, 1996.

\bibitem{F} G. Freud, {\it Orthogonal Polynomials}, Pergamon Press, Oxford, 1971.

\bibitem{HLP} G. H. Hardy, J. E. Littlewood and G. Pólya, {\it Inequalities, 2nd ed}., Cambridge University Press, Cambridge, 1952.

\bibitem{J} D. Jackson, {\it The Theory of Approximation}, American Mathematical Society Colloquium Publications, Vol. 11, American Mathematical Society, New York, 1930.

\bibitem{K} A. Kufner, {\it Weighted Sobolev Spaces}, John Wiley \& Sons, Chichester, 1985.

\bibitem{KP} A. Kufner and L.-E. Persson, {\it Weighted Inequalities of Hardy Type}, World Scientific, Singapore, 2003.

\bibitem{KMP} A. Kufner, L. Maligranda and L.-E. Persson, {\it The Hardy Inequality: About Its History and Some Related Results}, Vydavatelský servis, Plzeň, 2007.

\bibitem{LL} E. Levin and D. S. Lubinsky, {\it Orthogonal Polynomials for Exponential Weights}, CMS Books in Mathematics, Springer-Verlag, New York, 2001.

\bibitem{LO} G. G. Lorentz, {\it Approximation of Functions}, 2nd ed., Chelsea Publishing Company, New York, 1986.

\bibitem{Lub3} D. S. Lubinsky, {\it A survey of weighted polynomial approximation with exponential weights}, Surveys in Approximation Theory, 3 (2007), 1–105.

\bibitem{Lub1}
D. S. Lubinsky, {\it Which weights on $\mathbb R$ admit Jackson theorems?}, Israel Journal of Mathematics, {\bf 155}(2006), pp 253-280. 

\bibitem{Lub2}
D. S. Lubinsky, {\it Forward and Converse Theorems of Polynomial
Approximation for Exponential Weights on $[-1,1]$}, J. Approx.
Theory, {\bf 91}(1997), 1-47.

\bibitem{Lub4}
D. S. Lubinsky,  {\em Which weights on $\mathbb R$ admit $L_p$ Jackson theorems?}, Rocky Mountain Journal of Mathematics, 39(2009), 165-192. 

\bibitem{M} V. G. Maz'ya, {\it Sobolev Spaces: With Applications to Elliptic Partial Differential Equations}, 2nd revised and augmented ed., Grundlehren der mathematischen Wissenschaften, Vol. 342, Springer, Heidelberg, 2011.

\bibitem{Mh} H. N. Mhaskar, 
{\it Introduction to the Theory of Weighted Polynomial Approximation}, 
World Scientific, Singapore, 1996.

\bibitem{MU} B. Muckenhoupt, {\it Hardy's inequality with weights}, Studia Mathematica, 44 (1972), 31–38. DOI.

\bibitem{OK} B. Opic and A. Kufner, {\it Hardy-Type Inequalities}, Pitman Research Notes in Mathematics Series, Vol. 219, Longman Scientific \& Technical, Harlow, 1990.

\bibitem{P} A. Pietsch, {\it Operator Ideals}, North-Holland Mathematical Library, Vol. 20, North-Holland, Amsterdam, 1980.

\bibitem{PI} A. Pietsch, {\it Eigenvalues and s-Numbers}, Cambridge Studies in Advanced Mathematics, Vol. 13, Cambridge University Press, Cambridge, 1987.

\bibitem{PIN} A. Pinkus, {\it n-Widths in Approximation Theory}, Ergebnisse der Mathematik und ihrer Grenzgebiete, Vol. 7, Springer-Verlag, Berlin, 1985.

\bibitem{R} T. J. Rivlin, {\it An Introduction to the Approximation of Functions}, Dover Publications, New York, 1981.

\bibitem{RU} W. Rudin, {\it Functional Analysis}, 2nd ed., McGraw-Hill, New York, 1991.

\bibitem{S} E. Sawyer, {\it Weighted Lebesgue and Lorentz norm inequalities for the Hardy operator} , Transactions of the American Mathematical Society, 281 (1984), 329–337.

\bibitem{SS} G. Sinnamon and V. D. Stepanov, {\it The weighted Hardy inequality: new proofs and the case \(p=1\)}, Journal of the London Mathematical Society, 54 (1996), 89–101.

\bibitem{T} A. F. Timan, {\it Theory of Approximation of Functions of a Real Variable}, Pergamon Press, Oxford, 1963.

\bibitem{Sz} G. Szegő, {\it Orthogonal Polynomials, 4th ed.}, American Mathematical Society Colloquium Publications, Vol. 23, American Mathematical Society, Providence, RI, 1975.

\end{thebibliography}
\end{document}